\documentclass[11pt]{amsart}
\usepackage{amssymb,amsthm,amsmath,amstext}
\usepackage{graphicx}
\usepackage{mathrsfs}
\usepackage{bm}
\usepackage{multirow}
\usepackage[all]{xy}
\usepackage{tikz-cd}
\usepackage{xfrac}
\usepackage{anyfontsize}
\usepackage{longtable}

\usepackage[left=1.25in,top=1.35in,right=1.25in,bottom=1.35in]{geometry}

\usepackage{color}

\theoremstyle{plain}
\newtheorem{thm}{Theorem}\newtheorem*{thm*}{Theorem}
\newtheorem*{conj*}{Conjecture}

\newtheorem{pr}[thm]{Proposition}
\newtheorem{lem}[thm]{Lemma}
\newtheorem{cor}[thm]{Corollary}

\theoremstyle{remark}

\theoremstyle{definition}
\newtheorem{defn}[thm]{Definition}

\theoremstyle{remark}
\newtheorem{rem}[thm]{Remark}

\newcommand{\NN}{\mathbb{N}}
\newcommand{\ZZ}{\mathbb{Z}}
\newcommand{\QQ}{\mathbb{Q}}
\newcommand{\RR}{\mathbb{R}}
\newcommand{\CC}{\mathbb{C}}

\newcommand{\PP}{\mathbb{P}}

\newcommand{\sheaf}[1]{\mathcal{#1}}

\newcommand{\ko}{\sheaf{O}}

\usepackage[backref=page]{hyperref}
\hypersetup{pdftitle={}}
\hypersetup{pdfauthor={}}
\hypersetup{colorlinks=true,linkcolor=blue,anchorcolor=blue,citecolor=blue}

\begin{document}

\title[Special birational transformations of the smooth quadric fourfold]{Special birational transformations of the smooth quadric fourfold}
\author{Jordi Hernandez Gomez}\thanks{The author was partially supported by the PRIN 2022 \textit{Birational geometry of moduli spaces and special varieties} and the SECIHTI 2025 \textit{Estancias Posdoctorales por México} during the elaboration of this work}
\address{Instituto de Matemáticas de la UNAM (unidad Oaxaca) \\ 
Antonio de León No.2, altos, Col. Centro, Oaxaca de Juárez, CP. 68000\\ Oaxaca, MEX}
\email{jordi.emanuel.hernandez.gomez@gmail.com}
%\date{\today}
\begin{abstract}
We classify special birational transformations of smooth quadrics of dimension four into sufficiently regular prime Fano varieties.
\end{abstract}
\maketitle

\section{Introduction}

A Cremona transformation $\PP^k\dashrightarrow \PP^k$ is said to be special if it has a smooth and irreducible base locus scheme. These maps stand out due to their simple structure: blowing up this smooth subvariety allows us to extend the original map to a morphism described by a complete linear system on a smooth manifold whose Picard group we understand. It is precisely this simple structure that allowed the classification of many examples when we fix some invariants, such as the dimension of the base locus scheme or the type of the rational map. For example, the classification of special Cremona transformations whose base locus scheme has dimension at most two was obtained by B. Crauder and S. Katz in \cite{crauderkatz}. Soon after this success, interest in the classification problem started to increase and new results were found in \cite{einshepherdbarron}, \cite{crauder.katz-harts}, and \cite{hulek.katz.Schreyer}. 

Later on, the classification problem was generalized to consider special birational transformations $ \PP^k \dashrightarrow Z$, where $Z$ is a sufficiently nice and well-behaved variety. In this vein, A. Alzati and J. C. Sierra generalized previous results to the case where $Z$ is a prime Fano manifold in \cite{alzati.sierra}, and G. Staglian\`o classified special quadratic birational maps into locally factorial varieties $Z$ in \cite{stagliano.specialquadhypersurface}, \cite{stagliano.specialquadbaselocusatmost3}, and \cite{stagliano.specialquadintersectionofquadrics}. Only recently, G. Staglian\`o completed the classification of special Cremona transformations whose base locus scheme has dimension three in \cite{stagliano.specialcubicP6P7} and, more generally, the classification of special birational maps into factorial complete intersection varieties $Z$ with the analogous condition in \cite{stagliano.specialcubicbir}. 

In any case, even though the definition of special applies to any rational map, only special birational transformations with domain $\PP^k$ have been considered in a serious way. This paper aims to bring some interest to the classification problem for special birational maps whose domain is a variety different from projective space. In fact, various potential examples of special birational transformations between Fano fourfolds can be found in recent works related to the classification problem of these varieties. For example, in the paper \cite{Fano4foldsK3type} by M. Bernardara, E. Fatighenti, L. Manivel, and F. Tanturri, a list of $64$ new families of Fano fourfolds of K3 type is provided and in many examples the fourfolds from these families admit multiple birational contractions that can be realized as blow-ups of
Fano manifolds along non-minimal K3 surfaces. A particular example, labeled as K3-33 in their list, stands out due to its appealing symmetry. It can be described as the blow-up of the smooth quadric hypersurface $Q^4\subset \PP^5$ along a non-minimal K3 surface of degree $10$ with two skew $(-1)$-lines in two different ways, and the rational map it induces is a special cubo-cubic self-birational transformation of $Q^4$. Moreover, it was shown that the minimal models of these surfaces are derived equivalent K3 surfaces. Nevertheless, in the present paper we prove that they are non-isomorphic in general.

This particular example leads naturally to the problem of classifying special birational transformations of $k$-dimensional smooth quadrics $Q^k$. In this paper, we classify special birational transformations $\varphi: Q^k\dashrightarrow Z$ into factorial prime Fano varieties whose singular locus is not too big for $k=3$ and $4$. The precise condition on $Z$ is what we call being $\varphi$-regular (see Definition \ref{definition of phi-regularity}). 

The classification in dimension three is the following 

\begin{thm}\label{classification for Q^3}
    Let $\varphi:Q^3\dashrightarrow Z$ be a special birational transformation with base locus scheme $\mathfrak{B}$ into a $\varphi$-regular factorial prime Fano variety $Z$. Then either $\varphi$ is of type $(1,2)$, $Z=\PP^3$ and $\mathfrak{B}$ is a point or $\operatorname{dim}(\mathfrak{B})=1$ and either
    \begin{enumerate}
        \item $\varphi$ is of type $(2,1)$, $Z=G(2,5)\cap\PP^6\subset \PP^9$ is smooth and $\mathfrak{B}$ is a twisted cubic.
        \item $\varphi$ is of type $(2,2)$, $Z=Q^3$ and $\mathfrak{B}$ is a rational normal quartic.
        \item $\varphi$ is of type $(2,3)$, $Z=\PP^3$ and $\mathfrak{B}$ is an elliptic quintic.
    \end{enumerate}
\end{thm}

The four-dimensional case is more interesting. The first main result of this paper is 

\begin{thm}\label{classification for Q^4}
    Let $\varphi:Q^4\dashrightarrow Z$ be a special birational transformation with base locus scheme $\mathfrak{B}$ into a $\varphi$-regular factorial prime Fano variety $Z$. Then either $\varphi$ is of type $(1,2)$, $Z=\PP^4$ and $\mathfrak{B}$ is a point or $\operatorname{dim}(\mathfrak{B})=2$ and either
    \begin{enumerate}
        \item $\varphi$ is of type $(2,1)$, $Z=G(2,5)\cap\PP^7\subset \PP^9$ is smooth and $\mathfrak{B}$ is a rational normal scroll in $\PP^4$.
        \item $\varphi$ is of type $(2,2)$, $Z=\PP^4$ and $\mathfrak{B}$ is a Veronese surface in $\PP^5$.
        \item $\varphi$ is of type $(3,1)$, $Z=\operatorname{Cone}(G(2,5))\cap \PP^8\cap Q^9\subset \PP^{10}$, where the vertex of the cone is not contained in $Q^9$, and $\mathfrak{B}$ is the blow-up of a K3 surface $S_{6}$ of genus $6$ in $\PP^6$ at one point, embedded in $\PP^5$ via the linear system $|H_{S_{6}}-E|$.
        \item $\varphi$ is of type $(3,1)$, $Z=OGr_{+}(5,10)\cap \PP^9\subset \PP^{15}$ in the spinor embedding and $\mathfrak{B}$ is the blow-up $\widetilde{\PP^2}(y_1,\dots,y_{11})$, embedded in $\PP^5$ via the linear system $|5H_{\PP^2}-2E_1-2E_2-E_3-\dots-E_{11}|$.
        \item $\varphi$ is of type $(3,1)$, $Z=(\frac{G_2}{P_2})\cap \PP^{12}\subset \PP^{13}$ in the adjoint embedding and $\mathfrak{B}$ is the outer projection of a smooth Del Pezzo sextic in $\PP^6$.
        \item $\varphi$ is of type $(3,2)$, $Z=Z_3\subset\PP^5$ and $\mathfrak{B}$ is the blow-up of a K3 surface $S_{8}$ of genus $8$ in $\PP^8$ at one point, embedded in $\PP^5$ via the linear system $|H_{S_8}-2E|$. This is a surface of type $Z_{B}^{10}$ in \cite{gross.degree10}.
        \item $\varphi$ is of type $(3,2)$, $Z=Z_{(2,2)}\subset\PP^6$ and $\mathfrak{B}$ is the blow-up $\widetilde{\PP^2}(y_1,\dots,y_{12})$, embedded in $\PP^5$ via the linear system $|6H_{\PP^2}-2E_1-\dots -2E_5-E_6-\dots-E_{12}|$.
        \item $\varphi$ is of type $(3,3)$, $Z=Z_2\subset \PP^5$ and $\mathfrak{B}$ is the blow-up of a K3 surface $S_{7}$ of genus $7$ in $\PP^7$ at two points, embedded in $\PP^5$ via the linear system $|H_{S_{7}}-E_1-E_2|$ such that $Q^4$ is the only quadric containing it. We call this a surface of type $^{II} Z_{E}^{10}$.\footnote{This is a surface of type $Z_{E}^{10}$ in \cite{gross.degree10}. We say that it is of type $^{I} Z_{E}^{10}$ if it is  contained in at least one quadric complex of $Q^4$ and that it is of type $^{II} Z_{E}^{10}$ if not.}
        \item $\varphi$ is of type $(3,4)$, $Z=\PP^4$ and $\mathfrak{B}$ is a minimal elliptic surface of degree $11$, sectional genus $9$ and Kodaira dimension one.  
    \end{enumerate}
    Moreover, $Z$ has isolated nodal singularities at worst. In fact, all of these transformations exist with $Z$ smooth.
\end{thm}

We can ask the following natural questions: given a smooth surface $\mathfrak{B}\subset Q^4$ such as the ones described in Theorem \ref{classification for Q^4}, a special birational map $\varphi: Q^4\dashrightarrow Z$ with $\mathfrak{B}$ as base locus scheme and $Z$ a $\varphi$-regular factorial prime Fano variety always exist? if it does, under what conditions can we ensure that $Z$ is smooth? what about the smoothness and irreducibility of the base locus scheme of $\varphi^{-1}$?

These questions turn out to be subtle in some cases. As an example of this we analyze the cases of the cubo-quadric and cubo-cubic transformations of $Q^4$. The second main result of this paper is the following. 

\begin{thm} \label{cubo-cubic map of Q4 main theorem}
Let $S\subset Q^4$ be a surface of type $Z_{B}^{10}$ or $^{II} Z_{E}^{10}$. Then the linear system of cubic complexes passing through $S$ induces a special birational map $\varphi:Q^4\dashrightarrow Z$ of type $(3,2)$ into a cubic $Z_3\subset \PP ^5$ if $S$ is of type $Z_{B}^{10}$ and of type $(3,3)$ into a quadric $Z_2\subset\PP ^5$ if $S$ is of type $^{II} Z_{E}^{10}$. Moreover, $Z$ has isolated nodal singularities at worst and the support of the base locus scheme $\mathfrak{B}'$ of $\varphi^{-1}$ is a surface $T$ (in particular, $Z$ is $\varphi$-regular and factorial). 

Let $S_0$ be the K3 minimal model of $S$. The following smoothness criteria hold:

\begin{enumerate}
    \item Let $S$ be of type $Z_{B}^{10}$. Then $|\omega_S^{\otimes 2}\otimes\ko_S(1)|:S\rightarrow \PP^8$ realizes $S_0$ inside $\PP^8$ and contracts the smooth $(-1)$-conic to a point $\mathfrak{o}$. If there is no smooth elliptic quintic curve $\mathfrak{E}\subset S_0\subset \PP^8$ then $Z_3$ is smooth. Furthermore, if $\operatorname{rk}\operatorname{Pic}(S_0)=1$ and $S_0$ has no hyperplane sections passing through $\mathfrak{o}$ with multiplicity $\geq 4$, then $T=\mathfrak{B}'$ is a smooth rational normal quartic scroll.
    \item Let $S$ be of type $^{II} Z_{E}^{10}$. Then $|\omega_S\otimes\ko_S(1)|:S\rightarrow \PP^7$ realizes $S_0$ inside $\PP^7$ and contracts the $(-1)$-lines to two points $\mathfrak{o}_1$ and $\mathfrak{o}_2$. If there is no smooth elliptic quintic curve $\mathfrak{E}\subset S_0\subset \PP^7$ such that $\mathfrak{o}_1$ and $\mathfrak{o}_2$ belong to a (possibly singular) fiber of the elliptic fibration $|\ko_{S_0}(\mathfrak{E})|:S_0\rightarrow \PP^1$ then $Z_2$ is smooth, i.e. $Z_2=Q^4$. Furthermore, if $\operatorname{rk}\operatorname{Pic}(S_0)=1$ then $T=\mathfrak{B}'$ is a smooth surface of type $^{II} Z_{E}^{10}$ as well. In fact, the K3 surfaces $S_0$ and $T_0$ are non-isomorphic Fourier-Mukai partners. More precisely, $T_{0}$ is the moduli space of stable sheaves on $S_0$ with Mukai vector $(2,c_1(\ko_{S_0}(1)),3)$.
\end{enumerate}
\end{thm}

There are many points of comparison between the cubo-cubic transformation of $Q^4$ and a quarto-quartic Cremona transformation of $\PP^4$ studied by B. Hassett and K. W. Lai in \cite{hassett.lai}. In their paper they classified Cremona transformations of $\PP^4$ whose resolution is given by blowing up a surface with only transverse double points as singularities, showing that there is just one such example. We can think of the cubo-cubic transformation of $Q^4$ as the smooth version of this Cremona transformation. 

Except for the cubo-quartic transformation of $Q^4$, all surfaces appearing as base loci in Theorem \ref{classification for Q^4} have degree $\leq 10$. This is certainly helpful for our purposes, as smooth surfaces in $Q^4$ have been classified up to degree $10$ (in the non-degenerate case see \cite{arrondosols92} for degree $\leq 8$, \cite{verra88}\footnote{A surface of bidegree $(3,6)$ is missing in Verra's list (see footnote in pg. 53 of \cite{arrondosols92}). This surface is constructed in \cite{arrondo.gross93}.} for degree $9$ and \cite{gross.degree10} for degree $10$). For the cubo-quartic transformation we are compelled to show the existence of an elliptic surface of degree $11$ in $Q^4$. The main tool we use in the proof is \textit{liaison} theory. The third main result of this paper provides a construction of this surface and describes its geometry.

\begin{thm}\label{cubo-quartic map of Q4 main theorem}
    There exist non-degenerate and linearly normal smooth surfaces $S\subset Q^4$ of degree $11$, bidegree $(5,6)$, $\pi=9$, $\rho_g=2$, $\rho_a=2$, $q=0$, $K^2=0$, $HK=5$, $c_2=36$ and $\chi=3$. They are minimal elliptic surfaces $|K|:S\rightarrow \PP^1$ of Kodaira dimension one. They all have ideal sheaf resolution  
    \[0\rightarrow (\mathcal{E}')^{\ast}(-4)\oplus \ko_{Q^4}(-4)^{\oplus 2} \rightarrow \ko_{Q^4}(-3)^{\oplus 5}\rightarrow \mathcal {I}_{S/Q^4} \rightarrow 0\]  
    and are linked to a smooth surface $S'\cong \widetilde{\PP^2}(y_1,\dots,y_9)$ of bidegree $(4,3)$ in a complete intersection of two cubic complexes in $Q^4$. In particular, the pencil of quadric complexes passing through $S'$ cuts $|K|$ and the linear system of cubic complexes passing through $S$ induces a special birational transformation $\varphi: Q^4\dashrightarrow \PP^4$ of type $(3,4)$ with $S$ as base locus scheme. 
\end{thm}

To the best of the author's knowledge, this is a new example of a smooth surface of degree $11$ in $Q^4$. It would be interesting to have the complete classification of such surfaces.

The paper is organized as follows. In section \ref{Generalities} we give the general set-up for special maps and some important definitions. We prove useful general results on special birational maps between smooth varieties and $\varphi$-regular factorial prime varieties in projective space, and then specialize to the case of quadrics and their special linear and quadratic transformations. In section \ref{Numerical classification in dimension 4} we focus in dimension four. We first recall a few basic results from the classic theory of congruences of lines in $\PP^3$, i.e. smooth surfaces in $Q^4$. In conjunction with a Diophantine analysis derived from the given numerical description of a hypothetical special map $Q^4\dashrightarrow Z$ and the classification results of smooth surfaces in $Q^4$ mentioned above, we identify a geometric model for the corresponding base locus scheme. In section \ref{Effective classification} we show that the hypothetical maps we obtained all exist, proving Theorem \ref{classification for Q^3} and Theorem \ref{classification for Q^4}. Then we study in depth the geometry of the cubo-quadric and cubo-cubic transformations and prove Theorem \ref{cubo-cubic map of Q4 main theorem}. Towards the end we deal with the existence issues of the cubo-quartic transformation and prove Theorem \ref{cubo-quartic map of Q4 main theorem}.

\textit{Acknowledgements.} I want to thank my PhD advisor Marcello Bernardara for introducing me to the cubo-cubic transformation and encouraging me to explore its geometry. Likewise, I want to thank Francesco Russo and Giovanni Staglian\`o for their constant support and immense kindness over the years. 

\section{Generalities}\label{Generalities}

We work over $\CC$. A variety is always irreducible, and so is a curve, a surface, a hypersurface, etc. A quadric, a cubic, etc. only refers to a scheme of the corresponding degree. 

\subsection{Special rational maps}\label{section special maps}

Let $\varphi: Y \dashrightarrow Z$ be a rational map of projective varieties, where we assume that $Y$ is factorial and $Z$ comes equipped with a fixed very ample line bundle $\mathcal{O}_Z(1)$. 

We can describe $\varphi$ via a linear system. Indeed, by factoriality there exists a unique invertible sheaf $\mathcal{L}$ on $Y$, up to isomorphism, that extends the pullback $({\varphi}_{|_{\operatorname{dom}(\varphi)}}) ^{\ast}(\ko_Z (1))$. By normality we can also extend uniquely sections $({\varphi}_{|_{\operatorname{dom}(\varphi)}}) ^{\ast}(s)$, $s\in H^0(Z, \ko_Z (1))$, to sections of $\mathcal{L}$. Let $V$ be the image of the map $$\varphi ^{\ast} : H^0(Z, \ko_Z (1))\rightarrow H^0(Y, \mathcal{L}),$$ which is injective if $\varphi$ is dominant. Then the linear system $|V|\subseteq |\mathcal{L}|$ is identified with the linear span of $\overline{\varphi(\operatorname{dom}\varphi)}\subseteq Z\subseteq \PP(H^0(Z, \mathcal{O}_Z(1))^{\ast})$ and the composition of $$Y\dashrightarrow |V|\hookrightarrow \PP(H^0(Z, \mathcal{O}_Z(1))^{\ast})$$ recovers $\varphi$ in the chosen embedding of $Z$. 

The base locus scheme $\mathfrak{B}$ of $\varphi$ is the scheme-theoretic intersection of the divisors in any basis of $V$. Equivalently, its ideal sheaf is $$\mathcal{I}_{\mathfrak{B}/Y}:=\operatorname{im}(V\otimes \mathcal{L}^{-1}\rightarrow \mathcal{O}_Y).$$ We have $\mathfrak{B}_{\operatorname{red}}=Y\setminus \operatorname{dom}(\varphi)$ and $\operatorname{codim}_Y(\mathfrak{B})\geq 2$ whenever it is non-empty. We say that $\varphi$ is special if $\mathfrak{B}$ is a non-empty smooth subvariety of $Y$. 

Recall that the graph $\Gamma_\varphi$ of $\varphi$ is the closure of the graph of the morphism ${\varphi}_{|_{\operatorname{dom}(\varphi)}}$ in $Y\times Z$. Denote by $\sigma: \operatorname{Bl}_{\mathfrak{B}} (Y)\rightarrow Y $ the blow-up morphism. Then there exists a unique morphism $\tau:\operatorname{Bl}_{\mathfrak{B}} (Y)\rightarrow Z$ such that $(\Gamma_ \varphi, \pi_Y, \pi_Z )\cong ( \operatorname{Bl}_{\mathfrak{B}} (Y), \sigma, \tau)$ (see \cite[Proposition~7.1.2 and \S~7.1.3]{dolgachev.classical}). We call $( \operatorname{Bl}_{\mathfrak{B}} (Y), \sigma, \tau)$ a resolution of $\varphi$ and write
\[\begin{tikzcd}
	& \operatorname{Bl}_{\mathfrak{B}}(Y) \\
	Y && Z
	\arrow["\sigma"', from=1-2, to=2-1]
	\arrow["\tau", from=1-2, to=2-3]
	\arrow["\varphi", dashed, from=2-1, to=2-3]
\end{tikzcd}\]

 Let $E$ be the exceptional divisor of $\sigma$. Then $\tau^{\ast}\mathcal{O}_Z(1)\cong\sigma^\ast \mathcal{L}\otimes \mathcal{O}_{\operatorname{Bl}_{\mathfrak{B}}(Y)}(-E) $ and the image of the map $$\tau^{\ast}:H^0(Z,\mathcal{O}_Z(1))\rightarrow H^0(\operatorname{Bl}_{\mathfrak{B}}(Y),\sigma^\ast \mathcal{L}\otimes \mathcal{O}_{\operatorname{Bl}_{\mathfrak{B}}(Y)}(-E))$$ gives a linear system that recovers $\tau$ as before. Furthermore, if $\varphi$ is birational and $Z$ is normal then the morphism $\tau^{\ast}$ above is an isomorphism, so $\tau$ is induced by the complete linear system $|\sigma^\ast \mathcal{L}\otimes \mathcal{O}_{\operatorname{Bl}_{\mathfrak{B}}(Y)}(-E) |$ (see \cite[Theorem~7.1.3]{dolgachev.classical}).

 If $Z$ is factorial, then $\tau$ is the blow-up of $Z$ along the base locus scheme $\mathfrak{B}'$ of the inverse map $\varphi ^{-1}$, for the isomorphism $Y\times Z \cong Z\times Y$ interchanges the graphs $\Gamma_\varphi$ and $\Gamma_ {\varphi^{-1}}$. Here we apply the preceding construction to $\varphi^{-1}$ using a fixed very ample line bundle $\mathcal{O}_Y(1)$ on $Y$. Again, $\mathfrak{B}'$ has codimension $\geq 2$ if it is non-empty.

For the purposes of classification of special birational maps, the following condition is of great importance.

\begin{defn}\label{definition of phi-regularity}
    Assume that $Y$ is smooth and $Z$ is a factorial variety and let $\varphi: Y\dashrightarrow Z$ be a special birational map. Since $\operatorname{Bl}_{\mathfrak{B}}(Y)$ is smooth and $\tau$ is an isomorphism over $Z\setminus \mathfrak{B}'$, we have $\operatorname{Sing}(Z)_{\operatorname{red}}\subseteq \mathfrak{B}'_{\operatorname{red}}$. We say that $Z$ is $\varphi$-regular if this inclusion is proper.
\end{defn}

\subsection{General results}
Let $Y^k\subseteq\PP^N$ be a smooth prime variety of dimension $k\geq 2$ and $Z\subseteq \PP^M$ be a prime factorial variety. Let $\operatorname{Pic}(Y)=\ZZ H$ and $\operatorname{Pic}(Z)=\ZZ H'$, where $H$ and $H'$ are the hyperplane classes coming from $\PP^N$ and $\PP^M$, respectively. We assume from now on that $Z\subseteq \PP^M$ is embedded by the complete linear system $|H'|$. In particular, $Z$ is non-degenerate and linearly normal in $\PP^M$. Let $\varphi:Y\dashrightarrow Z$ be a special birational transformation with base locus scheme $\mathfrak{B}$. According to $\S$ \ref{section special maps} the map $\varphi$ is induced by a linear subsystem of $|nH|$ and $\varphi^{-1}$ is induced by a linear subsystem of $|mH'|$ for some $n,m\in \NN^{\ast}$, in which case we say that $\varphi$ is of type $(n,m)$. Of course, we also say that $\varphi$ is a quadro-cubic transformation if its type is $(2,3)$, a cubo-cubic transformation if its type is $(3,3)$, a cubo-quartic transformation if its type is $(3,4)$, and so on. 

If $(\operatorname{Bl}_{\mathfrak{B}}(Y),\sigma, \tau)$ is the resolution of $\varphi$ then to ease notation we denote by $H$ the pullback $\sigma ^\ast (H)$ and by $H'$ the pullback $\tau ^\ast (H')$. Then we have $\operatorname{Pic}(\operatorname{Bl}_{\mathfrak{B}}(Y))=\ZZ H \bigoplus \ZZ E$ since $\mathfrak{B}$ is smooth and irreducible by \cite[Ch.~II, Exercise~8.5 (a)]{hartshorne}. Thus $\mathfrak{B}'\neq \emptyset$, for otherwise $\tau$ would be an isomorphism and $\operatorname{Pic}(\operatorname{Bl}_{\mathfrak{B}}(Y)) $ would have rank one. Let $E':=\tau ^{-1 }(\mathfrak{B}')$ be its exceptional divisor. Then $E'=\beta (E'_{\operatorname{red}})$ as effective Cartier divisors for some $\beta\in \NN^{\ast}$. 

According to our setting, we have $$H'\sim nH-E\quad\text{and}\quad H\sim m H' - E'=mH'-\beta E'_{\operatorname{red}}.$$ Since $\mathfrak{B}$ is smooth, $\sigma_{\ast}\mathcal{O}_{\operatorname{Bl}_{\mathfrak{B}}(Y)}(-E)=\mathcal{I}_{\mathfrak{B}/Y}$. By $\S$ \ref{section special maps} and the projection formula,
$$H^0(Z,\mathcal{O}_Z(1))=H^0(\operatorname{Bl}_{\mathfrak{B}}(Y),\mathcal{O}_{\operatorname{Bl}_{\mathfrak{B}}(Y)}(nH-E))=H^0(Y,\mathcal{I}_{\mathfrak{B}/Y}).$$

In particular $\varphi$ is given by $|\mathcal{I}_{\mathfrak{B}/Y}|$ which has dimension $M$.

Write $K_Y\sim -iH$, $K_Z\sim-i'H'$ for some $i,i'\in\ZZ$, and set $r:=\operatorname{dim}(\mathfrak{B})$ and $r':=\operatorname{dim}(\mathfrak{B}')$. 

\begin{pr}\label{equations in PicX} The divisor $E'$ is irreducible and the following holds:
\begin{enumerate}
    \item $\beta=1$, i.e. $E'$ is reduced.
    \item  Let $\Omega=Z_{\operatorname{reg}} \setminus \operatorname{Sing}(\mathfrak{B}'_{\operatorname{red}})$. Then $\tau_{|\tau^{-1}(\Omega)}:\tau^{-1}(\Omega)\rightarrow \Omega$ is the blow-up of $\Omega$ along $\mathfrak{B}'_{\operatorname{red}} \cap \Omega$.
    \item  $\mathfrak{B}'\cap \Omega=\mathfrak{B}'_{\operatorname{red}} \cap \Omega$ scheme-theoretically. In particular, if $Z$ is $\varphi$-regular, then $\mathfrak{B}'$ is generically reduced.
    \item $\operatorname{Pic}(\operatorname{Bl}_{\mathfrak{B}}(Y))=\ZZ H \oplus \ZZ E=\ZZ H' \oplus \ZZ E'$.
    \item $K_{\operatorname{Bl}_{\mathfrak{B}}(Y)} \sim  -iH+(k-r-1)E$. If $Z$ is $\varphi$-regular, then $K_{\operatorname{Bl}_{\mathfrak{B}}(Y)}\sim -i'H'+(k-r'-1)E'$.
    \item $E'\sim (mn-1)H-mE$ and $E\sim (mn-1)H'-nE'$.
\end{enumerate} 
\end{pr}
\begin{proof} Irreducibility and claims $(a)$-$(f)$ follow from an adaptation of \cite[Proposition~1.3]{einshepherdbarron} and \cite[Proposition~2.1]{einshepherdbarron}, respectively.

    We give an alternative proof of $(b)$ and $(c)$. Observe that $\mathfrak{B}'$ is irreducible since it is the image of $E'$ under $\tau$. Set $I:=\mathcal I_{\mathfrak{B}'/Z}$
    and $J:=\mathcal I_{\mathfrak{B}'_{\operatorname{red}}/Z}$. Then $I\subseteq J$.
    Moreover, we have 
    $$\mathcal{O}_{\operatorname{Bl}_{\mathfrak{B}'}(Z)}(-E')=I\mathcal{O}_{\operatorname{Bl}_{\mathfrak{B}'}(Z)}\subseteq J\mathcal{O}_{\operatorname{Bl}_{\mathfrak{B}'}(Z)}
    \subseteq\mathcal{O}_{\operatorname{Bl}_{\mathfrak{B}'}(Z)}(-E'),$$
    
    where the last inclusion follows from the fact that $E'$ is
    reduced and every local section of $J$ pulls back to a function
    vanishing on $E'$. Thus $J\mathcal{O}_{\operatorname{Bl}_{\mathfrak{B}'}(Z)}=\mathcal O_{\operatorname{Bl}_{\mathfrak{B}'}(Z)}(-E')$.
    
    By the universal property of the blow-up, the restriction
    $\tau_{|\tau^{-1}(\Omega)}:\tau^{-1}(\Omega)\rightarrow \Omega$ factors through a morphism
    $$f: \tau^{-1}(\Omega)\longrightarrow
    \operatorname{Bl}_{\mathfrak{B}'_{\operatorname{red}}\cap\Omega}(\Omega)$$
    such that
    $f^{\ast}(\mathcal{O}_{\operatorname{Bl}_{\mathfrak{B}'_{\operatorname{red}}\cap \Omega}(\Omega)}(1))\cong\mathcal{O}_{\tau^{-1}(\Omega)}(-E').$
    
    In particular, if $C$ is a curve contracted by $f$ then $C$ is contracted by $\tau$
    and $-E'C=0$, contradicting the relative ampleness of $-E'$
    over $Z$. Thus $f$ is finite. Since both
    $\Omega$ and $\mathfrak{B}'_{\operatorname{red}}\cap\Omega$ are smooth, $\operatorname{Bl}_{\mathfrak{B}'_{\operatorname{red}}\cap\Omega}(\Omega)$ is smooth and therefore
    $f$ is an isomorphism.

    Let $t\in \mathfrak{B}'\cap \Omega$ and let $\mathfrak m_t$
    be the maximal ideal of $\mathcal O_{Z,t}$. Set
    $F_t:=\tau^{-1}(t)$. Since
    $I\mathcal{O}_{\operatorname{Bl}_{\mathfrak{B}}(Y)}= J\mathcal{O}_{\operatorname{Bl}_{\mathfrak{B}}(Y)}
    =\mathcal{O}_{\operatorname{Bl}_{\mathfrak{B}}(Y)}(-E')$,
    restricting the natural surjections
    $\tau^*I\twoheadrightarrow\mathcal O_X(-E')$ and
    $\tau^*J\twoheadrightarrow\mathcal O_X(-E')$ to $F_t$
    gives the commutative diagram
   \[\begin{tikzcd}
	{\frac{I_t}{\mathfrak m_tI_t}\otimes \mathcal O_{F_t}} & {\mathcal O_{F_t}(-E')} \\
	{\frac{J_t}{\mathfrak m_tJ_t}\otimes \mathcal O_{F_t}}
	\arrow[two heads, from=1-1, to=1-2]
	\arrow[from=1-1, to=2-1]
	\arrow[two heads, from=2-1, to=1-2]
    \end{tikzcd}\]
    where the vertical map is induced by the
    inclusion $I_t\subseteq J_t$.
    
    Since $\tau^{-1}(\Omega)\cong
    \operatorname{Bl}_{\mathfrak{B}'_{\operatorname{red}}\cap\Omega}(\Omega)$ over $\Omega$ we have isomorphisms
    \[
    F_t\cong\PP(J_t/\mathfrak m_tJ_t)
    \qquad\text{and}\qquad
    \mathcal O_{F_t}(-E')\cong\mathcal O_{\PP(J_t/\mathfrak m_tJ_t)}(1)
    \]
    by \cite[Ch.~II, Theorem~8.24]{hartshorne}. Moreover, at the level of global sections the diagonal
    arrow in the above diagram is the natutal isomorphism
    \[
    J_t/\mathfrak m_tJ_t
    \xrightarrow{\ \cong\ }
    H^0(\PP(J_t/\mathfrak m_tJ_t),\mathcal O_{\PP(J_t/\mathfrak m_tJ_t)}(1)).
    \]
    Since the horizontal arrow is surjective, the image of
    the induced map
    \[
    I_t/\mathfrak m_tI_t\longrightarrow
    H^0(F_t,\mathcal O_{F_t}(-E'))
    \]
    defines a base-point free linear system of hyperplanes
    in $F_t$. Hence this map is surjective, for any proper
    linear subsystem of $|\mathcal O_{\PP(J_t/\mathfrak m_tJ_t)}(1)|$ has a base
    point. By commutativity, the vertical map is surjective as well.
    Consequently,
    \[
    J_t=I_t+\mathfrak m_tJ_t.
    \]
    Nakayama's lemma yields $I_t=J_t$, proving that
    $\mathfrak{B}'\cap\Omega=\mathfrak{B}'_{\mathrm{red}}\cap\Omega$
    scheme-theoretically. Finally, if $Z$ is
    $\varphi$-regular then $\mathfrak{B}'_{\operatorname{red}}\cap\Omega$ is a non-empty smooth open
    subset of the irreducible variety $\mathfrak{B}'$, i.e. $\mathfrak{B}'$ is generically reduced.
\end{proof}

Now we show that the singularities of $Z$ are mild if $\varphi$-regularity holds.

\begin{cor}\label{Z is terminal}
    If $Z$ is $\varphi$-regular, then $Z$ has at most terminal singularities.
\end{cor}
\begin{proof}
    Let $\nu:\mathcal{Y}\rightarrow \operatorname{Bl}_{\mathfrak{B}}(Y)$ be a higuer smooth model. Then
    \begin{align*}
    K_\mathcal{Y}-(\tau\nu)^*K_Z
    &=(K_\mathcal{Y}-\nu^*K_{\operatorname{Bl}_{\mathfrak{B}}(Y)})
      +\nu^*(K_{\operatorname{Bl}_{\mathfrak{B}}(Y)}-\tau^*K_Z)\\
    &=(K_\mathcal{Y}-\nu^*K_{\operatorname{Bl}_{\mathfrak{B}}(Y)})+(k-r'-1)\nu^*E'
    \end{align*}
    by Proposition \ref{equations in PicX} $(e)$.
    
    Let $D\subset \mathcal{Y}$ be an exceptional prime divisor over $Z$. Then $$a(D,\mathcal{Y},Z)=a(D,\mathcal{Y},\operatorname{Bl}_{\mathfrak{B}}(Y))+(k-r'-1)\operatorname{ord}_D(\nu^{\ast}E'),$$ where $a(D,M,N)$ denotes the discrepancy of $D$ with respect to $M\rightarrow N$. 
    
    If $D$ is the strict transform of $E'$ under $\nu$ then $a(D,\mathcal{Y},Z)=k-r'-1>0$. If $D$ is exceptional over $\operatorname{Bl}_{\mathfrak{B}}(Y)$ then $a(D,\mathcal{Y},\operatorname{Bl}_{\mathfrak{B}}(Y))>0$ since $\operatorname{Bl}_{\mathfrak{B}}(Y)$ is smooth and $\operatorname{ord}_D(\nu^{\ast}E')\geq0$ since $E'$ is an effective Cartier divisor, yielding $a(D,\mathcal{Y},Z)>0$ again. Therefore $Z$ has at most terminal singularities.  
\end{proof}

\begin{defn}\label{n-secants}
    Let $\mathcal{U}\subsetneq \mathcal{V}$ be closed subschemes of $\PP^N$. A line $\ell\subset \PP^N$ such that $\ell\not \subseteq \mathcal{U}$ and $\operatorname{length}(\ell\cap \mathcal{U})\geq n$ is called an $n$-secant of $\mathcal{U}$ in $\PP^N$. The closure of the union of all $n$-secants of $\mathcal{U}$ in $\PP^N$ contained in $\mathcal{V}$, together with all lines contained in $\mathcal{U}$, is denoted by $\operatorname{Sec}_n(\mathcal{U},\mathcal{V})$. This is called the $n$-secant locus of $\mathcal{U}$ in $\mathcal{V}$ (relative to $\PP^N$).
\end{defn}

\begin{pr}\label{relative n-secant variety}
    If $Z$ is $\varphi$-regular then the following hold:
    \begin{enumerate}
        \item $\sigma(E')=\operatorname{Sec}_n(\mathfrak{B},Y )$ is a hypersurface in $Y$ of degree $\operatorname{deg}(Y)(nm-1)$.
        \item for a general $p\in \operatorname{Sec}_n(\mathfrak{B},Y )$ the union of all $n$-secants of $\mathfrak{B}$ inside $Y$ passing through $p$ defines a linear space $L_p\subseteq Y$ of dimension $k-r'-1$ such that $L_p\cap \mathfrak{B}$ is a hypersurface of degree $n$ in $L_p$. 
    \end{enumerate}
    In particular, if $m=1$ then $H^0(Y,\mathcal{I}_{\mathfrak{B}/Y}(n-1))=\CC$ and if $m>1$ then $H^0(Y,\mathcal{I}_{\mathfrak{B}/Y}(n-1))=0$. In other words, $H^0(Y,\mathcal{I}_{\mathfrak{B}/Y}(n-1))=\CC^{1-\lceil \frac{m-1}{m} \rceil}$.
\end{pr}
\begin{proof}
    An adaptation of \cite[Proposition~2.3]{einshepherdbarron} proves the main claims. We just prove the last part. Suppose that there exists a divisor $D\subset Y$ containing $\mathfrak{B}$ in its support and such that $D\sim (n-1)H$ and let $\ell$ be an $n$-secant of $\mathfrak{B}$ in $Y$. If $\ell\not \subset \operatorname{supp}(D)$, then $$n\leq \operatorname{length}(\ell\cap\mathfrak{B})\leq \operatorname{length}(\ell\cap D)=\ell D=n-1,$$ which cannot be. Thus $ \operatorname{Sec}_n (\mathfrak{B},Y)\subseteq \operatorname{supp}(D)$. If $m=1$ then $\operatorname{Sec}_n (\mathfrak{B},Y)\sim (nm-1)H=(n-1)H$, so $D=\operatorname{Sec}_n (\mathfrak{B},Y)$, i.e. $H^0(Y,\mathcal{I}_{\mathfrak{B}/Y}(n-1))=\CC$. If $m>1$ then $nm-1>n-1$, but also $nm-1=\ell ((nm-1)H)=\ell \operatorname{Sec}_n (\mathfrak{B},Y)\leq \ell D=n-1$. This is absurd, so $H^0(Y,\mathcal{I}_{\mathfrak{B}/Y}(n-1))=0$ in this case.
\end{proof}

\begin{cor}\label{B is non-degenerate general conditions}
    Assume that $Z$ is $\varphi$-regular and $Y$ is non-degenerate. Then $\mathfrak{B}$ is non-degenerate if $n>2$ and $m=1$ or if $n>1$ and $m>1$.
\end{cor}
\begin{proof}
    Suppose $n>2$ and $m=1$. If $0\neq s\in H^0(Y,\mathcal{I}_{\mathfrak{B}/Y}(1))$ then $sx_0^{n-2},\dots , sx_N^{n-2}$ are $N+1>1$ independent sections in $H^0(Y,\mathcal{I}_{\mathfrak{B}/Y}(n-1))$, which is one-dimensional by Proposition \ref{relative n-secant variety}. This is absurd. Suppose $n>1$ and $m>1$. If $0\neq s\in H^0(Y,\mathcal{I}_{\mathfrak{B}/Y}(1))$ then $sx_0^{n-2}$ is a non-zero section in $H^0(Y,\mathcal{I}_{\mathfrak{B}/Y}(n-1))$, which is zero by Proposition \ref{relative n-secant variety}. This is absurd again.
\end{proof}

\begin{defn}\label{definition of multidegree}
    The multidegree of $\varphi: Y\dashrightarrow Z$ is given by the vector 
    \begin{equation*}
        (\delta_0,\delta_1,\dots,\delta_{k-1},\delta_k)=(\operatorname{deg}(Y),n \operatorname{deg}(Y),\dots ,m \operatorname{deg}(Z),\operatorname{deg}(Z))\in ({\NN^{\ast}})^{k+1}, 
    \end{equation*}
    where 
    \begin{equation*}
        \delta_j:=H^{k-j}H'^j=H^{k-j}(nH-E)^j=n^j \operatorname{deg}(Y)+ \sum_{i=1}^{j}(-1)^i\binom{j}{i}n^{j-i}H^{k-i}E^i.
    \end{equation*}
\end{defn}

\begin{pr}\label{multidegree in codimension two} We have $$\delta_{k-j}=m^j\operatorname{deg}(Z)\text{ for }0\leq j< k-r'.$$ Furthermore, if $Z$ is $\varphi$-regular, then $$\delta_{r'}=m^{k-r'}\operatorname{deg}(Z)-\operatorname{deg}(\mathfrak{B}').$$ In particular, if $r+r'=k$, then $$n^{k-r}\operatorname{deg}(Y)-\operatorname{deg}(\mathfrak{B})=\delta_{k-r}=\delta_{r'}=m^{k-r'}\operatorname{deg}(Z)-\operatorname{deg}(\mathfrak{B}').$$
\end{pr}
\begin{proof}
    Let $\tau_{E'}:E'\rightarrow \mathfrak{B}'$ be the restriction of $\tau$ and denote by $j:E'\hookrightarrow \operatorname{Bl}_{\mathfrak{B}}(Y)$ and $i:\mathfrak{B}'\hookrightarrow Z$ the natural inclusions. We claim that $$ \tau_{\ast}(E'^j)=0\text{ for }1\leq j<k-r'$$ and, under the assumption that $Z$ is $\varphi$-regular, that $$\tau_{\ast}(E'^{k-r'})=(-1)^{k-r'-1}\mathfrak{B}'.$$

    Indeed, we have $E'^j=j_{\ast}({E'_{|E'}}^{j-1})$ for any $j\geq 1$ by the projection formula. Therefore $$ \tau_{\ast}(E'^j)=\tau_{\ast}j_{\ast}({E'_{|E'}}^{j-1})=i_{\ast}{\tau_{E'}}_{\ast}({E'_{|E'}}^{j-1}).$$ Since $E'_{|E'}$ is Cartier in $E'$ then ${E'_{|E'}}^{j-1}\in CH_{(k-1)-(j-1)}(E')=CH_{k-j}(E')$, and thus ${\tau_{E'}}_{\ast}({E'_{|E'}}^{j-1})\in CH_{k-j}(\mathfrak{B}')=0$ whenever $k-j>r'=\operatorname{dim}(\mathfrak{B}')$, or equivalently, $j<k-r'$.

    Suppose that $Z$ is $\varphi$-regular and let $\Omega\subseteq Z_{\operatorname{reg}}$ be as in Proposition \ref{equations in PicX}, so that $\mathfrak{B}'\cap \Omega$ is a non-empty smooth open and irreducible subset of $\mathfrak{B}'$ and the restriction of $\tau$ to $\tau^{-1}(\Omega)$ is the blow-up of $\Omega$ along $\mathfrak{B}'\cap \Omega$ with exceptional divisor $E'_{\mathfrak{B}'\cap \Omega}:=E'\cap \tau^{-1}(\Omega)$.

    Consider the further restriction $\tau_{\mathfrak{B}'\cap \Omega}:E'_{\mathfrak{B}'\cap \Omega}\rightarrow \mathfrak{B}'\cap \Omega$ of $\tau_{E'}$ and let $\xi$ be the tautological class of this $\PP^{k-r'-1}$-bundle. Then $E'|_{E'_{\mathfrak{B}'\cap \Omega}}=-\xi$ and so ${\tau_{\mathfrak{B}'\cap \Omega}}_{\ast}(\xi^{k-r'-1})=\mathfrak{B}'\cap \Omega$ by \cite[Proposition~3.1 (a)]{Fulton}. Therefore 
    \begin{align*}
    {\tau}_{\ast}(E_{E'}'^{k-r'-1})_{|\mathfrak{B}'\cap \Omega}
    &={(\tau_{\mathfrak{B}'\cap \Omega})}_{\ast}\left((E'|_{E'_{\mathfrak{B}'\cap \Omega}})^{k-r'-1}\right)\\
    &=(-1)^{k-r'-1}{(\tau_{\mathfrak{B}'\cap \Omega})}_{\ast}(\xi^{k-r'-1})\\
    &=(-1)^{k-r'-1}\mathfrak{B}'\cap \Omega.
    \end{align*}
    by \cite[Proposition~1.7]{Fulton}.

    On the other hand, we have the localization sequence 
    $$    CH_{r'}(\mathfrak{B}'\setminus \mathfrak{B}'\cap \Omega)
    \rightarrow CH_{r'}(\mathfrak{B}')
    \xrightarrow{\operatorname{res}} CH_{r'}(\mathfrak{B}'\cap \Omega)\rightarrow 0$$
    by \cite[Proposition~1.8]{Fulton}. Since $\operatorname{dim}(\mathfrak{B}'\setminus\mathfrak{B}'\cap \Omega)<r'$, we see that $\operatorname{res}$ is an isomorphism. Thus $\tau_{\ast}(E'^{k-r'})=(-1)^{k-r'-1}\mathfrak{B}'$.

    The projection formula then gives $$ H'^{k-j}(E'^j)=0\text{ for }1\leq j<k-r'$$ and, if $Z$ is $\varphi$-regular, $$H'^{r'}(E'^{k-r'})=(-1)^{k-r'-1}\operatorname{deg}(\mathfrak{B}').$$ By Definition \ref{definition of multidegree} we can write
    \begin{align*}
    \delta_{k-j}
    &=H^jH'^{k-j}\\
    &=(mH'-E')^jH'^{k-j}\\
    &=m^j\deg(Z)+
    \sum_{i=1}^{j}(-1)^i
    \binom ji m^{j-i}H'^{k-i}E'^i.
    \end{align*}
    Consequently,  
    $$\delta_{k-j}=m^j\operatorname{deg}(Z)
    \qquad\text{for }0\leq j<k-r'$$ 
    and, if $Z$ is $\varphi$-regular,  
    \begin{align*}
    \delta_{r'}
    &=\delta_{k-(k-r')}\\
    &=m^{k-r'}\operatorname{deg}(Z)+(-1)^{k-r'}(-1)^{k-r'-1}\operatorname{deg}(\mathfrak{B}')\\
    &=m^{k-r'}\operatorname{deg}(Z)-\operatorname{deg}(\mathfrak{B}').
    \end{align*}
    In particular, if $r+r'=k$, then $$n^{k-r}\operatorname{deg}(Y)-\operatorname{deg}(B)=\delta_{k-r}=\delta_{r'}=m^{k-r'}\operatorname{deg}(Z)-\operatorname{deg}(\mathfrak{B}')$$ and the proposition is proved.
    \end{proof}

\subsection{Special maps of quadrics}

\begin{pr}\label{equations relating k, r, r', n, m, i} Let $\varphi: Q^k\dashrightarrow Z$ be a special birational transformation of type $(n,m)$ into a $\varphi$-regular factorial prime Fano variety $Z\subset \PP^M$ of index $i_Z$. Then the following equations hold:
\begin{enumerate}
    \item $i_Z=km-(k-r-1)(mn-1)$
    \item $n(k-r-1)=k-(k-r'-1)=r'+1$
\end{enumerate}
\begin{proof}
    Immediate from Proposition \ref{equations in PicX} applied to $Y=Q^k$.
\end{proof}
\end{pr}

\begin{lem}\label{Chi(O_B(t))} Let $\varphi: Q^k\dashrightarrow Z$ be a special birational transformation of type $(n,m)$ into a $\varphi$-regular factorial prime variety $Z\subseteq \PP^M$. Then 
    \begin{equation*}
        H^i(Q^k,\mathcal{I}_{\mathfrak{B}/Q^k}(t))=0\text{ for all }i>0\text{ and for all }t\geq n-1.
    \end{equation*}
    In particular,
    \begin{align*}
        \chi(\ko_\mathfrak{B}(n-1))&=\binom{k+n}{n-1} -\binom{k-2+n}{n-3}+\lceil \frac{m-1}{m} \rceil -1\text{\quad and}\\
        \chi(\ko_\mathfrak{B}(n))&=\binom{k+1+n}{n} -\binom{k-1+n}{n-2}-M-1.
    \end{align*}
\end{lem}
\begin{proof} Since $Z\subseteq \PP^M$ is non-degenerate, normal and linearly normal, we have \begin{equation*}
    H^0(Q^k,\mathcal{I}_{\mathfrak{B}/Q^k}(n))=\CC^{M+1}
\end{equation*}
by \cite[Theorem~7.1.3]{dolgachev.classical}, and since $Z$ is $\varphi$-regular and factorial, we have 
\begin{equation*}
    H^0(Q^k,\mathcal{I}_{\mathfrak{B}/Q^k}(n-1))=\CC^{1-\lceil \frac{m-1}{m} \rceil}
\end{equation*} 
by Proposition \ref{relative n-secant variety}.

    Let $K:=K_{\operatorname{Bl}_{\mathfrak{B}}(Q^k)}$. Since $K\sim -kH+(k-r-1)E$ and $H'\sim nH-E$, for any $t\in\ZZ$ we have
    \begin{align*}
    tH-E&\sim K+tH-E-K\\
        &\sim K+tH+kH+(r-k)E\\
        &\sim K+tH+kH+(k-r)H'-(k-r)nH\\
        &\sim K+(t-((k-r)n-k))H+(k-r)H'.
    \end{align*}

    If $t\geq (k-r)n-k$ then $(t-((k-r)n-k))H$ is nef and $(k-r)H'$ is nef and big, and thus $(t-((k-r)n-k))H+(k-r)H'$ is also nef and big. Hence
    \begin{equation*}
        H^i(Q^k,\mathcal{I}_{\mathfrak{B}/Q^k}(t))=0\text{ for all }i>0\text{ and for all }t\geq (k-r)n-k
    \end{equation*} 
    by the Kawamata-Viehweg vanishing theorem (see for example \cite[Corollary~4.13]{fujita90}). Furthermore, the short exact sequence 
    \[0\rightarrow \mathcal{I}_{\mathfrak{B}/Q^k}(t) \rightarrow \ko_{Q^k}(t)\rightarrow \ko_{\mathfrak{B}}(t)\rightarrow 0\]
    yields the equation
    \begin{align*}
        \chi(\ko_\mathfrak{B}(t))&=\chi(\ko_{Q^k}(t))-\chi(\mathcal{I}_{\mathfrak{B}/Q^k}(t))\\
        &=h^0(Q^k,\ko_{Q^k} (t))-h^0(Q^k,\mathcal{I}_{\mathfrak{B}/Q^k}(t))\\
        &=\binom{k+1+t}{t} -\binom{k-1+t}{t-2}- h^0(Q^k,\mathcal{I}_{\mathfrak{B}/Q^k}(t)).
    \end{align*}

    Now observe that $t\geq (k-r)n-k$ if and only if $k-r'\geq n+1-t$ by Proposition \ref{equations relating k, r, r', n, m, i}. Thus, $n-1\geq (k-r)n-k$ if and only if $k-r'\geq 2$, which is true in our context, so the claim follows.
\end{proof}

\subsubsection{Low-dimensional cases}

\begin{pr}\label{table of possible tuples (k,r,r',n,m,i)} We have the following table with all possible tuples $(k,r,r',n,m,i_Z)$ for $k=3$ and $4$.
\begin{center}
\begin{tabular}{c|c|c|c|c|c}
$k$ & $r$ & $r'$ & $n $& $m$ & $i_Z$ \\ \hline
3 & 0 & 1 & 1 & 1 & 3 \\
3 & 0 & 1 & 1 & 2 & 4 \\
3 & 1 & 0 & 1 & 1 & 3 \\
3 & 1 & 1 & 2 & 1 & 2 \\
3 & 1 & 1 & 2 & 2 & 3 \\
3 & 1 & 1 & 2 & 3 & 4 \\
4 & 0 & 2 & 1 & 1 & 4 \\
4 & 0 & 2 & 1 & 2 & 5 \\
4 & 1 & 1 & 1 & 1 & 4 \\
4 & 2 & 0 & 1 & 1 & 4 \\
4 & 2 & 1 & 2 & 1 & 3 \\
4 & 2 & 1 & 2 & 2 & 5 \\
4 & 2 & 2 & 3 & 1 & 2 \\
4 & 2 & 2 & 3 & 2 & 3 \\
4 & 2 & 2 & 3 & 3 & 4 \\
4 & 2 & 2 & 3 & 4 & 5 \\
\end{tabular}
\end{center}
\end{pr}
\begin{proof}
    Immediate from Proposition \ref{equations relating k, r, r', n, m, i} and our setting.
\end{proof}

\subsubsection{Special linear maps}

\begin{pr}\label{special linear maps of Qk into hypersurfaces or Pk}
    Let $\varphi: Q^k\dashrightarrow Z$ be a special birational map of type $(1,m)$ where $Z\subset\PP^{k+1}$ is a non-degenerate factorial hypersurface or $Z=\PP^k$. Then $\varphi$ is an inner projection from a point, i.e, $\varphi$ is of type $(1,2)$, $Z=\PP^k$, $\mathfrak{B}=pt$ and $\mathfrak{B'}$ is a smooth quadric of codimension two.
\end{pr}
\begin{proof}
    If $Z\subset \PP^{k+1}$ is a non-degenerate factorial hypersurface, then $H^0(Q^k,\mathcal{I}_{\mathfrak{B}/Q^k}(1))=\langle x_0,\dots ,x_{k+1} \rangle$. Hence $\mathfrak{B}=\emptyset$, which is not possible. If $Z=\PP^k$ then, up to a change of basis, $H^0(\mathcal{I}_{\mathfrak{B}/Q^k}(1))=\langle x_0,\dots ,x_k \rangle$. Hence $\mathfrak{B}$ is the point $[0:\dots:0:1]$ and $\varphi$ is the projection from that point.
\end{proof}

\begin{cor}\label{special linear maps of Qk}
    Let $\varphi: Q^k\dashrightarrow Z$ be a special birational transformation of type $(1,m)$ into a $\varphi$-regular factorial prime Fano variety $Z$. Then $\varphi$ is of type $(1,2)$, $Z=\PP^k$, $\mathfrak{B}=pt$ and $\mathfrak{B'}$ is a smooth quadric of codimension two.
\end{cor}
\begin{proof} 
    Since $Z$ is $\varphi$-regular and factorial, $i_Z\leq k+1$, $n=1$ and $m\geq 1$, we have $i_Z=k$ or $k+1$ by Proposition \ref{equations relating k, r, r', n, m, i}. In other words, either $Z$ is a factorial quadric hypersurface in $\PP^{k+1}$ or $Z=\PP^k$. Then Proposition \ref{special linear maps of Qk into hypersurfaces or Pk} yields the claim.
\end{proof}

In contrast to Proposition \ref{special linear maps of Qk into hypersurfaces or Pk}, special birational maps of smooth quadrics into hypersurfaces or projective spaces cannot have a linear inverse.

\begin{pr}\label{m>1}
     Let $\varphi: Q^k\dashrightarrow Z$ be a special birational transformation of type $(n,m)$ into a non-degenerate $\varphi$-regular factorial hypersurface $Z\subset\PP^{k+1}$ or into $Z=\PP^k$. Then $m>1$.
\end{pr}
\begin{proof}
    If $0\neq s\in H^0(Q^k, \mathcal{I}_{\mathfrak{B}/Q^k} (n-1))$, then we can define $k+2$ independent non-zero sections $sx_0 , sx_1 , \dots, sx_{k+1}\in H^0(Q^k, \mathcal{I}_{\mathfrak{B}/Q^ k} (n))$, where $x_0,\dots, x_{k+1}$ are coordinates giving a basis of $ H^0(Q^k ,\ko_{Q^k}(1))$. Suppose that $Z$ is a hypersurface, i.e. $c=1$. Since $H^0(Q^k, \mathcal{I}_{\mathfrak{B}/Q^ k} (n))=\CC^{k+2}$, the Cartier divisor $\mathcal{V}(s)\subset Q^k$ must be contained in the base locus scheme $\mathfrak{B}$. This is not possible, since the codimension of $\mathfrak{B}$ in $Q^k$ is at least two. Now suppose that $Z=\PP^k$, i.e. $c=0$. Then $k+2\leq \operatorname{dim} (H^0(Q^k, \mathcal{I}_{\mathfrak{B}/Q^k} (n)))= k+1$, which is absurd. Thus, $H^0(Q^k, \mathcal{I}_{\mathfrak{B}/Q^k} (n-1))=0$ and so $m>1$ by Proposition \ref{relative n-secant variety}.
\end{proof}

\subsubsection{Special quadratic maps}

Now we describe special quadratic maps of the quadric threefold and fourfold.

\begin{lem} \label{intersection numbers for k=3} We list the intersection numbers $H^iE^{k-i}$ for $0\leq i\leq 3$. Here we denote by $g$ the geometric genus of $\mathfrak{B}$.
\begin{enumerate}
    \item $H^3=2$.
    \item $H^2 E=0$.
    \item $H E^2=-d$.
    \item $E^3= -3d -2g +2$.
\end{enumerate}
\end{lem}
\begin{proof}
    See for example \cite[Lemma~2.3]{prokhorov.zaidenberg2016}.
\end{proof}

\begin{pr}\label{special quadratic maps of Q3} Let $\varphi: Q^3\dashrightarrow Z$ be a special quadratic birational transformation into a $\varphi$-regular factorial prime Fano variety. 

    If $\varphi$ is of type $(2,1)$ then $Z=G(2,5)\cap \PP^6\subset\PP^9$ is smooth and $\mathfrak{B}$ is a twisted cubic.

    If $\varphi$ is of type $(2,2)$ then $Z=Q^3$ and $\mathfrak{B}$ is a rational normal quartic curve.

    If $\varphi$ is of type $(2,3)$ then $Z=\PP^3$ and $\mathfrak{B}$ is an elliptic quintic curve.
\end{pr}
\begin{proof} 

    We have $r=r'=1$ and $i_Z=m+1$ by Proposition \ref{table of possible tuples (k,r,r',n,m,i)}. We also have the multidegree equations
    \begin{align*}
        \operatorname{deg}(Z)&=\delta_3=H'^3=(2H-E)^3={14} -3d+2g,\\
        m\operatorname{deg}(Z)&=\delta_2 =HH'^2=H(2H-E)^2=8-d \quad\text{and}\\
        m^2\operatorname{deg}(Z)-\operatorname{deg}(\mathfrak{B}')&=\delta_1 =H^2H'=H^2(2H-E)=4.
    \end{align*}
    by Proposition \ref{multidegree in codimension two} and Lemma \ref{intersection numbers for k=3}. 

    If $m=1$ these equations yield $d=8-\operatorname{deg}(Z)$, $g=5-\operatorname{deg}(Z)$ and $\operatorname{deg}(\mathfrak{B}')=\operatorname{deg}(Z)-4>0$. Since $g\geq 0$, we thus obtain $(\operatorname{deg}(Z),d,g)=(5,3,0)$. Hence $\mathfrak{B}$ is a twisted cubic. 

    Observe that $Z$ is a prime factorial terminal Del Pezzo threefold (index two) by Corollary \ref{Z is terminal}. If we show that $Z$ is not a cone then $Z= G(2,5)\cap \PP^6\subset\PP^9$ by \cite[Theorem~1.2]{kuz.prok2023} since the embedding of $Z$ is given by the complete linear system $|H'|$. Moreover, this variety is smooth by \cite[Theorem~7.1 (i)]{kuz.prok2023}.
    
    Suppose that $Z$ is a cone in $\PP^M$. Then there exists a point $z_0\in Z$ such that $\langle z, z_0\rangle\subset Z$ for general $z\in Z$. Since $m=1$ then $\varphi^{-1}: Z\dashrightarrow Q^3$ is the restriction of a linear projection $\PP^M\overset{(L_0:\dots:L_4)}{\dashrightarrow}\PP^4$ with center a linear space $L:=\{L_0=\dots=L_4=0\}\subset \PP^M$ and $\mathfrak{B}'=L\cap Z$ scheme-theoretically. If $z_0\in \mathfrak{B}'$ then for general $z\in Z$ the line $\langle z, z_0\rangle$ must be contracted to a point by $\varphi^{-1}$, in contradiction with birationality. Hence $z_0\notin \mathfrak{B}'$. We claim that $Q^3$ must be a cone. Indeed, for $z\in Z\setminus \mathfrak{B}'$ general the vectors $\tilde{z}:=(L_0(z),\dots,L_4(z))$ and $\tilde{z}_0:=(L_0(z_0),\dots,L_4(z_0))$ are linearly independent in $\CC^5$ by birationality, and so $(L_0(\lambda z+\mu z_0),\dots,L_4(\lambda z+\mu z_0))=\lambda \tilde{z}+\mu \tilde{z}_0\neq \bar{0}$ for any $(\lambda:\mu)\in \PP^1$. Thus $\langle z, z_0\rangle\cap \mathfrak{B}'=\emptyset$. Therefore $\langle \varphi^{-1}(z), \varphi^{-1}(z_0)\rangle=\varphi^{-1}(\langle z, z_0\rangle)\subset Q^3$ is a line passing through $\varphi^{-1}(z_0)\in Q^3$. Since a general point in $Q^3$ corresponds to a general point in $Z$ via $\varphi$ the claim follows. Of course this contradicts the smoothness of $Q^3$, so $Z$ is not a cone.

    If $m=2$ then $i_Z=3$, i.e. $Z$ is a quadric hypersurface in $\PP^4$. Since a quadric hypersurface is factorial if and only if its rank is at least five, we see that $Z$ is smooth, i.e. $Z=Q^3$. Then the two first equations give $(\operatorname{deg}(Z),d,g)=(2,4,0)$. Since $\mathfrak{B}$ is non-degenerate by Corollary \ref{B is non-degenerate general conditions}, it must be a rational normal quartic curve.

    If $m=3$ then $i_Z=4$, i.e. $Z=\PP^3$. Then the two first multidegree equations give $(\operatorname{deg}(Z),d,g)=(1,5,1)$, finishing the proof.
\end{proof}

\begin{lem} \label{intersection numbers for k=4} We list the intersection numbers $H^iE^{k-i}$ for $0\leq i\leq 4$.
\begin{enumerate}
    \item $H^4=2$.
    \item $H^3 E=0$.
    \item $H^2 E^2=-d$.
    \item $H E^3= -4d-H_\mathfrak{B} K_\mathfrak{B} $.
    \item $E^4=-9d -4H_\mathfrak{B} K_\mathfrak{B}-c_2 (\mathfrak{B})$.
\end{enumerate}
\end{lem}
\begin{proof}
     See for example \cite[Lemma~2.3]{prokhorov.zaidenberg2016}.
\end{proof}

\begin{pr}\label{special quadratic maps of Q4} Let $\varphi: Q^4\dashrightarrow Z$ be a special quadratic birational transformation into a $\varphi$-regular factorial prime Fano variety. 

    If $\varphi$ is of type $(2,1)$ then $Z=G(2,5)\cap \PP^7\subset\PP^9$ is smooth and $\mathfrak{B}$ is a rational normal scroll in $\PP^4$.
    
    If $\varphi$ is of type $(2,2)$ then $Z=\PP^4$ and $\mathfrak{B}$ is a Veronese surface in $\PP^5$.    
\end{pr}
\begin{proof}
    We have $r=2$, $r'=1$ and $i_Z=2m+1$ by Proposition \ref{table of possible tuples (k,r,r',n,m,i)}. We also have the multidegree equations
    \begin{align*}
        m^2\operatorname{deg}(Z)&=\delta_2 =H^2H'^2=H^2(2H-E)^2=8-d \quad\text{and}\\
        m^3\operatorname{deg}(Z)-\operatorname{deg}(\mathfrak{B}')&=\delta_1 =H^3H'=H^3(2H-E)=4.
    \end{align*}
    by Proposition \ref{multidegree in codimension two} and Lemma \ref{intersection numbers for k=4}.

    If $m=1$ then $i_Z=3$. The surface $\mathfrak{B}$ spans a $\PP^4\subset \PP^5$ by Proposition \ref{relative n-secant variety}, so $d\geq 3$. Hence $4<\operatorname{deg}(Z)=8-d\leq 5$ by the equations, yielding $\operatorname{deg}(Z)=5$ and $d=3$. Therefore $\mathfrak{B}$ is a smooth rational normal cubic scroll in $\PP^4$ by \cite[Theorem~1]{eisenbud.harris.OnVarietiesOfMiniamlDegree}. A analogous proof to the one found in Proposition \ref{special quadratic maps of Q3} yields that $Z=G(2,5)\cap \PP^7\subset\PP^9$ is smooth.

    If $m=2$ then $i_Z=5$, i.e. $Z=\PP^4$. The first equation yield $d=4$. Since $\mathfrak{B}$ is non-degenerate by Corollary \ref{B is non-degenerate general conditions}, it is either a rational normal quartic scroll or a Veronese Surface by \cite[Theorem~1]{eisenbud.harris.OnVarietiesOfMiniamlDegree}. Using Lemma \ref{intersection numbers for k=4} we find $$1=\delta_4=H'^4=(2H-E)^4=28+4H_{\mathfrak{B}}K_{\mathfrak{B}}-c_2 (\mathfrak{B})$$ and $$2=\delta_3=HH'^3=H(2H-E)^3=8+H_{\mathfrak{B}}K_{\mathfrak{B}}.$$ It follows that $c_2(\mathfrak{B})=3$. Since a smooth rational normal scroll has second Chern number four, we conclude that $\mathfrak{B}$ is a Veronese surface.
\end{proof}

\section{Numerical classification in dimension four}\label{Numerical classification in dimension 4}

\subsection{Congruences of lines}

We review some key results from the theory of congruences of lines in $\PP^3$, which classically refers to the systematic study of smooth surfaces in $Q^4 \cong G(2,4)=\mathbb{G}(1,\PP ^3)$. For a good introduction to the subject, see \cite{arrondosols92}.

The Chow group of $Q^4$ is $CH(Q^4)=\ZZ Q^4\oplus \ZZ H \oplus (\ZZ P_1 \oplus\ZZ P_2)\oplus \ZZ l \oplus \ZZ pt$, where $H$ is the hyperplane class, $P_1$ and $P_2$ are the classes of planes from each of the rulings, $l$ is the class of a line, and $pt$ is the class of a point. The intersection pairing is:

\begin{center}
    \begin{align*}
        H^2=P_1&+P_2,\quad HP_i=l,\quad Hl=pt,\\
        &P_i^2=pt,\quad P_1P_2=0.\\        
    \end{align*}
\end{center}

Following \cite[p. 74]{gross.surfaces3n}, we denote by $\mathcal{E}$ and $\mathcal{E}'$ the so-called spinor bundles of $Q^4$. Under the isomorphism $Q^4 \cong G(2,4)$ they correspond to the tautological bundle $\mathcal{U}$ and dual of the tautological quotient bundle $\mathcal{Q}$ of $G(2,4)$. Hence we have a universal exact sequence
$$0\rightarrow \mathcal{E}\rightarrow \mathcal{O}_{Q^4}^{\oplus 4}\rightarrow (\mathcal{E}')^{\ast}\rightarrow 0.$$
We also have $c_1(\mathcal{E})=c_1(\mathcal{E}')=-H$, $c_2(\mathcal{E})=P_2$, $c_2(\mathcal{E}')=P_1$, $\mathcal{E}^{\ast}\cong \mathcal{E}(1)$ and $(\mathcal{E}')^{\ast}\cong \mathcal{E}'(1)$. Be aware that in the notation of \cite{arrondosols92}, $\mathcal{E}=E_2$ and $\mathcal{E}'=E_1$.

A complex is an effective Cartier divisor in $Q^4$. If $0\neq s\in H^0(Q^4, \ko(t))$ and $t\geq 1$, then the zero locus $V(s)\subset Q^4$ of the section $s$ is a complex whose degree is defined to be $t$. Clearly, all complexes are obtained in this way. If $t=1$, $2$ or $3$, we say that $V(s)$ is a linear, a quadratic, or a cubic complex, respectively. 

Let $S\subset \PP^5$ be a smooth surface of degree $d$ contained in $Q^4$. In classical terms, $S$ is a congruence of lines of degree $d$. We write the class of $S$ in the Chow ring as $aP_1 + bP_2 \in CH^2(Q^4)=\ZZ P_1 \oplus\ZZ P_2$ where $a,b\in \ZZ$. The pair $(a,b)$ is called the bidegree of $S$. Under the isomorphism $Q^4\cong \mathbb{G}(1,\PP ^3)$, the integer $a$ corresponds to the number of lines of the congruence passing through a fixed general point in $\PP^3$ and the integer $b$ corresponds to the number of lines of the congruence contained in a fixed general plane in $\PP^3$. Clearly, $d=a+b$ and $a,b\geq 0$. Also, observe that the duality isomorphism $\mathbb{G}(1,\PP ^3)\cong \mathbb{G}(1,{\PP ^3}^{\ast})$ maps a congruence of bidegree $(a,b)$ into an isomorphic congruence of bidegree $(b,a)$. We convey from now on that the bidegree $(a,b)$ of a congruence satisfies $a\leq b$. We denote by $H_S$ the restriction of $H$ to $S$, by $K_S$ the canonical divisor of $S$, and by $\pi$ the sectional genus of $S$.

We collect a few formulas computing important invariants of the congruence $S$. 

\begin{pr}\label{total chern class of normal bundle of S}
    The total Chern class of $N_{S/Q^4}$ is given by 
    \[c(N_{S/Q^4})=1+ (K_S +4H_S) t + (7d +4H_S K_S -c_2(S) + K_S ^2) t^2.\]
\end{pr}
\begin{proof}
    See the proof of \cite[Proposition~2.1]{arrondosols92}.
\end{proof}

\begin{cor}\label{euler characteristic of normal bundle of S}
    The Euler characteristic of $N_{S/Q^4}$ is given by
    \[\chi(N_{S/Q^4})= 6d -a^2-b^2 +2(2\pi-2)+2\chi (\ko_S).\]
\end{cor}
\begin{proof}
    Let $\mathbb{V}$ be a vector bundle over $S$. Then a Grothendieck-Riemann-Roch computation gives the following formula 
    \[ \chi(\mathbb{V})=\operatorname{rk}(\mathbb{V})\chi(\ko_S) +\frac{c_1(\mathbb{V})^2 -c_1(\mathbb{V})K_S}{2}-c_2(\mathbb{V}).\]
    The claim follows by taking $\mathbb{V}=N_{S/Q^4}$ and using Proposition \ref{total chern class of normal bundle of S}.
\end{proof}
    
\begin{cor}\label{square of K_S} The self-intersection number of $K_S$ is given by 
\[K_S ^2 = c_2(S)-4H_S K_S -7d + d^2 -2ab.\]
\end{cor}
\begin{proof}
    The second Chern class of $N_{S/Q^4}$ is identified with the degree of the self-intersection $S^2$. Thus, $c_2(N_{S/Q^4})=\operatorname{deg}(S^2)=\operatorname{deg}((aP_1+bP_2)^2)=a^2 + b^2=d^2 -2ab$. On the other hand $c_2(N_{S/Q^4})=7d +4H_S K_S -c_2(S) + K_S ^2$ by Proposition \ref{total chern class of normal bundle of S} and the claim follows.
\end{proof}

\subsection{Sectional genus of a congruence} Here we present some useful results on the sectional genus of $S$. 

Define the function $\pi_1(d)$ as
\begin{equation*}
  \pi_ 1(d) : =
    \begin{cases}
      \frac{d^2 -4d +8}{8} & \text{if }d=0 \text{ mod } 4 ; \\
      \frac{d^2 -4d +3}{8} & \text{if }d=1,3 \text{ mod } 4 ; \\
      \frac{d^2 -4d +4}{8} & \text{if }d=2 \text{ mod } 4.
    \end{cases}       
\end{equation*}
and the function $\rho_{a,1}(d)$ as 
\begin{equation*}
  \rho_{a,1}(d) : =
    \begin{cases}
      \frac{d^3 -12d^2 + 56d -96}{96} & \text{if }d=0 \text{ mod } 4;\\
      \frac{d^3 -12d^2 + 41d -30}{96} & \text{if }d=1 \text{ mod } 4;\\
      \frac{d^3 -12d^2 + 44d -48}{96} & \text{if }d=2 \text{ mod } 4;\\
      \frac{d^3 -12d^2 + 41d -42}{96} & \text{if }d=3 \text{ mod } 4.
    \end{cases}        
\end{equation*} 

\begin{thm}\label{sectional genus <= maximal sectional genus} If $S$ is non-degenerate and $d\geq 9$ then $\pi_ 1(d)\geq \pi $. 
\end{thm}
\begin{proof}
    See \cite[Theorem~2.3]{gross.degree10}.
\end{proof} 

\begin{thm}\label{sectional genus = maximal sectional genus implies h^0(I_B(2))>0} If $S$ is non-degenerate, $d\geq 9$ and $\pi = \pi_ 1(d)$ then $p_ a \geq \rho_{a,1}(d)$ and $S$ is contained in a quadratic complex. Furthermore, equality holds if and only if $S$ is also contained in an irreducible complex of degree $\lceil \frac{d}{4}\rceil$. 
\end{thm}
\begin{proof}
    See \cite[Theorem~2.6]{gross.degree10}.
\end{proof} 

The next result provides a formula relating the sectional genera of two congruences in \textit{liaison} via the complete intersection of two complexes.

\begin{pr}\label{genus formula for liaison of surfaces in Q4}
    Let $S$ and $S'$ be two smooth surfaces in $Q^4$ of degrees $d$ and $d'$ and sectional genera $\pi$ and $\pi'$, and let $V_1$ and $V_2$ be two complexes in $Q^4$ of degrees $r_1$ and $r_2$ such that $S\cup S'=V_1\cap V_2$. Then $d+d'=2r_1r_2$ and $\pi-\pi'=\frac{1}{2}(r_1+r_2-3)(d-d')$.
\end{pr}
\begin{proof}
    We can write $S\cup S'=Q^4\cap \bar{V_1}\cap \bar{V_2}$, where $\bar{V_1}$ and $\bar{V_2}$ are hypersurfaces in $\PP^5$ restricting to $V_1$ and $V_2$ in $Q^4$, respectively. In particular, $d+d'=2r_1r_2$ by Bézout's theorem.
    
    Let $Z:=V_1\cap V_2$ and let $C_S$, $C_{S'}$ and $C_Z$ be general hyperplane sections of $S$, $S'$ and $Z$, respectively. By Grothendieck duality we have the short exact sequence
    \begin{equation*}
        0\rightarrow \omega_S(4-r_1-r_2)\rightarrow\ko_Z\rightarrow \ko_{S'}\rightarrow 0. 
    \end{equation*}    
    Restricting this exact sequence to hyperplane sections and taking the Euler characteristic yields $\chi(\ko_{C_Z})=\chi(\omega_{C_S}(3-r_1-r_2))+\chi(\ko_{C_{S'}})$ since $\omega_{C_S}(3-r_1-r_2)=(\omega_S(4-r_1-r_2))_{|C_S}$ by adjunction. On the other hand, we have $\chi(\omega_{C_S}(3-r_1-r_2))=\operatorname{deg}(\omega_{C_S}(3-r_1-r_2))+1-g(C_S)=(2\pi-2)+d(3-r_1-r_2)+1-\pi$ and $\chi(\ko_{C_{S'}})=1-g(C_{S'})=1-\pi'$ by Riemann-Roch. Hence
    \begin{equation*}
        \chi(\ko_{C_Z})=\pi-\pi'+d(3-r_1-r_2).
    \end{equation*} 
    By symmetry, we also have 
    \begin{equation*}
        \chi(\ko_{C_Z})=\pi'-\pi+d'(3-r_1-r_2).
    \end{equation*}
    
    Thus, $0=\chi(\ko_{C_Z})-\chi(\ko_{C_Z})=2(\pi-\pi')+(d-d')(3-r_1-r_2)$ and the proposition follows.
\end{proof}

\subsection{Special cubic maps}

In this section we treat the case of a special cubic map of $Q^4$. First we give a bound for the degree of the corresponding base locus scheme and write various of its geometric invariants as functions of that degree.

\begin{lem}\label{congruences of bidegree (a,b) with a<=1}
    Let $S\subset Q^4$ be a smooth surface of bidegree $(a,b)$. If $a=0$ then $b=1$ and $S$ is a plane (in the same ruling as $P_2$). If $a=1$ then $b\in\{1,2,3\}$. If $b=1$ then $S$ is $\PP^1\times \PP^1$ embedded in $\PP^3$ via $|L_1+L_2|$; if $b=2$ then $S$ is $\operatorname{Bl}_p(\PP^2)$ embedded in $\PP^4$ via $|2H_{\PP^2}-E|$; if $b=3$ then $S$ is the Veronese surface in $\PP^5$.
\end{lem}
\begin{proof}
    The first claim follows from \cite[Proposition~1.1]{gross.surfaces3n}. If $a=1$ then $b\leq 3$ by \cite[Theorem~3.15]{gross.distribution} and duality, and the corresponding models for $S$ are found in \cite{arrondosols92}.
\end{proof}

\begin{pr}\label{invariants of B in terms of d}
    Let $\varphi: Q^4\dashrightarrow Z$ be a special birational map of type $(3,m)$ and base locus scheme $\mathfrak{B}$ into a $\varphi$-regular factorial prime Fano variety $Z$. Then the multidegree of $\varphi$ is 
    \[(2,6,18-d=m^2 \operatorname{deg}(Z)-\operatorname{deg}(\mathfrak{B}'),m \operatorname{deg}(Z),\operatorname{deg}(Z))\] 
    and the degree $d$ and bidegree $(a,b)$ of the non-degenerate surface $\mathfrak{B}$ satisfy the following bounds:
    \[\frac{26}{3}-\frac{m \operatorname{deg}(Z)}{6}\leq d\leq 17 \quad\text{and}\quad 1<a\leq b\leq 3a.\]
    Furthermore, the following equations hold:
    \begin{enumerate}
        \item $H_{\mathfrak{B}}K_{\mathfrak{B}}=5d+m \operatorname{deg}(Z)-54$.
        \item $c_2(\mathfrak{B})=25d+(8m-1)\operatorname{deg}(Z)-270$.
        \item $\pi=3d-26+\frac{m \operatorname{deg}(Z)}{2}$.
        \item $12\chi (\ko_{\mathfrak{B}})=K_{\mathfrak{B}}^2 +c_2(\mathfrak{B})=d^2+23d+(12m-2)\operatorname{deg}(Z)-2ab-324 
        $.  
    \end{enumerate}
\end{pr}
\begin{proof} 
    By definition $\operatorname{deg}(Z)=\delta_{4}=(nH-E)^4$, $m \operatorname{deg}(Z)=\delta_{3}=H(nH-E)^3$ and $0<\delta_{2}=H^2(3H-E)^2$. Applying Lemma \ref{intersection numbers for k=4} we easily obtain the expressions in (\textit{a}) and (\textit{b}) and the inequality $0<\delta_2=18-d$. Also, we know $r=r'=2$ by Proposition \ref{table of possible tuples (k,r,r',n,m,i)}, so we also have $\delta_{2}=m^2 \operatorname{deg}(Z)-\operatorname{deg}(\mathfrak{B}')$ by Remark \ref{multidegree in codimension two}.

    To prove (\textit{c}), we use the adjunction formula $2\pi -2 = H_\mathfrak{B} K_\mathfrak{B} + H_\mathfrak{B}^2$ together with (\textit{a}). In particular, we obtain the lower bound for $d$ since $ \pi\geq 0$. Finally, (\textit{d}) follows from Noether's formula and Corollary \ref{square of K_S}.

    The base locus scheme $\mathfrak{B}$ is non-degenerate by Corollary \ref{B is non-degenerate general conditions}. In particular, $(a,b)$ satisfies $1<a$. Indeed, the only non-degenerate smooth surface in $Q^4$ with bidegree $(1,b)$ is the Veronese surface in $\PP^5$, with $b=3$, by Lemma \ref{congruences of bidegree (a,b) with a<=1}. However, its sectional genus is zero as we know. But in that case $0=\pi=3\times 4-26+\frac{m \operatorname{deg}(Z)}{2}$ by $(\textit{c})$, so $m \operatorname{deg}(Z)=28$ which cannot be satisfied by any prime Fano variety of dimension four in our setting. Finally, observe that since $a\leq a+b=d\leq 17<19$ then $b\leq 3a$ by \cite[Theorem~3.15]{gross.distribution} and duality.
\end{proof}

\begin{cor}\label{Z is nodal}
    With the same hypotheses of Proposition \ref{invariants of B in terms of d}, the varieties $Z$ and $\mathfrak{B}'_{\operatorname{red}}$ have at most isolated singularities. Furthermore, the singularities of $Z$, if any, are nodal.
\end{cor}
\begin{proof}
    Recall that $E'\subset \operatorname{Bl}_{\mathfrak{B}}(Y)$ is a prime divisor and $-K_{\operatorname{Bl}_{\mathfrak{B}}(Y)}\sim 4H-E\sim H+H'$ by Proposition \ref{equations in PicX}. In particular, $\operatorname{Bl}_{\mathfrak{B}}(Y)$ is Fano since the embedding $\operatorname{Bl}_{\mathfrak{B}}(Y)\overset{(\sigma,\tau)}{\hookrightarrow} Q^4\times Z$ that identifies the blow-up with the graph $\Gamma_{\varphi}$ pullbacks the very ample line bundle $\mathcal{O}_{Q^4\times Z}(H,H')$ to $H+H'$. On the other hand, the morphism $\tau: \operatorname{Bl}_{\mathfrak{B}}(Y)\rightarrow Z$ is a Fano-Mori contraction of type $(3,2)$ (namely, divisorial with $\operatorname{dim}(\tau(\operatorname{Exc(\tau)}))=2$). Indeed, it is a Fano-Mori contraction since it is projective and birational with $\operatorname{Bl}_{\mathfrak{B}}(Y)$ a Fano manifold and $Z$ is normal, and it is of type $(3,2)$ since $\tau$ is the blow-up of the fourfold $Z$ along the two-dimensional scheme $\mathfrak{B}'$, yielding $E'=Exc(\tau)$ and $\mathfrak{B}'_{\operatorname{red}}=\tau(E')=\tau(\operatorname{Exc(\tau)})$. Finally, observe that two-dimensional fibers in $\tau$ are necessarily isolated since $E'$ is prime and $\mathfrak{B}'_{\operatorname{red}}$ is a surface. Then the claim follows by \cite[Theorem, p.~256]{AWI}.
\end{proof}

\begin{rem}
    A nodal singularity on an $n$-dimensional variety is terminal if and only if $n\geq 3$. Hence Corollary \ref{Z is nodal} proves terminality of $Z$ in the case of special cubic transformations of $Q^4$.
\end{rem}

Now we will analyze separately the cases where $m=1$, $2$ and $3$, following the notation of Proposition \ref{invariants of B in terms of d}. 

\subsubsection{Cubo-linear case} Here $Z\subset \PP^M$ is a prime factorial terminal Mukai fourfold (index two) by Corollary \ref{Z is terminal}. Hence the genus $g(Z):=1+\frac{\operatorname{deg}(Z)}{2}\in\{3,4,5,6,7,8,9,10\}$ and $M=g(Z)+2$ by \cite[Theorem~1.1 and Lemma~6.1 (a)]{kuz.prok2023} since the embedding of $Z$ is given by the complete linear system $|H'|$ (the genus $3$ case is treated separately. In that case $Z$ is a quartic hypersurface in $\PP^5$).

\begin{pr}\label{chi(d,g) for (3,1) map} 
  The Euler characteristic of $\mathfrak{B}$ is $\chi(\ko_{\mathfrak{B}})=3d+2g(Z)-37$.
\end{pr}
\begin{proof}
    It is well-known that $Z$ is non-degenerate and linearly normal in $\PP^{g(Z)+2}$ for any $g(Z)$. Hence
    \begin{align*}
        \chi(\ko_\mathfrak{B}(2))&=\binom{7}{2} -\binom{5}{0}-1=19\quad\text{and}        \\
        \chi(\ko_\mathfrak{B}(3))&=\binom{8}{3} -\binom{6}{1}-g(Z)-3=47-g(Z).
    \end{align*}
    by Lemma \ref{Chi(O_B(t))}. The expression for $\chi(\ko_{\mathfrak{B}})$ follows from a Riemann-Roch computation.
\end{proof}

\begin{pr}\label{candidate surfaces for (3,1) maps}
Let $\varphi:Q^4\dashrightarrow Z$ be a special cubo-linear birational transformation into a $\varphi$-regular factorial prime Mukai fourfold $Z\subset \PP^{g(Z)+2}$ of genus $g(Z)$. Then $g(Z)\in\{6,7,10\}$.

If $g(Z)=6$ then $Z=\operatorname{Cone}(G(2,5))\cap \PP^8\cap Q^9\subset \PP^{10}$, where the vertex of the cone is not contained in $Q^9$, and $\mathfrak{B}$ is the blow-up of a K3 surface $S_{6}$ of genus $6$ in $\PP^6$ at one point, embedded in $\PP^5$ via the linear system $|H_{S_{6}}-E|$.

If $g(Z)=7$ then $Z=OGr_{+}(5,10)\cap \PP^9\subset \PP^{15}$ in the spinor embedding and $\mathfrak{B}$ is the blow-up $\widetilde{\PP^2}(y_1,\dots,y_{11})$, embedded in $\PP^5$ via the linear system $|5H_{\PP^2}-2E_1-2E_2-E_3-\dots-E_{11}|$.

If $g(Z)=10$ then $Z=(\frac{G_2}{P_2})\cap \PP^{12}\subset \PP^{13}$ in the adjoint embedding and $\mathfrak{B}$ is the outer projection of a smooth Del Pezzo sextic in $\PP^6$.
\end{pr}
\begin{proof}
    Recall that $\mathfrak{B}$ is a non-degenerate smooth surface such that 
    \[9-\frac{g(Z)}{3}\leq d\leq 17,\quad 1<a\leq b\leq 3a,\quad \pi=3d+g(Z)-27\quad\text{and}\]    
    \begin{equation}\label{12 divides chi(d,a,b) for (3,1) map}
        12\mid d^2 +23d +20g(Z)-2ab-344
    \end{equation}
    by Proposition \ref{invariants of B in terms of d}.
    
    In particular, $d\geq 8$ for $g(Z)\in\{4,5\}$, $d\geq 7$ for $g(Z)\in \{6,7,8\}$ and $d\geq 6$ for $g(Z)\in \{9,10\}$. 
    
    Case 1. $g(Z)=3$. 
    
    In this case $Z$ is a quartic hypersurface in $\PP^5$. Since $m>1$ for special birational maps into non-degenerate hypersurfaces by Proposition \ref{m>1} we can discard this case.
    
    Case 2. $g(Z)=4$.
    
    If $d\in \{11,15\}$ then no pair $(a,b)\in (\ZZ^2)_{1<a\leq b\leq 3a}$ satisfies \eqref{12 divides chi(d,a,b) for (3,1) map}. 
    
    If $d \in\{13, 14\}$ we have $\pi > \pi_ 1 (d)$. This contradicts Theorem \ref{sectional genus <= maximal sectional genus}. 
    
    If $d\in\{12, 16, 17\}$ we have $\pi = \pi_ 1 (d)$. Moreover, $\rho_a=\chi(\ko_{\mathfrak{B}})-1< \rho_{a,1}$ for $d=16$ and $17$. If $d=12$ then $6-\operatorname{deg}(\mathfrak{B}')=\operatorname{deg}(Z)-\operatorname{deg}(\mathfrak{B}')=\delta_2=18-d=18-12=6$, i.e. $\operatorname{deg}(\mathfrak{B}')=0$, which is not possible.
    
    If $d=8$ then $(a,b)=(4,4)$ and $\pi=3\times 8+ 4-27=1$. However, a smooth surface of this type has sectional genus equal to $3$, $4$, $5$ or $9$ according to \cite{arrondosols92}.  

    If $d=9$ then $(a,b)=(3,6)$ or their duals and $\pi=3\times 9+ 4-27=4$. A smooth surface of this type has null Euler characteristic by the proof of \cite[Theorem~4.2]{gross.surfaces3n} (alternatively, see \cite[Table~1]{gross.degree10}). However, Proposition \ref{chi(d,g) for (3,1) map} computes $\chi(\ko_{\mathfrak{B}})=3\times 9+2\times 4-37=-2$. 

    If $d=10$ then $(a,b)=(3, 7)$ and $\pi=3\times 10+ 4-27=7$. However, a smooth surface of this type has sectional genus equal to $6$ by the proof of \cite[Theorem~4.3]{gross.surfaces3n}.

    Case 3. $g(Z)=5$.

    If $d\in \{8, 9, 11, 12, 14, 15, 17\}$ then no pair $(a,b)\in (\ZZ^2)_{1<a\leq b\leq 3a}$ satisfies \eqref{12 divides chi(d,a,b) for (3,1) map}. 
    
    If $d \in\{13, 16\}$ we have $\pi > \pi_ 1 (d)$. This contradicts Theorem \ref{sectional genus <= maximal sectional genus}. 

    If $d=10$ then $(a,b)=(5,5)$ and $\pi=3\times 10+ 5-27=8$. A smooth surface of this type exists, according to \cite{gross.degree10}. However, $8-\operatorname{deg}(\mathfrak{B}')=\operatorname{deg}(Z)-\operatorname{deg}(\mathfrak{B}')=\delta_2=18-d=18-10=8$, i.e. $\operatorname{deg}(\mathfrak{B}')=0$, which is not possible.

    Case 4. $g(Z)=6$.

    If $d\in \{7, 10, 11, 13, 15, 16\}$ then no pair $(a,b)\in (\ZZ^2)_{1<a\leq b\leq 3a}$ satisfies \eqref{12 divides chi(d,a,b) for (3,1) map}. 
    
    If $d \in\{12, 14, 17\}$ we have $\pi > \pi_ 1 (d)$. This contradicts Theorem \ref{sectional genus <= maximal sectional genus}. 
   
    If $d=8$ then $(a,b)=(2,6)$. A smooth surface of this type has null Euler characteristic by \cite[Table~1]{gross.degree10}. However, Proposition \ref{chi(d,g) for (3,1) map} computes $\chi(\ko_{\mathfrak{B}})=3\times 8+2\times 6-37=-1$. 

    If $d=9$ then $(a,b)=(4,5)$ and $\pi=3\times 9+6-27=6$. In this case $\mathfrak{B}$ is the blow-up of a K3 surface of genus $6$ at a point according to \cite{verra88} (see footnote in pg. 53 in \cite{arrondosols92}).
    
    Case 5. $g(Z)=7$.

    If $d\in \{7, 11, 15\}$ then no pair $(a,b)\in (\ZZ^2)_{1<a\leq b\leq 3a}$ satisfies \eqref{12 divides chi(d,a,b) for (3,1) map}.
    
    If $d \in\{ 9, 10, 12, 13, 14, 16, 17\}$ we have $\pi > \pi_ 1 (d)$. This contradicts Theorem \ref{sectional genus <= maximal sectional genus}. 

    If $d=8$ then $(a,b)=(4,4)$ and $\pi=3\times 8+ 7-27=4$. In this case $\mathfrak{B}$ is the blow-up of $\PP^2$ at $11$ points according to \cite{arrondosols92}.

    Case 6. $g(Z)=8$.

    If $d\in \{7, 8, 9, 11, 12, 14, 15, 17\}$ then no pair $(a,b)\in (\ZZ^2)_{1<a\leq b\leq 3a}$ satisfies \eqref{12 divides chi(d,a,b) for (3,1) map}. 
    
    If $d \in\{  10, 13, 16\}$ we have $\pi > \pi_ 1 (d)$. This contradicts Theorem \ref{sectional genus <= maximal sectional genus}. 

    Case 7. $g(Z)=9.$

    If $d\in \{6, 7, 10, 11, 13, 15, 16\}$ then no pair $(a,b)\in (\ZZ^2)_{1<a\leq b\leq 3a}$ satisfies \eqref{12 divides chi(d,a,b) for (3,1) map}. 
    
    If $d \in\{ 9, 12, 14, 17\}$ we have $\pi > \pi_ 1 (d)$. This contradicts Theorem \ref{sectional genus <= maximal sectional genus}. 

    If $d=8$ then $(a,b)=(2,6)$ and $\pi=3\times8+9-27=6$. However, a smooth surface of this type has sectional genus $3$ according to \cite{arrondosols92}.
    
    Case 8. $g(Z)=10$.

    If $d\in \{7, 11, 15\}$ then no pair $(a,b)\in (\ZZ^2)_{1<a\leq b\leq 3a}$ satisfies \eqref{12 divides chi(d,a,b) for (3,1) map}. 
    
    If $d \in\{ 9, 10, 12, 13, 14, 16, 17\}$ we have $\pi > \pi_ 1 (d)$. This contradicts Theorem \ref{sectional genus <= maximal sectional genus}. 

    If $d=6$ then $(a,b)=(3,3)$, $\pi=3\times 6+ 10-27=1$ and $c_2(\mathfrak{B})=6$ by Proposition \ref{invariants of B in terms of d}. In this case $\mathfrak{B}$ is a Del Pezzo sextic according to \cite{arrondosols92}.

    If $d=8$ then $(a,b)=(4,4)$ and $\pi=3\times8+10-27=7$. However, a smooth surface of this type has sectional genus $3$, $4$, $5$ or $9$ according to \cite{arrondosols92}.
    
    Recall that $Z$ has at most isolated nodal singularities by Corollary \ref{Z is nodal}, so it is a local complete intersection. Hence, for $g(Z)=6$, $7$ and $10$, $Z$ has the presentation described in the statement of the proposition by \cite[Theorem~1.1 (b)]{bay.kuz.mac2026}. 
\end{proof}

\subsubsection{Cubo-quadric case} Here $Z\subset \PP^M$ is a prime factorial terminal Del Pezzo fourfold (index three) by Corollary \ref{Z is terminal}. Hence $\operatorname{deg}(Z)\in\{3,4,5\}$ and $M=\operatorname{deg}(Z)+2$ by \cite[Theorem~1.2, Proposition~2.2 and Remark~2.3]{kuz.prok2023} since the embedding of $Z$ is given by the complete linear system $|H'|$.

\begin{pr}\label{candidate surfaces for (3,2) maps}
Let $\varphi:Q^4\dashrightarrow Z$ be a special cubo-quadric birational transformation into a $\varphi$-regular factorial prime Del Pezzo fourfold $Z\subset \PP^{\operatorname{deg}(Z)+2}$. Then $\operatorname{deg}(Z)\in\{3,4\}$.

If $\operatorname{deg}(Z)=3$ then $Z=Z_3\subset \PP^5$ is a cubic hypersurface and $\mathfrak{B}$ is the blow-up of a K3 surface $S_{8}$ of genus $8$ in $\PP^8$ at one point, embedded in $\PP^5$ via the linear system $|H_{S_8}-2E|$. This is a surface of type $Z_{B}^{10}$.

If $\operatorname{deg}(Z)=4$ then $Z=Z_{(2,2)}\subset\PP^6$ is the complete intersection of two quadrics and $\mathfrak{B}$ is the blow-up $\widetilde{\PP^2}(y_1,\dots,y_{12})$, embedded in $\PP^5$ via the linear system $|6H_{\PP^2}-2E_1-\dots -2E_5-E_6-\dots-E_{12}|$.
\end{pr}
\begin{proof} Recall that $\mathfrak{B}$ is a non-degenerate smooth surface such that 
    \[\frac{26-\operatorname{deg}(Z)}{3}\leq d\leq 17,\quad 1<a\leq b\leq 3a,\quad \pi=3d+\operatorname{deg}(Z)-26\quad\text{and}\]    
    \begin{equation}\label{12 divides chi(d,a,b) for (3,2) map}
        12\mid d^2 +23d +22 \operatorname{deg}(Z)-2ab-324
    \end{equation}
    by Proposition \ref{invariants of B in terms of d}. In particular, $d\geq 8$ for $\operatorname{deg}(Z)\in \{3,4\}$ and $d\geq 7$ for $\operatorname{deg}(Z)=5$.
    
    Case 1. $\operatorname{deg}(Z)=3$.
    
    If $d\in \{8,9,13,17\}$ then no pair $(a,b)\in (\ZZ^2)_{1<a\leq b\leq 3a}$ satisfies \eqref{12 divides chi(d,a,b) for (3,2) map}. 

    If $d \in\{14,15\}$ we have $\pi > \pi_ 1 (\mathfrak{d})$. This contradicts Theorem \ref{sectional genus <= maximal sectional genus}.
    
    If $d\in\{11,12,16\}$ we get $\pi = \pi_ 1 (d)$. Then Theorem \ref{sectional genus = maximal sectional genus implies h^0(I_B(2))>0} implies that $\mathfrak{B}$ is contained in a quadric complex. This is not possible by Proposition \ref{relative n-secant variety}. 
    
    If $d=10$ then $(a,b)=(4,6)$ and $\pi=3\times10-23=7$. In this case $\mathfrak{B}$ is of type $ Z_{B}^{10}$, according to \cite{gross.degree10}. The description of $\mathfrak{B}$ as the tangential projection of a K3 surface of genus $8$ follows from Proposition \ref{blow-up morphism of S} in the next section.

    Case 2. $\operatorname{deg}(Z)=4$.
    
    If $d\in \{10,11,13,15,16\}$ then no pair $(a,b)\in (\ZZ^2)_{1<a\leq b\leq 3a}$ satisfies \eqref{12 divides chi(d,a,b) for (3,2) map}.

    If $d\in\{12,14,17\}$ we have $\pi > \pi_ 1 (d)$. This contradicts Theorem \ref{sectional genus <= maximal sectional genus}.

    If $d =8$ then $(a,b)=(2,6)$ and $\pi=3\times8-22=2$. However, a smooth surface of this type has sectional genus $3$ according to \cite{arrondosols92}.
    
    If $d =9$ then $(a,b)=(4,5)$ and $\pi=3\times 9-22=5$. In this case $\mathfrak{B}$ is the blow-up of $\PP^2$ at $12$ points according to \cite{verra88} (see foonote in pg. 53 in \cite{arrondosols92}).

    Case 3. $\operatorname{deg}(Z)=5$.
    
    If $d\in \{8, 9, 11, 12, 13, 14, 15, 17\}$ then no pair $(a,b)\in (\ZZ^2)_{1<a\leq b\leq 3a}$ satisfies \eqref{12 divides chi(d,a,b) for (3,2) map}.

     If $d \in\{10, 16\}$ we have $\pi > \pi_ 1 (\mathfrak{d})$. This contradicts Theorem \ref{sectional genus <= maximal sectional genus}. 
    
    If $d =7$ then $(a,b)=(2,5)$. However, no smooth surfaces of this type exist according to \cite{arrondosols92}.

    For $\operatorname{deg}(Z)=3$ and $4$, $Z$ has the presentation described in the statement of the proposition by \cite[Theorem~1.2]{kuz.prok2023}. 
\end{proof}

\subsubsection{Cubo-cubic case}

\begin{pr}\label{candidate surface for (3,3) map} Let $\varphi:Q^4\dashrightarrow Z_2$ be a special cubo-cubic birational transformation into a factorial quadric hypersurface $Z_2\subset \PP^5$. Then $\mathfrak{B}$ is the blow-up of a K3 surface $S_{7}$ of genus $7$ in $\PP^7$ at two points, embedded in $\PP^5$ via the linear system $|H_{S_{7}}-E_1-E_2|$ such that $Q^4$ is the only quadric containing it. We call this a surface of type $^{II} Z_{E}^{10}$.

Since $Z_2$ is factorial, $\operatorname{rk}(Z_2)\geq 5$.
\end{pr}
\begin{proof}
    Recall that $\mathfrak{B}$ is a non-degenerate smooth surface such that 
    \[8\leq d\leq 17,\quad 1<a\leq b\leq 3a,\quad \pi=3d-23\quad\text{and}\]    
    \begin{equation}\label{12 divides chi(d,a,b) for (3,3) map}
        12\mid d ^2 +23d -2ab -256
    \end{equation}
    by Proposition \ref{invariants of B in terms of d}.

    If $d\in \{8, 9, 11, 12, 14, 15, 17\}$ then no pair $(a,b)\in (\ZZ^2)_{1<a\leq b\leq 3a}$ satisfies \eqref{12 divides chi(d,a,b) for (3,3) map}. 

    If $d=13$ we have $\pi > \pi_ 1 (\mathfrak{d})$. This contradicts Theorem \ref{sectional genus <= maximal sectional genus}.
    
    If $d=16$ we get $\pi = \pi_ 1 (d)$. Then Theorem \ref{sectional genus = maximal sectional genus implies h^0(I_B(2))>0} implies that $\mathfrak{B}$ is contained in a quadric complex. This is not possible by Proposition \ref{relative n-secant variety}. 

    If $d=10$ then $(a,b)=(5,5)$, $\pi=3\times 10-23=7$ and $c_2(\mathfrak{B})=26$ by Proposition \ref{invariants of B in terms of d}. In this case $\mathfrak{B}$ is the blow-up of a K3 surface of genus $7$ at two points by \cite[Table~1]{gross.degree10}. Furthermore, it is not contained in a quadric complex by Proposition \ref{relative n-secant variety}.
\end{proof}

\subsubsection{Cubo-quartic case}

\begin{pr}\label{geometry of surface of degree 11}
     Suppose that $S\subset Q^4$ is a smooth surface of bidegree $(5,6)$, sectional genus $9$ and $\chi(\mathcal{O}_S)=3$. Then $S$ is a non-degenerate linearly normal minimal elliptic surface of Kodaira dimension one with structure map $|K_{S}|:S\rightarrow \PP^1$. Its invariants are
    \[
    \begin{array}{cccccccccc}
        d &\pi &\rho_g &\rho_a & q& K_{S}^2 & H_SK_{S} & c_2(S) & \chi(\ko_{S}) &(a,b) \\
        \hline  11 & 9 & 2 & 2 & 0 & 0 & 5 & 36 & 3 & (5,6)
    \end{array}
    \]
\end{pr}
\begin{proof}
    Adjunction, Corollary \ref{square of K_S} and Noether's formula give $H_SK_S=5$, $K_S^2=0$ and $c_2(S)=36$. Also, \cite[Proposition~1.1 (b)]{gross.surfaces3n} implies that $S$ is non-degenerate.

    Let $C\subset S$ be a general hyperplane section. Then $C$ is a smooth non-degenerate curve in $\PP^4$. We claim that it is linearly normal. Indeed, if it were not, then the complete linear system $|\mathcal{O}_C(1)|$ would embed $C$ as a smooth non-degenerate curve of degree $11$ and genus $9$ in a projective space of dimension at least five, contradicting Castelnuovo's genus bound equal to $8$ for degree $11$ in $\PP^5$ (see for example \cite{har1981}). 
    
    Non-degeneracy of $S$ yields the exact sequence $$0\rightarrow H^0(\PP^5,\mathcal{I}_{S/\PP^5}(1))=0\rightarrow H^0(\PP^5,\mathcal{O}_{\PP^5}(1))\rightarrow H^0(S,\mathcal{O}_S(1))$$
    and linear normality of $C$ yields the exact sequence $$0\rightarrow H^0(S,\mathcal{O}_S)=\CC\rightarrow H^0(S,\mathcal{O}_S(1))\overset{\operatorname{res}}{\rightarrow} H^0(C,\mathcal{O}_C(1))=\CC^5.$$
    Therefore
    \begin{align*}
        6&=  h^0(\PP^5,\mathcal{O}_{\PP^5}(1))\\
        &\leq h^0(S,\mathcal{O}_S(1))\\
        &= \operatorname{dim}(\operatorname{ker}\operatorname{res})+\operatorname{dim}(\operatorname{im}\operatorname{res})\\
        &=h^0(S,\mathcal{O}_S)+\operatorname{dim}(\operatorname{im}\operatorname{res})\\
        &\leq h^0(S,\mathcal{O}_S)+h^0(C,\mathcal{O}_C(1))=1+5=6.
    \end{align*}
    Thus $h^0(S,\mathcal{O}_S(1))=6$, so $S$ is linearly normal. 

    We have $\chi(\ko_C(1))=3$ and $\chi(\ko_S(1))=6$ by Riemann-Roch, so $h^1(\ko_C(1))=2$ and $h:=h^1(\ko_S(1))=h^2(\ko_S(1))$. Now consider the long exact sequence
    \begin{align*}
        0&\rightarrow H^0(\ko_S)=\CC\rightarrow H^0(\ko_S(1))=\CC^6\overset{\operatorname{res}}{\rightarrow} H^0(\ko_{C}(1))=\CC^5\\
        &\rightarrow H^1(\ko_S)=\CC^q\rightarrow H^1(\ko_S(1))=\CC^{h}\rightarrow H^1(\ko_{C}(1))=\CC^2\\
        &\rightarrow H^2(\ko_S)=\CC^{\rho_g}\rightarrow H^2(\ko_S(1))=\CC^{h}\rightarrow  H^2(\ko_{C}(1))=0
    \end{align*}
    and notice that $H^1(\ko_S)\rightarrow H^1(\ko_S(1))$ is an injective map since $\operatorname{res}$ is surjective.
    
    We claim that $h=0$. Indeed, if there exists a non-zero effective divisor in $S$ equivalent to $K_S-H_S$ then $0< H_S(K_S-H_S)=5-11=-6$, a contradiction. Thus $H^2(\ko_S(1))^{\ast}=H^0(\omega_S(-1))=0$ by Serre duality and the claim follows. Therefore $q=0$ and $\rho_g=2$.

    Write $|K_{S}|=F+|M|$, where $F$ is the fixed part of the canonical pencil and $M$ is its mobile part. Then $|M|$ gives a map $S\dashrightarrow \PP^1$. We claim that the base locus scheme of $|M|$ is empty or a single reduced point. Indeed, since this pencil has no fixed component its base locus scheme is zero-dimensional of length $M^2\geq0$. If $F=0$ then $M^2=K_S^2=0$, so the base locus scheme is empty; if $F\neq 0$ then $H_SM=H_S(K_S-F)=5-H_SF\leq 4$, so $$11M^2=H_S^2M^2\leq (H_SM)^2\leq 4^2=16$$ by the Hodge-index theorem, and thus $M^2=0$ or $1$. Hence the claim follows.
    
    If necessary, resolve the base locus scheme of $|M|$ and take its Stein-factorization. We thus obtain a morphism $\widetilde{S}\rightarrow B$ over $\PP^1$ with connected fibers. The preceding analysis implies that $\widetilde{S}=S$ or $\widetilde{S}$ is the blow-up of $S$ at a single point and $B$ is a smooth curve. By \textit{generic smoothness}, a general fiber over $B$ is a smooth curve. It cannot be rational, for then $\widetilde{S}$ would be ruled over $B$, and so $2=\rho_a(S)=\rho_a(\widetilde{S})=-g(B)\leq 0$. In particular, any such fiber is mapped onto a curve via $\widetilde{S}\rightarrow S$.
    
    We claim that the finite morphism $C\rightarrow \PP^1$ is an isomorphism. Indeed, decompose a general fiber $\widetilde{D}\subset\widetilde{S}$ over $\PP^1$ as a sum $\widetilde{D}_1+\widetilde{D}_2+\dots+\widetilde{D}_r$ of non-rational smooth curves $\widetilde{D}_i$, where $r:=[K(C):K(\PP^1)]\geq 1$. This can be accomplished by taking a point in $\PP^1$ outside the union of the branch locus of $B\rightarrow \PP^1$ and the image of the points in $B$ where generic smoothness of $\widetilde{S}\rightarrow B$ fails. Let $ D, D_1,\dots, D_S\subset S$ be the images of $\widetilde{D},\widetilde{D}_1,\dots ,\widetilde{D}_r\subset \widetilde{S}$ under $\widetilde{S}\rightarrow S$. Suppose $r>1$. Then $D\sim M$ and one of the curves $D_i$ must be rational, since $$\sum_{i=1}^rH_SD_i=H_SD=H_S(K_S-F)\leq H_SK_S=5.$$ This is not possible since $\widetilde{D}_i$ is birational to $D_i$. Therefore $r=1$, proving the claim.

    The conclusion is this: the closure of the general fiber of $|M|:S\dashrightarrow \PP^1$, or equivalently, the general member of $|M|$ is irreducible and its normalization has positive genus, hence $$3\leq H_SM=H_S(K_S-F)\leq H_SK_S= 5.$$

    Let us suppose that $M$ is one such curve.

    If $H_SM=4$ then $F$ is a line. $K_S^2=0$ and adjunction for $F$ yield $MF=-2-2F^2$ and $M^2=4+3F^2\in \{0,1\}$. Thus $F^2=-1$, $MF=0$ and $M^2=1$. Adjunction for $M$ gives $2\rho_a(M)-2=2M^2+MF=2$, i.e. $\rho_a(M)=2$.

    Since $M$ is an integral Cartier divisor in $S$ its dualizing sheaf $\omega_M$ is invertible and $\operatorname{deg}(\omega_M(-H_S))=-2$, so $H^1(\mathcal{O}_M(H_S))=0$ by Serre duality. Then Riemann–Roch for singular curves \cite[Ch.~IV, Exercise~1.9 (d)]{hartshorne} yields
    $$h^0(\mathcal O_M(H_S))=H_SM+1-\rho_a(M)=3.$$
    
    Thus $M$ is a plane quartic, and so $\rho_a(M)=3$. Contradiction.

    If $H_SM=3$ then $H_SF=2$ and $M$ is a plane cubic. Indeed, a non-planar cubic curve is necessarily a twisted cubic by \cite[Theorem~1]{eisenbud.harris.OnVarietiesOfMiniamlDegree}, which is smooth and rational, a contradiction. Thus $\rho_a(M)=1$. Then adjunction for $M$ yields $0=2M^2+MF$. Since $M^2\in\{0,1\}$ and $MF\geq 0$ we see that $M^2=MF=0$. Hence $F^2=K_S^2-M^2-2MF=0$ and $K_SF=F^2+MF=0$, and thus $\rho_a(F)=1$. 
    
    Adjunction also says that if $F$ is a smooth conic then $\rho_a(F)=0$, if it is two distinct lines $\ell_1 +\ell_2$ then $\rho_a(F)=\ell_1\ell_2-1\leq 0$, and if it is a double line $2\ell$ then $\rho_a(F)=\ell^2-1\leq 0$. Contradiction.

    Hence $H_SM=5$, i.e. $F=0$. Since $K_S^2=0$, this means that $|K_S|=|M|$ has no base points. Thus $|K_S|:S\rightarrow \PP^1$ is a fibration where the general fiber is a smooth curve of degree $5$ and genus $1$ by adjunction for $K_S$, i.e. it is a quintic elliptic fibration. Moreover, since $|K_S|$ is base-point free then $K_S$ is nef, so the existence of an exceptional curve $E\subset S$ yields $K_SE=-1$ by adjunction, a contradiction. Therefore $S$ is minimal. 
    
    Finally, we compute the Kodaira dimension of $S$ as follows. By the paragraph above we know $$\omega_S\cong |K_S|^ {\ast} \mathcal{O}_{\PP^1}(1) \quad\text{and}\quad|K_S|_{\ast}\mathcal{O}_S\cong \mathcal{O}_{\PP^1}.$$
    Then $$H^0(S,\omega_S^{\otimes m})\cong H^0(\PP^1,|K_S|_{\ast}|K_S|^{\ast}\mathcal{O}_{\PP^1}(m))\cong  H^0(\PP^1,\mathcal{O}_{\PP^1}(m))$$ for any $m\geq 1$ by the projection formula. In particular, the $m$-th plurigenus of $S$ is $m+1$. Thus $\operatorname{Kod}(S)=1$.
\end{proof}

\begin{rem}
    We have not proved that smooth surfaces as in Proposition \ref{geometry of surface of degree 11} exist. This will be done in $\S~4$.
\end{rem}

\begin{pr}\label{candidate surface for (3,4) map}
Let $\varphi:Q^4\dashrightarrow \PP^4$ be a special cubo-quartic birational transformation. Then $\mathfrak{B}\subset Q^4$ is a surface as in Proposition \ref{geometry of surface of degree 11}. 
\end{pr}
\begin{proof}  Recall that $\mathfrak{B}$ is a non-degenerate smooth surface such that 
    \[8\leq d\leq 17,\quad 1<a\leq b\leq 3a,\quad \pi=3d-24\quad\text{and}\]    
    \begin{equation}\label{12 divides chi(d,a,b) for (3,4) map}
        12\mid d^2 +23d -2ab -278
    \end{equation}
    by Proposition \ref{invariants of B in terms of d}.

    If $d\in \{9, 10, 13, 16, 17\}$ then no pair $(a,b)\in (\ZZ^2)_{1<a\leq b\leq 3a}$ satisfies \eqref{12 divides chi(d,a,b) for (3,4) map}. 

    If $d\in \{14,15\}$ we get $\pi = \pi_ 1 (d)$. Then Theorem \ref{sectional genus = maximal sectional genus implies h^0(I_B(2))>0} implies that $\mathfrak{B}$ is contained in a quadric complex. This is not possible by Proposition \ref{relative n-secant variety}. 

    If $d=8$ then $(a,b)=(3,5)$, $\pi=3\times 8-24=0$. However, a smooth surface of this type has sectional genus $4$ according to \cite{arrondosols92}.

    If $d=12$ then $(a,b)=(5,7)$ and $H_\mathfrak{B}K_{\mathfrak{B}}=10$ and $K_{\mathfrak{B}}^2=11$ by Proposition \ref{invariants of B in terms of d}. Hence $12\times 11 =H_\mathfrak{B}^2K_{\mathfrak{B}}^2\leq (H_\mathfrak{B}K_{\mathfrak{B}})^2=10^2$ by the Hodge-index theorem, which is absurd.

    If $d=11$ then $(a,b)\in\{(3,8),(5,6)\}$. A smooth surface in $Q^4$ of bidegree $(3,\eta)$ has $\eta\leq 7<9$ by \cite[Theorem~4.4]{gross.surfaces3n}. Thus, $\mathfrak{B}$ is a smooth surface with $(a,b)=(5,6)$ and $\pi=3\times 11-24=9$. Furthermore, $\chi(\ko_{\mathfrak{B}})=3$ by Proposition \ref{invariants of B in terms of d}. Then the claim follows by Proposition \ref{geometry of surface of degree 11}.
\end{proof}

\section{Effective classification}\label{Effective classification}

\begin{pr}
    The special quadric transformations of $Q^3$ and $Q^4$ exist with $Z$ smooth.
\end{pr}
\begin{proof}
    Just take a general hyperplane section of the codomain of the corresponding special quadric transformations of $\PP^4$ and $\PP^5$ in \cite{alzati.sierra}.
\end{proof}

\begin{pr}\label{scripts for (3,1) maps}
    The special cubo-linear transformations $Q^4$ exist with $Z$ smooth.
\end{pr}
\begin{proof} 
If $g(Z)=6$ the following \texttt{Macaulay2} script gives an example (see also \cite[Fano GM-22]{Fano4foldsK3type}):
\begin{verbatim}
    needsPackage"Cremona";
    needsPackage"MultiprojectiveVarieties";
    needsPackage"K3Surfaces";
    S0=K3 6;
    IS0=ideal S0;
    p=point S0;
    Ip=ideal p;
    f=rationalMap(Ip,1)|IS0;
    S=projectiveVariety image f
    S!
    IS=ideal S;
    Q=random(2,S)
    Q!
    IQ=ideal Q;
    g=trim(rationalMap(IS,3)|IQ);
    IZ=image g;
    Z=projectiveVariety IZ
    Z!
    f=g||(IZ);
    isBirational f
\end{verbatim}
If $g(Z)=7$ the following \texttt{Macaulay2} script gives an example:
\begin{verbatim}
    needsPackage"Cremona";
    needsPackage"MultiprojectiveVarieties";
    needsPackage"SpecialFanoFourfolds";
    S=surface{5,9,2}
    S!
    IS=ideal S;
    Q=random(2,S)
    Q!
    IQ=ideal Q;
    g=trim(rationalMap(IS,3)|IQ);
    IZ=image g;
    Z=projectiveVariety IZ
    (dim Z, degree Z, sectionalGenus Z)
    JZ=ideal jacobian IZ;
    ISingZ=JZ+IZ;
    SingZ=projectiveVariety ISingZ
    f=g||(IZ)
    isBirational f
\end{verbatim}   
If $g(Z)=10$ the following \texttt{Macaulay2} script gives an example:
\begin{verbatim}
    needsPackage"Cremona";
    needsPackage"MultiprojectiveVarieties";
    needsPackage"SpecialFanoFourfolds";
    S'=surface{3,3};
    p=point (ambient S')\(S');
    f= rationalMap p|S';
    S=image f
    S!
    IS=ideal S;
    Q=random(2,S)
    Q!
    IQ=ideal Q;
    g=trim(rationalMap(IS,3)|IQ);
    IZ=image g;
    Z=projectiveVariety IZ
    (degree Z, sectionalGenus Z)
    JZ=ideal jacobian IZ;
    ISingZ=JZ+IZ;
    SingZ=projectiveVariety ISingZ
    f=g||(IZ)
    isBirational f
\end{verbatim}
\end{proof}

\begin{pr}\label{scripts for (3,2) maps}
    The special cubo-quadric transformations of $Q^4$ exist with $Z$ smooth.
\end{pr}
\begin{proof}
    If $\operatorname{deg}(Z)=3$ the following \texttt{Macaulay2} script gives an example (see also \cite[Fano C-9]{Fano4foldsK3type}):
\begin{verbatim}
    needsPackage"Cremona";
    needsPackage"MultiprojectiveVarieties";
    needsPackage"K3Surfaces";
    S0=K3 8;
    IS0=ideal S0;
    p=point S0;
    Tp=tangentSpace(S0,p);
    ITp=ideal Tp;
    h=rationalMap(ITp)|IS0;
    S=projectiveVariety image h
    S!
    IS=ideal S;
    Q=random(2,S)
    Q!
    IQ=ideal Q;
    g=trim(rationalMap(IS,3)|IQ);
    IZ=image g;
    Z=projectiveVariety IZ
    Z!
    f=g||(IZ)
    isBirational f
\end{verbatim}
If $\operatorname{deg}(Z)=4$ the following \texttt{Macaulay2} script gives an example:
\begin{verbatim}
    needsPackage"Cremona";
    needsPackage"MultiprojectiveVarieties";
    needsPackage"SpecialFanoFourfolds";
    S=surface{6,7,5}
    S!
    IS=ideal S;
    Q=random(2,S)
    Q!
    IQ=ideal Q;
    g=trim(rationalMap(IS,3)|IQ);
    IZ=image g;
    Z=projectiveVariety IZ
    Z!
    f=g||(IZ)
    isBirational f
\end{verbatim}
\end{proof}

\begin{pr}\label{script for (3,3) map}
    The special cubo-cubic transformation of $Q^4$ exists with $Z_2$ smooth.
\end{pr}
\begin{proof} The following \texttt{Macaulay2} script gives an example (see also \cite[Fano K3-33]{Fano4foldsK3type}):
    \begin{verbatim}
    needsPackage"Cremona";
    needsPackage"MultiprojectiveVarieties";
    needsPackage"K3Surfaces";
    KIII = K3(7,5,0)
    S0=KIII(1,0)
    p=point S0;
    q=point S0;
    L=linearSpan{p,q};
    S=image rationalMap L_S0
    S!
    IS=ideal S;
    Q=random(2,S)
    Q!
    IQ=ideal Q;
    g=trim(rationalMap(IS,3)|IQ);
    IQ'=image g;
    Q'=projectiveVariety IQ'
    Q'!
    f=g||(IQ');
    isBirational f
    \end{verbatim}
\end{proof}

In the script below we follow the construction of the elliptic surface of degree $11$ in $Q^4$ that can be found in Proposition \ref{existence of elliptic surface of degree 11}.

 \begin{pr}\label{script for (3,4) map}
    The special cubo-quartic transformation of $Q^4$ exists.
    \end{pr}
\begin{proof} The following \texttt{Macaulay2} script gives an example:
\begin{verbatim}
    needsPackage"Cremona"
    needsPackage"MultiprojectiveVarieties"
    needsPackage"SpecialFanoFourfolds"
    S'=surface{4,9}
    S'!
    IS'=ideal S';
    Q=random(2,S')
    Q!
    IQ=ideal Q;
    V1=random(3,S')
    V2=random(3,S')
    (degree V1, degree V2)
    V1==V2
    R=Q*V1*V2
    IR=ideal R;
    IS=quotient(IR,IS');
    S=projectiveVariety IS
    S!
    hilbertPolynomial(S, Projective=>false)
    euler S
    HH^1(sheaf variety S)
    f=trim(rationalMap(IS,3)|IQ)
    isBirational f
\end{verbatim}
\end{proof}

\begin{proof}[(Proof of Theorem \ref{classification for Q^3} and Theorem \ref{classification for Q^4})] It follows from Proposition \ref{table of possible tuples (k,r,r',n,m,i)}, Corollary \ref{special linear maps of Qk}, Proposition \ref{special quadratic maps of Q3}, Proposition \ref{special quadratic maps of Q4}, Proposition \ref{candidate surfaces for (3,1) maps}, Proposition \ref{candidate surfaces for (3,2) maps}, Proposition \ref{candidate surface for (3,3) map}, Proposition \ref{geometry of surface of degree 11}, Proposition \ref{candidate surface for (3,4) map}, Proposition \ref{scripts for (3,1) maps}, Proposition \ref{scripts for (3,2) maps}, Proposition \ref{script for (3,3) map} and Proposition \ref{script for (3,4) map}.
\end{proof}

\subsection{The geometry of the cubo-quadric and cubo-cubic transformations}

\subsubsection{Smoothness criteria}
We ask the following natural question:

\textit{Do all surfaces described in Theorem \ref{classification for Q^4} induce special birational transformations of the smooth quadric fourfold?}

Let $S$ be of type $Z_{B}^{10}$ or $^{II} Z_{E}^{10}$. We want to study the question above for these two families of surfaces, as they are non-minimal K3 surfaces that behave similarly.

\begin{pr}\label{S induces a special birational transformation} The linear system of cubic complexes passing through $S$ induces a special birational map $\varphi$ from $Q^4$ into a cubic $Z_3\subset \PP ^5$ if $S$ is of type $Z_{B}^{10}$ and a quadric $Z_2\subset\PP ^5$ of rank $\geq 3$ if $S$ is of type $^{II} Z_{E}^{10}$ and $S$ is the base locus scheme of $\varphi$. 
\end{pr}
\begin{proof}
    Let $\mathcal{E}$ and $\mathcal{E}'$ be the so-called spinor bundles of $Q^4$.
    
    If $S$ is of type $Z_{B}^{10}$ then its ideal sheaf has resolution\footnote{Following our convention $a\leq b$ for a bidegree $(a,b)$, the ideal sheaf resolution of this surface in \cite[Proposition~4.3]{gross.degree10} should be replaced by the one here so that the bidegree is $(4,6)$, and not $(6,4)$.}
    \[0\rightarrow \mathcal{E}'(-3)\oplus \mathcal{E}'(-3)\oplus \ko_{Q^4}(-4)\rightarrow \ko_{Q^4}(-3)^{\oplus 6} \rightarrow \mathcal{I}_{S/Q^ 4}\rightarrow 0,\]
    and if $S$ is of type $^{II} Z_{E}^{10}$ then its ideal sheaf has resolution
    \[0\rightarrow \mathcal{E}(-3)\oplus \mathcal{E}'(-3)\oplus \ko_{Q^4}(-4)\rightarrow \ko_{Q^4}(-3)^{\oplus 6} \rightarrow \mathcal{I}_{S/Q^ 4}\rightarrow 0\]
    by \cite[Proposition~4.3]{gross.degree10}. 
    
    An easy computation shows $H^0(Q^4 , \mathcal{I}_{S/Q^ 4} (3))= H^0(Q^4 , \ko_{Q^4} ^{\oplus 6})= \CC ^6$. Hence, the linear system $|H^0 (Q^4, \mathcal{I}_{S/Q^ 4} (3))|$ defines a rational map $\varphi: Q^4 \dashrightarrow \PP^5 $. Moreover, since the map $\ko_{Q^4}(-3)^{\oplus 6} \rightarrow\mathcal{I}_{S/Q^4 }$ is surjective, the $6$ cubic polynomial equations defining a basis of $H^0(Q^4 , \mathcal{I}_{S/Q^ 4} (3))$ also generate a homogeneous ideal in the coordinate ring of $Q^4$ with associated ideal sheaf $\mathcal{I}_{S/Q^ 4}$, or equivalently, closed subscheme $S$. In other words, $S$ is the scheme-theoretic intersection of the basis elements of the linear system defining $\varphi$. This shows that $\varphi$ is special with base locus scheme $S$.

    Consider the resolution $(X,\sigma,\tau)$ of $\varphi$. Then the linear system $|3H-E|$ defines a morphism $\tau: X\rightarrow \PP ^5$ extending $\varphi$ via $\sigma $. If we substitute the numerical data of $S$ into the equations of Lemma \ref{intersection numbers for k=4}, we get $(3H-E)^4 = 3$ if $S$ is of type $Z_{B}^{10}$ and $(3H-E)^4 = 2$ if $S$ is of type $^{II} Z_{E}^{10}$. Hence, $\varphi$ is birational and the image $Z:=\operatorname{im}(\varphi)=\operatorname{im}(\tau)$ is a hypersurface of degree $(3H-E)^4$ in $\PP^5$.
\end{proof}

A quadric hypersurface in $\PP^5$ of rank $\geq 3$ is normal by \cite[Ch.~II Exercise~6.5]{hartshorne}, but a cubic hypersurface in $\PP^5$ may very well have non-normal singularities. We rule out non-normality for $Z=\operatorname{im}\varphi\subset \PP^5$ for both cases with the following argument.

\begin{lem}\label{planes in P5}
    Let $B\subseteq\PP^5$ be a closed subset. If $\operatorname{dim} B= 3$ then for any plane $\Pi\subset \PP^5$ the intersection $B\cap \Pi$ is non-empty and if $\Pi$ is general then it is zero-dimensional. If $\operatorname{dim} B\leq 2$ then a general plane $\Pi\subset \PP^5$ avoids $B$.
\end{lem}
\begin{proof}
    Without loss of generality, we may assume that $B$ is irreducible. Consider the correspondence $I:=\{(b,\Pi)\in B\times G(3,6): b\in \Pi\}$. It comes equipped with two projections $\pi_1:I\rightarrow B$ and $\pi_2:I\rightarrow G(3,6)$. Since $B$ is closed we have that $\pi_2$ is proper. Also, for any $b\in B$ and $\Pi\in  G(3,6)$ we have $\pi_1^{-1}(b)\cong G(2,5)$ and $\pi_2^{-1}(\Pi)\cong B\cap \Pi$. In particular, $I$ is irreducible and so $\operatorname{dim}I=\operatorname{dim}B+6$ by the theorem of the dimension of the fibers. If $\operatorname{dim} B= 3$ then $\operatorname{dim} I=9$ and $\operatorname{dim}(\Pi)+\operatorname{dim}(B)=2+3=5=\operatorname{dim}(\PP^5)$ for any $\Pi\in G(3,6)$. In particular, the projective dimensions theorem implies that $\pi_2:I\rightarrow G(3,6)$ is surjective. Thus, fibers of $\pi_2$ must be non-empty and zero-dimensional over a non-empty open subset of $G(3,6)$. If $\operatorname{dim} B\leq 2$ then $\operatorname{dim} \pi_2(I)\leq 8<9=\operatorname{dim}G(3,6)$, and thus $\pi_2(I)$ is a proper closed subset of $G(3,6)$. This finishes the proof of the Lemma.  
\end{proof}
\begin{pr}
    $\operatorname{codim}_Z \operatorname{Sing}(Z)\geq 2$. In particular, $Z$ is normal.
\end{pr}
\begin{proof}
    Let us show that a general plane $\Pi\subset \PP^5$ cuts $Z$ in a smooth curve. To show this, we first claim that the closed set $W=\{z\in Z : \operatorname{\tau}^{-1}(z)\geq 1\}$ has $\operatorname{codim}_Z W\geq2$. Indeed, $W\subsetneq Z$ because $\tau:X\rightarrow Z$ is birational. If a component $W_0\subseteq W$ has $\operatorname{codim}_Z W_0=1$, then it would be dominated by a component of $\tau^{-1}(W_0)$ of dimension $\geq 3+1=4$ which then necessarily coincides with $X$. This is absurd since $\tau$ is dominant over $Z$, so the claim follows. Consider three general hyperplanes $L_1,L_2,L_3\subset\PP^5$ and define $\Pi:=L_1\cap L_2\cap L_3$, $\Gamma:=\Pi\cap Z$ and $\Gamma':=\tau^{-1}(\Pi)=\tau^{-1}(L_1)\cap \tau^{-1}(L_2)\cap \tau^{-1}(L_3)$ scheme-theoretically. Then we may assume $\Pi\cap W=\emptyset$ by Lemma \ref{planes in P5}. In fact, we may also assume that $\Gamma$ is a curve and $\Gamma'$ is smooth of dimension one, not necessarily irreducible. Indeed, Bertini's theorem on smooth hyperplane sections \cite[Ch.~II Theorem~8.18]{hartshorne} applied to $Z_{\operatorname{reg}}$ produces a smooth curve $\Gamma^{\circ}:=\Pi\cap Z_{\operatorname{reg}}$, Lemma \ref{planes in P5} implies $\Pi\cap \operatorname{Sing}(Z)$ is finite or empty and $\Pi\cap Z$ is purely one-dimensional. Therefore $\Gamma=\overline{\Gamma^{\circ}}$ is irreducible and generically reduced of dimension one. In particular $\Gamma$ is reduced because it is a hypersurface in the plane $\Pi$. On the other hand, the general form of Bertini's theorem guarantees that $\Gamma'$ is smooth of dimension one since $|H'|$ is base-point free. Even more, we may assume that $\Gamma$ meets the largest open subset $U\subseteq Z$ on which $\tau$ is an isomorphism. Indeed, $Z\setminus U$ is closed in $\PP^5$ and $\operatorname{dim}(Z\setminus U)\leq3$, so $\Gamma\cap (Z\setminus U)=\Pi\cap (Z\setminus U)$ is finite or empty by Lemma \ref{planes in P5}. 
    
    The analysis above suffices to deduce that $\Gamma'$ is irreducible too. Indeed, the morphism $\tau_{|\Gamma'}:\Gamma'\rightarrow \Gamma$ is finite because $\Gamma\cap W\subset \Pi\cap W=\emptyset$. In particular, any component of $\Gamma'$ dominates $\Gamma$ via $\tau$. Also, recall that the general point $p\in \Gamma$ has exactly one preimage under $\tau$ since $\Gamma\cap U\neq \emptyset$. If there are two or more components of $\Gamma'$ then they are disjoint by smoothness, so we would have $\sharp\tau^{-1}(p)\geq 2$, which is absurd. Therefore $\tau_{|\Gamma}:\Gamma'\rightarrow \Gamma$ is a finite and birational morphism from the smooth curve $\Gamma$ onto the curve $\Gamma$, i.e. it is the normalization morphism. We show smoothness of $\Gamma$ now. Since $\Gamma'$ is a complete intersection of divisors in $|H'|$ the adjunction formula yields $2g(\Gamma')-2=(K_X+3H')H'^3=(-H-H'+3H')H'^3=(-H+2H')H'^3=-H(3H-E)^3+2\operatorname{deg}Z=-6+2\operatorname{deg}Z$ by Lemma \ref{intersection numbers for k=4}, so
    \[
    g(\Gamma')=\operatorname{deg}Z-2=
        \begin{cases}
    1 & \text{if } \operatorname{deg}Z=3  \\
    0 & \text{if } \operatorname{deg}Z=2.
    \end{cases}
    \]

    Since 
    \[
    \rho_a(\Gamma)=\frac{(\operatorname{deg}Z-1)(\operatorname{deg}Z-2)}{2}=
        \begin{cases}
    1 & \text{if } \operatorname{deg}Z=3  \\
    0 & \text{if } \operatorname{deg}Z=2
    \end{cases}
    \]
    we have $g(\Gamma')=\rho_a(\Gamma)$. On the other hand, since $\Gamma'$ is the normalization of $\Gamma$, we know $g(\Gamma')=\rho_a(\Gamma)+\operatorname{length}(\mathcal{K})$, where $\mathcal{K}:=\operatorname{coker}(\mathcal{O}_{\Gamma}\rightarrow {(\tau_{|\Gamma'})}_{\ast}(\mathcal{O}_{\Gamma'}))$ is a sheaf whose support is $\operatorname{Sing}(\Gamma)$. Hence $\operatorname{Sing}(\Gamma)=\emptyset$, i.e. $\Gamma$ is smooth.

    Finally, suppose that there exists a prime divisor $D$ of $Z$ that is contained in $\operatorname{Sing}(Z)$. Then $\Pi$ and $D$ meet by Lemma \ref{planes in P5}. Let $F$ be the equation of the hypersurface $Z$. Then $F_{|\Pi}$ is the equation of the smooth curve $\Gamma=\Pi\cap Z$. However, we have $d(F_{|\Pi})_p={dF_p}_{|T_p\Pi}=0$ for any point $p\in \Gamma\cap D=\Pi\cap D\neq \emptyset$, which is not possible. Hence, the divisor $D$ cannot exist. Since $Z$ is a hypersurface of $\PP^5$, we conclude that it is normal by \cite[Ch.~II Proposition~8.23]{hartshorne}.
\end{proof}

We need to find conditions on $S$ that ensure that $Z$ is smooth. As a first step we study the trisecant locus of $S$, i.e. $\operatorname{Trisec}(S):=\operatorname{Sec}_3(S,\PP^5)\subseteq \PP^5$ (see Definition \ref{n-secants}), which will help us understand the geometry of the map $\varphi: Q^4 \dashrightarrow Z$. 

Observe that $\operatorname{Trisec}(S) \subseteq  Q^4$ since $S\subset Q^4$ and any line intersecting a quadric hypersurface in more than two points (counted with multiplicity) is actually contained in it. 

\begin{pr}\label{dim Trisec >= 3} We have $\operatorname{dim}(\operatorname{Trisec}(S)) \geq 3$ and $S\subset \operatorname{Trisec}(S)\subseteq Q^4$. In particular, $S$ has a trisecant line.
\end{pr}
\begin{proof}
    In \cite[Theorem~1]{bauer98} I. Bauer gives the classification of smooth, non-degenerate, connected complex surfaces $\Sigma$ in $\PP^5$ which are not scrolls and such that $\operatorname{dim}(\operatorname{Trisec}(\Sigma))\leq 2$, or equivalently, such that $\operatorname{Trisec}(\Sigma)\cap \Sigma\neq \Sigma$. There are just eight cases in her classification, none of which can be our surface $S$. Thus, the trisecant variety of $S$ must have dimension at least $3$.
\end{proof}

\begin{pr}\label{true trisecants}
    All trisecants of $S$ necessarily intersect $S$ in a zero-dimensional scheme of length exactly $3$. 
\end{pr}
\begin{proof}
    Let $c_1,\dots, c_6$ be cubic equations giving a basis of $H^0(Q^4 , \mathcal{I}_{S/Q^ 4} (3))$ and let $q$ be the equation of the quadric $Q^4$. Also, denote by $C_i$ the cubic in $\PP^5$ determined by $c_i$. Then the homogeneous ideal $\langle q, c_1, c_2, \dots ,c_6 \rangle$ in $\CC[z_0, \dots, z_5]$ cuts the surface $S$ in $\PP^5$ scheme-theoretically, i.e., $S=\bigcap_{i=1}^{6} C_i \cap Q^4$. Now let $\ell$ be a trisecant line of $S$. If $J$ is the homogeneous ideal of $\ell$ in $\CC[z_0, \dots, z_5]$, then $\frac{\CC[z_0, \dots, z_5]}{J + \langle c_i \rangle}\rightarrow \frac{\CC[z_0, \dots, z_5]}{J + \langle q, c_1, c_2, \dots ,c_6\rangle}$ is surjective. Hence, the induced map on local rings $\ko_{p,\ell\cap C_i} \rightarrow \ko_{p,\ell\cap S}$ is surjective for all $p\in \operatorname{supp}(\ell\cap S)$ and all $i$. In particular, $\operatorname{length}(\ell\cap S )\leq \operatorname{length}(\ell\cap C_i)$ if $\ell\nsubseteq C_i$. Of course, there is at least one $i$ such that $\ell\nsubseteq C_i$. Otherwise, we would have $\ell\subseteq \bigcap_{i=1}^{6} C_i \cap Q^4=S$, which is not possible by the definition of trisecant line. Thus, for such $i$ we have $3\leq \operatorname{length}(\ell\cap S )\leq \operatorname{length}(\ell\cap C_i)\leq 3$, i.e. $\operatorname{length}(\ell\cap S )=3$.
\end{proof}

We study now the structure of the birational morphism $\tau$ with elementary techniques from the minimal model program (MMP). A reference for this subject is \cite{Debarre_Higuer}.

\begin{pr}\label{tau is contraction of extremal ray}
  The numerical class of the strict transform of any trisecant line of $S$ spans an extremal ray $R$ in the Mori cone $\overline{NE}(X)$. The ray $R$ is not nef and $H'$ is a good supporting divisor. In fact, $\tau$ is the contraction morphism induced by $R$. This contraction is divisorial with exceptional locus $\operatorname{Exc}(\tau)=\widetilde{\operatorname{Trisec}(S)}$, the strict transform of ${\operatorname{Trisec}(S)}$ under $\sigma$.
\end{pr}
\begin{proof} 
    The numerical and rational equivalence relations for algebraic cycles of $Q^4$ coincide, so $N_1(Q^4)=CH^3(Q^4)=\ZZ l$. Let $f$ be the numerical class of a one-dimensional fiber of the blow-up $\sigma: X\rightarrow Q^4$ and denote $\sigma^{\ast}l\in N_1(X)$ by $l$ again. Then $N_1(X)_{\RR}=\RR l\oplus \RR f$, since $\sigma $ is the contraction morphism induced by the $K_X$-negative extremal ray $\RR^{+}f$ in $\overline{NE}(X)$ and $\sigma_{\ast}\sigma^{\ast}=Id_{CH(Q^4)}$. 

    The strict transform of a trisecant line of $S$ under $\sigma$ has numerical class $l-3f$ by Proposition \ref{true trisecants}. Let $R:=\RR ^+ (l-3f)\subset \overline{NE}(X)$. Then $R$ is $K_X $-negative because $X$ is Fano, or simply because $K_X(l-3f) =(-4H+E)(l-3f)=-1$. Also, the ray $R$ is contracted by $\tau$ since $H'(l-3f)=(3H-E)(l-3f)=0$. Moreover, if a curve $C\subset X$ has numerical class $pl+qf\in N_1(X)$, where $p\in\ZZ_{\geq0}$ and $q\in \ZZ$, and is contracted by $\tau$, then $H'(pl+qf)=(3H-E)(pl+qf)=3p+q=0$, so $p>0$ and $[C]=p(l-3f)\in R$. In particular, $R=\overline{NE}(\tau)$ is an extremal ray with supporting divisor $H'$. Then $R$ is not nef because $H'^4=2>0$ and its corresponding contraction morphism is $\tau$.

    We have $\widetilde{\operatorname{Trisec}(S)}\subseteq \operatorname{Exc}(\tau)$, so $3\leq \operatorname{dim}(\widetilde{\operatorname{Trisec}(S)})\leq \operatorname{dim}(\operatorname{Exc}(\tau))\leq 3$ by Proposition \ref{dim Trisec >= 3} and by the fact that $\tau$ is birational. Thus, $\operatorname{Exc}(\tau)=\widetilde{\operatorname{Trisec}(S)}$ is a prime divisor of $X$ and $\tau$ is divisorial.
\end{proof}

Let $T:=\tau(\operatorname{Exc}(\tau))$. By general results of the MMP we have that $Z$ is $\QQ$-factorial and $T$ is irreducible of codimension at least two in $Z$.

\begin{pr}\label{T is a surface}
    $Z$ is factorial and $T$ is a surface.
\end{pr}
\begin{proof}
    The dualizing sheaf of $Z$ is the line bundle $\ko_Z(-3H')$ if $Z$ is a cubic and the line bundle $\ko_Z(-4H')$ if $Z$ is a quadric, so the canonical divisor $K_Z$ is Cartier. Then we can write $K_X\sim\tau ^{\ast} K_Z +\lambda \operatorname{Exc}(\tau)$, where $\lambda\in \ZZ$. In fact, we have $\lambda=1$, since $K_X R=-1<0$, $\operatorname{Exc}(\tau)R<0$, and $\tau^{\ast}\operatorname{Pic}(Z)=\operatorname{ker}(\times R:\operatorname{Pic}(X)\rightarrow \ZZ)$. Since $K_X\sim -4H +E$ and $H'\sim 3H-E$ then $\operatorname{Exc}(\tau)\sim 5H-2E$ if $S$ is of type $Z_{B}^{10}$ and $\operatorname{Exc}(\tau)\sim 8H-3E$ if $S$ is of type $^{II} Z_{E}^{10}$. In particular $\operatorname{Exc}(\tau)R=-1$. This suffices to show that every Weil divisor of $Z$ is Cartier. Indeed. Let $D_W$ be a Weil divisor of $Z$ and let $\widetilde{D_W}$ be its strict transform under $\tau$. Then $(\widetilde{D_W}+(\widetilde{D_W}R)\operatorname{Exc}(\tau))R=0$, so $\widetilde{D_W}+(\widetilde{D_W}R)\operatorname{Exc}(\tau)=\tau^{\ast}D_C +\operatorname{div}(f)$ for some Cartier divisor $D_C$ of $Z$ and some $f\in K(X)=K(Z)$. Hence $D_W=D_C+\operatorname{div}(f)$ is Cartier, yielding the claim. On the other hand, we have $H'^2{\operatorname{Exc}(\tau)}^2<0$ by Lemma \ref{intersection numbers for k=4}, so $T$ has dimension $2$ by \cite[Proposition~2.7]{beltrametti.notnef}. 
\end{proof}

\begin{cor}\label{T is the support of the base locus scheme of the inverse}
   $T={\mathfrak{B}'}_{\operatorname{red}}$.
\end{cor}
\begin{proof}
    Since $Z$ is a factorial hypersurface in $\PP^5$ by Proposition \ref{T is a surface} then the base locus scheme $\mathfrak{B}'$ is defined, $\tau:X\rightarrow Z$ is the blow-up along the scheme $\mathfrak{B}'$ and its exceptional divisor $E'$ is irreducible and reduced by Proposition \ref{equations in PicX}. Then the obvious inclusion $\operatorname{Exc}(\tau)\subseteq E'$ is in fact an equality $\operatorname{Exc}(\tau)= E'$. Hence $T=\tau(\operatorname{Exc}(\tau))=\tau(E')=\tau(\tau^{-1}(\mathfrak{B}'))={\mathfrak{B}'}_{\operatorname{red}}$.
\end{proof}

\begin{cor}\label{Z and T can only have isolated singularities}
    The morphism $\operatorname{Exc}(\tau)\rightarrow T$ can only have isolated fibers of dimension two. In particular, $Z$ and $T$ can only have isolated singularities. Moreover, the singularities of $Z$, if any, are nodal.
\end{cor}
\begin{proof}
    A classification of isolated two-dimensional fibers in extremal divisorial contractions of fourfolds is given in \cite[p.~3, Theorem]{AWI}. It implies that a special fiber $F=\tau^{-1}(z)$, $z\in T$, is either isomorphic to a plane or a quadric in $\PP^3$ of rank $\geq 2$. In the first case $N^{\ast}_{F/X}$ can be identified with either $N_1:=\frac{T(-1)\oplus \ko(1) }{\ko}$ or $N_2:=\frac{\ko^{\oplus 4}}{\ko(-1)^{\oplus 2}}$, and in the second one with the restriction of $\mathcal{E}^{\ast}\cong\mathcal{E}(1)$. Furthermore, if $F$ is a plane with $N^{\ast}_{F/X}=N_1$ then $z$ is a node of $Z$ that is a smooth point $T$, and if $F$ is a plane with $N^{\ast}_{F/X}=N_2$ or $F$ is a quadric, then $z$ is a smooth point of $Z$ that is a singular point of $T$. Thus, special fibers are contracted to singular points of either $Z$ or $T$. Nonetheless, a one-dimensional fiber over a singular point of $Z$ or $T$ is not allowed by \cite[Theorem~2.3]{ando} (see also \cite[Theorem~4.1]{AW_AView}), so the claim follows.
\end{proof}

In order to show that $Z$ is smooth it suffices to discard the existence of plane fibers in $\operatorname{Exc}(\tau)\rightarrow T$. We give a lattice-theoretic condition on the Picard group of the K3 minimal model of $S$ that prevents this situation. Observe, however, that $Z$ could be smooth even if there exist plane fibers, although $T$ would necessarily be singular.

\begin{pr}\label{blow-up morphism of S} Let $S_0$ be the K3 minimal model of $S$ and $b:S\rightarrow S_0$ be the corresponding blow-up morphism.  
    \begin{enumerate}
        \item If $S$ is of type $Z_{B}^{10}$ and $\xi$ is its smooth $(-1)$-conic then $b$ is realized by the morphism $|H_S+2\xi|:S\rightarrow \PP^8$, i.e. its image in $\PP^8$ is isomorphic to $S_0$ with degree $14$ and contracts $\xi$ to a point $o_{\xi}$. 
        \item If $S$ is of type $^{II} Z_{E}^{10}$ and $\zeta_1$ and $\zeta_2$ are its $(-1)$-lines then $b$ is realized by the adjunction morphism $|H_S+\zeta_1+\zeta_2|:S\rightarrow \PP^7$, i.e. its image in $\PP^7$ is isomorphic to $S_0$ with degree $12$ and contracts $\zeta_1$ and $\zeta_2$ to points $o_{\zeta_1}$ and $o_{\zeta_2}$, respectively.
    \end{enumerate}
\end{pr}
\begin{proof}
    This is a basic application of the MMP or adjunction theory for surfaces.
\end{proof}

From now on we shall assume that $S_0$ is embedded in a projective space via the linear systems of Proposition \ref{blow-up morphism of S}. We denote by $H_{S_0}$ the hyperplane class of $S_0$.

\begin{pr} \label{geometric constraints on S} If $\operatorname{Exc}(\tau)\rightarrow T$ has a plane fiber then there exists a plane in $Q^4$ that intersects $S$ along a cubic $\mathcal{C}$ such that $\mathcal{D}:=b(\mathcal{C})\subset S_0$ passes through the point $o_{\xi}$ if $S$ is of type $Z_{B}^{10}$ or through the points $o_{\zeta_1}$ and $o_{\zeta_2}$ if $S$ is of type $^{II} Z_{E}^{10}$. Furthermore, there exists a smooth elliptic quintic curve $\mathfrak{E}\subset S_0$ such that $\mathcal{D}\sim \mathfrak{E}$. 

If $\operatorname{Pic}(S_0)=\ZZ H_{S_0}$ and $S$ is of type $Z_{B}^{10}$ then $\operatorname{Exc}(\tau)\rightarrow T$ can only have irreducible quadric fibers, in which case $S_0$ has a hyperplane section passing through $o_{\xi}$ with multiplicity $\geq 4$, and if $S$ is of type $^{II} Z_{E}^{10}$ then $\operatorname{Exc}(\tau)\rightarrow T$ is equidimensional.
\end{pr}
\begin{proof}
    Let $S$ be of type $Z_{B}^{10}$ or $^{II} Z_{E}^{10}$ and suppose that there exists a two-dimensional fiber $F=\tau ^{-1}(z)$, $z\in T$. Let $F_1$ be any irreducible component of $F$. Observe that the restricted morphism $\sigma_{|_{F_1}}: F_1\rightarrow \sigma(F_1)$ is finite, since $\RR ^{+} [l-3f] \cap \RR^{+}[f]=\{0\}$. Hence, $F_1\nsubseteq E$. Indeed, otherwise we would have a surjective morphism $\sigma_{|_{F_1}}: F_1\rightarrow S$ exhibiting $S_0$ as an unirational surface. This is not the case. Therefore, the morphism $\sigma_{|_{F_1}} : F_1\rightarrow \sigma(F_1)$ is birational.

\textit{Case $1$}. $F\cong \PP^2$.

    Let us prove that $\sigma(F)\subseteq Q^4$ is a plane that intersects $S$ in a cubic curve. Indeed, we compute $\ko_X (4H-E)_{|F}={\ko_X (-K_X)}_{|F}=\ko_F (-K_F )\otimes \operatorname{det}(N_{F/X})=\ko_{\PP^2}(3)\otimes \ko_{\PP^2}(-2)=\ko_{\PP^2}(1)$ and $\ko_X (3H-E)_ {|F}=0$, since $F$ is contracted to a point under $ \tau=|3H-E|$. Hence, we have $\ko_X (H)_{|F}=\ko_{\PP^2}(1)$ and $\ko_X (E)_{|F}=\ko_{\PP^2}(3)$. This implies that $\sigma (F)$ has degree $1$, i.e. it is a plane. Hence $\sigma_{F}$ is an isomorphism. In particular, the intersection $\mathcal{C}:=S\cap \sigma(F)\cong E\cap F$ is a cubic in the plane $\sigma(F)$, which has $\rho_a(\mathcal{C})=1$. 

    Let $\mathcal{D}:=b(\mathcal{C})\subset S_0$ where $b: S\rightarrow S_0$ is the blow-up morphism as described in Proposition \ref{blow-up morphism of S} via linear systems.

    Let us compute some intersection numbers using the excess intersection formula. Since $\mathcal{C}\subset\sigma(F)$ is Cartier, the Segre class of $\mathcal{C}$ in $\sigma(F)$ is $s(\mathcal{C},\sigma(F))=c(N_{\mathcal{C}/\sigma(F)})^{-1}=1-3H_{\mathcal{C}}t$, where $H_{\mathcal{C}}:={H_S}_{|\mathcal{C}}$, and the total Chern class of $N_{S/Q^4}$ is $c(N_{S/Q^4})=1+ (K_S +4H_S) t + c_2(N_{S/Q^4}) t^2$, where $c_2(N_{S/Q^4})$ is equal to $52$ if $S$ is of type $Z_{B}^{10}$ or $50$ if $S$ is of type $^{II} Z_{E}^{10}$ by Proposition \ref{total chern class of normal bundle of S}. Let $(S\cdot \sigma(F))^{\mathcal{C}}$ be the equivalence of $\mathcal{C}$ for the intersection $S\cdot \sigma(F)$ (see \cite[Ch. 9]{Fulton}). Then $S\cdot \sigma(F)=(S\cdot \sigma(F))^{\mathcal{C}}
    =\left\{c ({N_{S/Q^4}}_{|\mathcal{C}})\frown s(\mathcal{C},\sigma(F))\right\}_0$ by \cite[Proposition~9.1.1]{Fulton} and \cite[Proposition~9.1.2]{Fulton} since $\mathcal{C}$ is connected. Clearly,
    \begin{align*}
        c ({N_{S/Q^4}}_{|\mathcal{C}})\frown  (1-3H_{\mathcal{C}}t) &=c ({N_{S/Q^4}}_{|\mathcal{C}})\frown(1-3H_{S}t)_{|\mathcal{C}}\\
        &=[c ({N_{S/Q^4}})\frown (1-3H_{S}t)]_{|\mathcal{C}}\\
        &=[(1+ (K_S +4H_S) t + c_2(N_{S/Q^4}) t^2)(1-3H_{S}t)]_{|\mathcal{C}}\\
        &=1+(H_{S}+{K_{S}})_{|\mathcal{C}}t.
    \end{align*}
    Let $S$ be of type $Z_{B}^{10}$. Then
    \begin{align*}
        4\text{ or }6=(4P_1+6P_2)(P_1\text{ or }P_2) &=S\cdot \sigma(F)\\
        &=\left\{c ({N_{S/Q^4}}_{|\mathcal{C}})\frown s(\mathcal{C},\sigma(F))\right\}_0\\
        &=(H_{S}+\xi)\mathcal{C}.
    \end{align*}
    If the class of $\sigma(F)$ is $P_1$ then $\xi\mathcal{C}=1$, $\mathcal{C}^2=-1$ and $H_{S_0}\mathcal{D}=5$. If the class of $\sigma(F)$ is $P_2$ then $\xi\mathcal{C}=3$, $\mathcal{C}^2=-3$ and $H_{S_0}\mathcal{D}=9$.

    We claim that $\mathcal{D}$ is an isotropic divisor of degree $5$ that passes through $o_{\xi}$. To show this write $\mathcal{C}\sim b^{\ast}(\mathcal{D})-x \xi$, where $x\in \ZZ$. Then $\xi \mathcal{C}=\xi\left(b^{\ast}(\mathcal{D})-x \xi\right)=x$ and $\mathcal{C}^2=\left(b^{\ast}(\mathcal{D})-x \xi\right)^2=\mathcal{D}^2-x^2$. If the class of $\sigma(F)$ is $P_1$ then $x=1$, so $\mathcal{D}^2=0$. If the class of $\sigma(F)$ is $P_2$ then $x=3$, so $\mathcal{D}^2=6$. Suppose $\mathcal{D}^2=6$. Then $84=14\times 6 =H_{S_0}^2\mathcal{D}^2\leq (H_{S_0}\mathcal{D})^2=9^2=81$ by the Hodge-index theorem, which is absurd. Therefore the class of $\sigma(F)$ is $P_1$, $\xi\mathcal{C}=1$, $\mathcal{C}^2=-1$, $H_{S_0}\mathcal{D}=5$ and $\mathcal{D}^2=0$ and the claim follows. 

    We claim that $\mathcal{D}$ is nef. To show this it suffices to verify that any irreducible component of $\mathcal{D}$ has non-negative intersection with $\mathcal{D}$. This is certainly true if $\mathcal{C}$ is a curve, since in this case $\mathcal{D}$ is also a curve and $\mathcal{D}^2=0$. Suppose that $\mathcal{C}$ is reducible but it does not contain $\xi$. Then either $\mathcal{C}=3l_1$, $2l_1+l_2$, $ l_1+l_2+l_3$ or $l_1+c$, where $l_1,l_2,l_3\subset\sigma(F)$ are three pairwise distinct lines different to $\xi
    $ and $c\subset\sigma(F)$ is a smooth conic. If $\mathcal{C}=3 l_1$ then $-1=\mathcal{C}^2=9l_1^2$, which is not possible. If $\mathcal{C}=2 l_1+l_2$ then $\xi\mathcal{C}=1$ implies $\xi l_2=1$, so $l_2^2=-3$ by the adjunction formula. But then $-1=\mathcal{C}^2=4l_1^2+1$, which is not possible. Therefore $\mathcal{C}=l_1+l_2+l_3$ or $l_1+c$ and $l_i$ and $c$ are the strict transforms of $b(l_i)$ and $b(c)$ under $b$, respectively. If $\mathcal{C}=l_1+l_2+l_3$ then $\xi\mathcal{C}=1$ implies that $(\xi l_1,\xi l_2,\xi l_3)$ has one coordinate equal to $1$ and the other two are $0$. Hence we can compute $l_i^2$ using the adjunction formula and write $b^{\ast}b(l_i)\sim l_i+(\xi l_i)\xi$. This is enough to verify that $b(l_i)\mathcal{D}=b^{\ast}b(l_i)\mathcal{C}=b^{\ast}b(l_i)(l_1+l_2+l_3)=0$. If $\mathcal{C}=l_1+c$ then $\xi\mathcal{C}=1$ implies that $(\xi l_1,\xi c)=(1,0)$ or $(0,1)$. In the first case we have $l_1^2=-3$ and $c^2=-2$ by the adjunction formula and we have $b^{\ast}b(l_1)\sim l_1+\xi$ and $b^{\ast}b(c)\sim c$. Thus, $b(l_1)\mathcal{D}=b^{\ast}b(l_1)\mathcal{C}=(l_1+\xi)(l_1+c)=0$ and $b(c)\mathcal{D}=b^{\ast}b(c)\mathcal{C}=c(l_1+c)=0$. The second case is similar. Now suppose that $\mathcal{C}$ is reducible and contains $\xi$. Then $\mathcal{C}=\xi+l$, where $l\subset \sigma(F)$ is a line and $l$ is the strict transform of $b(l)$ under $b$. In this case there is nothing to do, as $\mathcal{D}=b(l)$ is a curve and $\mathcal{D}^2=0$.

    Let $S$ be of type $^{II} Z_{E}^{10}$. Then 
    \begin{align*}
        5=(5P_1+5P_2)(P_1\text{ or }P_2) &=S\cdot \sigma(F)\\
        &=\left\{c ({N_{S/Q^4}}_{|\mathcal{C}})\frown s(\mathcal{C},\sigma(F))\right\}_0\\
        &=(H_{S}+\zeta_1+\zeta_2)\mathcal{C}.
    \end{align*}
    Here we have $(\zeta_1+\zeta_2)\mathcal{C}=2$, $\mathcal{C}^2=-2$ and $H_{S_0}\mathcal{D}=5$. 

    We claim that $\mathcal{D}$ is an isotropic divisor of degree $5$ that passes through $o_{\zeta_1}$ and $o_{\zeta_2}$ and $\mathcal{C}$ can contain at most one $(-1)$-line with multiplicity $1$. To show this write $\mathcal{C}\sim b^{\ast}(\mathcal{D})-x \zeta_1-y \zeta_2$, where $x, y\in \ZZ$. Then $2=(\zeta_1+\zeta_2) \mathcal{C}=\left(\zeta_1+\zeta_2\right)\left(b^{\ast}(\mathcal{D})-x \zeta_1-y \zeta_2\right)=x+y$ and $-2=\mathcal{C}^2=\left(b^{\ast}(\mathcal{D})-x \zeta_1-y \zeta_2\right)^2=\mathcal{D}^2-x^2-y^2$. Suppose that neither $\zeta_1$ nor $\zeta_2$ are contained in $\mathcal{C}$. Then $\zeta_1 \mathcal{C}=x$ and $\zeta_2 \mathcal{C}=y$ are non-negative, so $(x, y)=( 1,1)$, $(2,0)$, or $(0,2)$. Suppose that $\zeta_1$ is a component of $\mathcal{C}$. Then $\zeta_2$ is not contained in the plane $\sigma(F)$ because these lines are disjoint and either $\mathcal{C}=\zeta_1+c$, $2\zeta_1+l$ or $3\zeta_1$, where $l,c\subset \sigma(F)$ are a line and a conic, respectively, not containing $\zeta_1$. If $\mathcal{C}=2\zeta_1+l$ then $(\zeta_1+\zeta_2)\mathcal{C}=2$ implies $\zeta_2l=3$, which cannot be as both $\zeta_2$ and $l$ are lines. If $\mathcal{C}=3\zeta_1$ then $-2=\mathcal{C}^2=(3\zeta_1)^2=-9$, which cannot be. Therefore $\mathcal{C}$ can only be of the form $\zeta_1+c$. Then $\zeta_1 \mathcal{C}=x=1$ and $\zeta_2 \mathcal{C}=y=1$. In any case, we have $\mathcal{D}^2= 0$ or $2$. Suppose $\mathcal{D}^2=2$. Since $H_{S_0}\mathcal{D}=5$, we have $\left(H_{S_0}-2 \mathcal{D}\right)^2=0$ and $H_{S_0}\left(H_{S_0}-2 \mathcal{D}\right)=2$. Then the restriction of $\ko_{S_0}\left(H_{S_0}-2 \mathcal{D}\right)$ to each smooth curve in $|H_{S_0}|$ defines a $g_{2}^1$. This is absurd, since the inclusion $S_0 \subset \mathbb{P}^7$ restricts to the canonical map on each smooth curve in $|H_{S_0}|$. Therefore, $\zeta_1\mathcal{C}=\zeta_2\mathcal{C}=1$, $\mathcal{C}^2=-2$, $H_{S_0}\mathcal{D}=5$ and $\mathcal{D}^2=0$ and the claim follows.
    
    We claim that $\mathcal{D}$ is nef. To show this it suffices to verify that any irreducible component of $\mathcal{D}$ has non-negative intersection with $\mathcal{D}$. This is certainly true if $\mathcal{C}$ is a curve, since in this case $\mathcal{D}$ is also a curve and $\mathcal{D}^2=0$. Suppose that $\mathcal{C}$ is reducible but it does not contain $\zeta_1$ nor $\zeta_2$. Then either $\mathcal{C}=3l_1$, $2l_1+l_2$, $ l_1+l_2+l_3$ or $l_1+c$, where $l_1,l_2,l_3\subset\sigma(F)$ are three pairwise distinct lines different to $\zeta
    _1$ and $\zeta_2$ and $c\subset\sigma(F)$ is a smooth conic. If $\mathcal{C}=3 l_1$ then $-2=\mathcal{C}^2=9l_1^2$, which is not possible. If $\mathcal{C}=2 l_1+l_2$ then $\zeta_1\mathcal{C}=\zeta_2\mathcal{C}=1$ implies $\zeta_1l_2=\zeta_2l_2=1$, so $l_2^2=-4$ by the adjunction formula. But then $-2=\mathcal{C}^2=4l_1^2$, which is not possible. Therefore $\mathcal{C}=l_1+l_2+l_3$ or $l_1+c$ and $l_i$ and $c$ are the strict transforms of $b(l_i)$ and $b(c)$ under $b$, respectively. If $\mathcal{C}=l_1+l_2+l_3$ then $\zeta_1\mathcal{C}=\zeta_2\mathcal{C}=1$ implies that $(\zeta_1l_1,\zeta_1l_2,\zeta_1l_3)$ and $(\zeta_2l_1,\zeta_2l_2,\zeta_2l_3)$ have one coordinate equal to $1$ and the other two are $0$. Hence we can compute $l_i^2$ using the adjunction formula and write $b^{\ast}b(l_i)\sim l_i+(\zeta_1l_i)\zeta_1+(\zeta_2l_i)\zeta_2$. This is enough to verify that $b(l_i)\mathcal{D}=b^{\ast}b(l_i)\mathcal{C}=b^{\ast}b(l_i)(l_1+l_2+l_3)=0$. If $\mathcal{C}=l_1+c$ then $\zeta_1\mathcal{C}=\zeta_2\mathcal{C}=1$ implies that $(\zeta_1l_1,\zeta_1c)$ and $(\zeta_2l_1,\zeta_2c)$ have one coordinate equal to $1$ and the other is $0$. Proceeding as before we can also verify that $b(l_1)\mathcal{D}=b^{\ast}b(l_1)\mathcal{C}=b^{\ast}b(l_1)(l_1+c)=0$ and $b(c)\mathcal{D}=b^{\ast}b(c)\mathcal{C}=b^{\ast}b(c)(l_1+c)=0$. Now suppose that $\mathcal{C}$ is reducible and contains $\zeta_1$. Then either $\mathcal{C}=\zeta_1+2l_1$, $\zeta_1+l_1+l_2$ or $\zeta_1+c$, where $l_1,l_2\subset \sigma(F)$ are two distinct lines different to $\zeta_1$ and $\zeta_2$ and $c\subset \sigma(F)$ is a smooth conic, respectively. If $\mathcal{C}=\zeta_1+2l_1$, then $1=\zeta_2\mathcal{C}=2\zeta_2l_1$, which cannot be. Therefore $\mathcal{C}=\zeta_1+l_1+l_2$ or $\zeta_1+c$ and $l_i$ and $c$ are the strict transforms of $b(l_i)$ and $b(c)$ under $b$, respectively. If $\mathcal{C}=\zeta_1+l_1+l_2$ then $\zeta_1\mathcal{C}=\zeta_2\mathcal{C}=1$ imply $\zeta_1l_1=\zeta_1l_2=1$ and $(\zeta_2l_1, \zeta_2l_2)=(1,0)$ or $(\zeta_2l_1, \zeta_2l_2)=(0,1)$. In the first case we have $l_1^2=-4$ and $l_2^2=-3$ by the adjunction formula and we have $b^{\ast}b(l_1)\sim l_1+\zeta_1+\zeta_2$ and $b^{\ast}b(l_2)\sim l_2+\zeta_1$. Thus, $b(l_1)\mathcal{D}=b^{\ast}b(l_1)\mathcal{C}=(l_1+\zeta_1+\zeta_2)(\zeta_1+l_1+l_2)=0$ and $b(l_2)\mathcal{D}=b^{\ast}b(l_2)\mathcal{C}=(l_2+\zeta_1)(\zeta_1+l_1+l_2)=0$. The second case is similar. If $\mathcal{C}=\zeta_1+c$ then there is nothing to do, as $\mathcal{D}=b(c)$ is a curve and $\mathcal{D}^2=0$.

    We thus have that $\mathcal{D}$ is an isotropic and nef divisor such that $H_{S_0}\mathcal{D}=5$ if $S$ is of type $Z_{B}^{10}$ or $^{II} Z_{E}^{10}$. Then there exists a smooth elliptic curve $\mathfrak{E}\subset S_0$ such that $\mathcal{D}\sim \kappa\mathfrak{E}$ for some $\kappa>0$ by \cite[Ch. 2, Proposition~3.10]{k3Huy}. Since $5$ is prime and $\mathfrak{E}$ is not a line, we conclude that $\kappa=1$ and $H_{S_0}\mathfrak{E}=5$, so the first claim in the statement of the proposition follows.   
   
    \textit{Case $2$}. $F\cong V_2 \subseteq \PP^3$, where $V_2$ is a quadric of rank $\geq2$.

    Let us prove that $\sigma(F)\subseteq Q^4$ is a quadric of the same type as $F$ that intersects $S$ in a sextic. Indeed, we compute $\ko_X (4H-E)_{|F}=\ko_ {V_2} (1) $ using the adjunction formula and the isomorphism $\operatorname{det}(\mathcal{E}^{\ast})\cong\ko_{Q^4}(1)$. As before, this implies $\ko_X (H)_{|F}=\ko_{V_2}(1)$ and $\ko_X (E)_{|F}=\ko_{V_2}(3)$. 

    \textit{Subcase $1$}. $F=F_1 \cup F_2$ is isomorphic to the union of two planes meeting along a line.
    
        By restricting $\ko_X (H)$ and $\ko_X (E)$ to $F_i$, we have $\ko_X (H)_{|F_i}=\ko_{\PP^ 2}(1)$ and $\ko_X (E)_{|F_i}=\ko_{\PP^2}(3)$. In particular, $\sigma(F_1)$ and $\sigma(F_2)$ have degree $1$, i.e. they are planes too. Hence, $\sigma_{|_{F_1}}$ and $\sigma_{|_{F_2}}$ are isomorphisms, and thus the intersections $\mathcal{C}_1:=S\cap \sigma(F_1)\cong E\cap F$ and $\mathcal{C}_2:=S\cap \sigma(F_2)\cong E\cap F$ are cubics. Moreover, $\sigma(F_1)$ and $\sigma(F_2)$ are distinct, since $\sigma: X-E\rightarrow Q^{4}-S$ is an isomorphism and $F_1 ,F_2\nsubseteq E$. Thus, they intersect in a proper linear subspace, which must be a line, since $F_1 \cap F_2\cong \PP^1$. In summary, $\sigma: F\rightarrow \sigma(F)$ is an isomorphism, and thus we can apply the argument of \textit{Case 1} to show the existence of two smooth quintic elliptic curves $\mathfrak{E}_1, \mathfrak{E}_2\subset S_0$ such that $\mathcal{D}_1:=b(\mathcal{C}_1)\sim \mathfrak{E}_1$ and $\mathcal{D}_2:=b(\mathcal{C}_2)\sim \mathfrak{E}_2$.
    
    \textit{Subcase $2$}. $F$ is isomorphic to a smooth quadric or a quadric cone.
    
        The computation above implies that $\sigma(F)$ has degree $2$, i.e. it is a quadric. Moreover, the finite birational map $\sigma: F\rightarrow\sigma(F)$ is an isomorphism, since $\sigma(F)$ is necessarily normal due to irreducibility. Hence, the intersection $\mathcal{C}:=S\cap \sigma(F)\cong E\cap F$ is a sextic in $\sigma(F)$.
    
        Let us compute the intersection number $K_S \mathcal{C}$. Since the sextic $\mathcal{C}$ is a Cartier divisor in $\sigma(F)$ by construction, the Segre class of $\mathcal{C}$ in $\sigma(F)$ is $s(\mathcal{C},\sigma(F))=1-3H_{\mathcal{C}}t$. Moreover, $\mathcal{C}$ is also connected by \cite[Ch. III, Corollary~7.9]{hartshorne}.

         Let $S$ be of type $Z_{B}^{10}$. Then
        \begin{align*}
            10=(4P_1+6P_2)(P_1+P_2)&=S\cdot \sigma(F) \\
            &=(S\cdot \sigma(F))^\mathcal{C}\\
            &=\left\{c ({N_{S/Q^4}}_{|\mathcal{C}})\frown s(\mathcal{C},\sigma(F))\right\}_0\\
            &=(H_S+\xi)\mathcal{C}.
        \end{align*}
        In particular, $\xi\mathcal{C}=4$. 

        Suppose $\operatorname{Pic}(S_0)=\ZZ H_{S_0}$ and write $\mathcal{C}\sim uH_{S}+v\xi$, where $u,v\in \ZZ$. Then we have the following system of equations
        \[\left\{ 
        \begin{array}{l}
        H_{S}\mathcal{C}=H_{S}(uH_{S}+v\xi)=10u+2v=6 \\
        \xi\mathcal{C}=\xi(uH_{S}+v\xi)=2u-v=4.
        \end{array} 
        \right.\]

        Then $u=1$ and $v=-2$, i.e. $\mathcal{C}\sim H_{S}-2\xi$. Hence $(H_S+2\xi)\mathcal{C}=(H_S+2\xi)(H_{S}-2\xi)=14$, so $H_{S_0}\mathcal{D}=14$, where $\mathcal{D}:=b(\mathcal{C})\subset S_0$. Since $H_{S_0}^2=14$ we must have $\mathcal{D}\sim H_{S_0}$. Thus, $\mathcal{D}$ is a hyperplane section of $S_0$ passing through $o_{\xi}$ with multiplicity $\geq \xi\mathcal{C}=4$, as $\mathcal{C}$ may contain the smooth $(-1)$-conic $\xi$.

        Let $S$ be of type $^{II} Z_{E}^{10}$. Then
        \begin{align*}
            10=(5P_1+5P_2)(P_1+P_2)&=S\cdot \sigma(F) \\
            &=(S\cdot \sigma(F))^\mathcal{C}\\
            &=\left\{c ({N_{S/Q^4}}_{|\mathcal{C}})\frown s(\mathcal{C},\sigma(F))\right\}_0\\
            &=(H_S+\zeta_1+\zeta_2)\mathcal{C}.
        \end{align*}
        In particular, $(\zeta_1+\zeta_2)\mathcal{C}=4$. 
        
        Suppose $\operatorname{Pic}(S_0)=\ZZ H_{S_0}$ and write $\mathcal{C}\sim uH_{S}+v\zeta_1+w\zeta_2$, where $u,v,w\in \ZZ$. Then we have the following system of equations
        \[\left\{ 
        \begin{array}{l}
        H_{S}\mathcal{C}=H_{S}(uH_{S}+vd+wd')=10u+v+w=6 \\
        (\zeta_1+\zeta_2)\mathcal{C}=(\zeta_1+\zeta_2)(uH_{S}+v\zeta_1+w\zeta_1)=2u-v-w=4.
        \end{array} 
        \right.\]
        
        It is easy to see that no integer solutions exist for this system. This is a contradiction.   
\end{proof}

\begin{rem}
    $\left\langle H_{S_0}, \mathfrak{E}\right\rangle$ is a saturated sublattice of $\operatorname{Pic}(S_0)$. Indeed, let $M$ be the saturation of $\left\langle H_{S_0}, \mathfrak{E}\right\rangle$ in $\operatorname{Pic}(S_0)$. Then $-25=\operatorname{disc}(\left\langle H_{S_0},\mathfrak{E}\right\rangle)=\operatorname{disc}(M)[M:\left\langle H_{S_0}, \mathfrak{E}\right\rangle]^2$. Hence, $[M:\left\langle H_{S_0}, \mathfrak{E}\right\rangle]=1$ or $5$. Assume that the index is $5$. Then there exists $ \mu' \in M$ such that $\mu'\notin \left\langle H_{S_0}, \mathfrak{E}\right\rangle$, but $5\mu' \in \left\langle H_{S_0}, \mathfrak{E}\right\rangle$. Write $5\mu' =p H_{S_0}+ q \mathfrak{E}$, where $p,q\in \ZZ$. Then $25\mu'^2= d_0p ^2 +10pq$, where $d_0:=H_{S_0}^2=12\text{ or }14$, and thus $5\mid p$. Hence, $\mu:=\mu'-\frac{p}{5}H_{S_0}\in M$ satisfies $5\mu =q \mathfrak{E}\in\left\langle \mathfrak{E}\right\rangle$. Now observe that $\mathfrak{E}$ is primitive in $\operatorname{Pic}(S_0)$ because $5$ is prime and $H_{S_0}$ is ample. Hence $\mu\in \left\langle \mathfrak{E}\right\rangle$, and so $\mu'\in \left\langle H_{S_0}, \mathfrak{E}\right\rangle$. This is a contradiction. Therefore $[M:\left\langle H_{S_0}, \mathfrak{E}\right\rangle]=1$ and the claim follows.
\end{rem}

\begin{cor}\label{T is smooth} The following holds:
    \begin{enumerate}
        \item If $S$ is of type $Z_{B}^{10}$, $\operatorname{Pic}(S_0)=\ZZ H_{S_0}$ and $S_0$ has no hyperplane sections passing through $o_{\xi}$ with multiplicity $\geq 4$  then $Z_3$ is a smooth cubic fourfold and $T=\mathfrak{B}'$ is a smooth rational normal quartic scroll.
        \item If $S$ is of type $^{II} Z_{E}^{10}$ and $\operatorname{Pic}(S_0)=\ZZ H_{S_0}$ then $Z_2=Q^4$ and $T=\mathfrak{B}'$ is smooth of type $^{II} Z_{E}^{10}$ as well.
    \end{enumerate}
\end{cor}
\begin{proof}
    The morphism $\operatorname{Exc}(\tau)\rightarrow T$ is equidimensional by Proposition \ref{geometric constraints on S}. In particular, $Z$ and $T$ are smooth by \cite[Theorem~2.3]{ando}. Hence $T=\mathfrak{B}'$ by Corollary \ref{T is the support of the base locus scheme of the inverse} and Proposition \ref{equations in PicX}. If $S$ is of type $Z_{B}^{10}$ then $\varphi^{-1}:Z_3\dashrightarrow Q^4$ is a special quadro-cubic birational map by Proposition \ref{table of possible tuples (k,r,r',n,m,i)}. Hence $T$ is non-degenerate and $\operatorname{Sec}(T,Z_3)$ is a hypersurface in $Z_3$ of degree $15$ by Proposition \ref{relative n-secant variety}. Moreover, $\operatorname{deg}(T)=-H'^2E'^2=-(3H-E)^2(5H-2E)^2=4$ by Lemma \ref{intersection numbers for k=4}. Since $T$ is a smooth surface of minimal degree in $\PP^5$, it is either a smooth rational normal quartic scroll or a Veronese surface by a classic result of Del Pezzo (see \cite[Theorem~1]{eisenbud.harris.OnVarietiesOfMiniamlDegree}). Veronese surfaces are the only secant-defective smooth surfaces in $\PP^5$ by an also classic result of Severi (see \cite[Theorem~3.4.1]{russo.OnTheGeoOfSpecialVarieties}). In fact, their secant varieties are cubic hypersurfaces in $\PP^5$. Let us suppose that $T$ is a Veronese surface. Then $\operatorname{Sec}(T,Z_3)$ is contained in the intersection of the cubic hypersurfaces $Z_3$ and $\operatorname{Sec}(T)$. If $\operatorname{Sec}(T)=Z_3$, then $\operatorname{Sec}(T)=\operatorname{Sec}(T,Z_3)$, which is not dimensionally possible. If $\operatorname{Sec}(T)\neq Z_3$ then $Z_3\cap \operatorname{Sec}(T)$ has dimension $3$ and degree $9$ by Bézout's theorem, so it cannot contain $\operatorname{Sec}(T,Z_3)$. This is a contradiction, so we conclude that $T$ is a smooth rational normal quartic scroll. If $S$ is of type $^{II} Z_{E}^{10}$ then $\varphi^{-1}:Z_2=Q^4\dashrightarrow Q^4$ is a special cubo-cubic birational transformation by Proposition \ref{table of possible tuples (k,r,r',n,m,i)} and so the surface $T$ is of type $^{II} Z_{E}^{10}$ by Proposition \ref{candidate surface for (3,3) map}. 
\end{proof}

\subsubsection{K3 surfaces and the cubo-cubic transformation}

For the rest of this subsection we shall assume that $S$ is of type $^{II} Z_{E}^{10}$ and the minimal K3 model $S_0$ of $S$ has Picard rank $1$. 

\begin{pr}\label{S0 and T0 are FM partners}
     Let $T_0$ be the minimal model of $T$. Then the K3 surfaces $S_0$ and $T_0$ are Fourier-Mukai partners. In particular, $\operatorname{rk}(\operatorname{Pic}(S_0))=\operatorname{rk}(\operatorname{Pic}(T_0))=1$.
\end{pr}
\begin{proof}
     Since $T=\mathfrak{B}'$ by Corollary \ref{T is smooth} then $\tau:X \rightarrow Z_2=Q^4$ is the blow-up along $T$. Then $S_0$ and $T_0$ have equivalent derived categories by \cite[Lemma~3.4]{Fano4foldsK3type}. The last assertion follows by \cite[Ch. 16, Corollary~2.8]{k3Huy}.
\end{proof}

In order to show that $S_0\ncong T_0$, we follow the strategy of \cite[Theorem~3.1]{hassett.lai}. We thus start by applying the blow-up formula for singular cohomology to $X$ to get a composition of Hodge isometries:
\[H^{4}(Q^4,\ZZ)\oplus H^{2}(S,\ZZ)(-1)\xrightarrow  {\sigma^{\ast}+j_{1\ast}{\sigma_{|}}^{\ast}} H^{4}(X,\ZZ) \xleftarrow  {\tau^{\ast}+j_{2\ast}{\tau_{|}}^{\ast}}H^{4}(Q^4,\ZZ)\oplus H^{2}(T,\ZZ)(-1).\]
The exceptional summands coming from $S$ and $T$ have their intersection forms multiplied by $-1$, together with the usual Tate twist of their Hodge structures. Each is orthogonal to the cycles coming from $Q^4$ via the corresponding pull-back.

Let $b_S:S\rightarrow S_0$ be the blow-up morphism. Throughout this subsection we identify classes on $S$ with their images in $H^4(X,\ZZ)$ under $j_{1\ast}{\sigma_{|}}^{\ast}$. For classes on $S_0$, we also suppress the pullback by $b_S$. Thus we have the same symbol for a class at each stage of the composition $$H^2(S_0,\ZZ)\overset{b_S^{\ast}}{\rightarrow} H^2(S,\ZZ)\overset{j_{1\ast}{\sigma_{|}}^{\ast}}{\rightarrow} H^4(X,\ZZ).$$ Similarly, we suppress the pullback by $\sigma$ for classes in $H^4(Q^4,\ZZ)=CH^2(Q^4)=\ZZ P_1\oplus \ZZ P_2$. With this convention we have an orthogonal lattice decomposition $$H^{4}(X,\ZZ)=H^{4}(Q^4,\ZZ)\oplus H^{2}(S,\ZZ)(-1).$$ Observe that this lattice is unimodular, although it is not even.

Denote by $H_S$ the polarization of degree $10$ of $S$. Recall that the linear system $|H_S +\zeta_1+\zeta_2|$ on $S$ induces a morphism to $\PP^7$ that realizes $b_S$ by Proposition \ref{blow-up morphism of S}. We denote by $H_{S_0}$ the induced polarization of degree $12$ on $S_0\subset\PP^7$. Thus by the convention above $$H^2(S,\ZZ)=H^2(S_0,\ZZ)\oplus \ZZ\zeta_1\oplus \ZZ\zeta_2.$$

Since $NS(S_0)=\ZZ H_{S_0}$ we also have $$H_{S_0}=H_S +\zeta_1 +\zeta_2\in NS(S)=\ZZ (H_S +\zeta_1 +\zeta_2)\oplus \ZZ \zeta_1\oplus \ZZ \zeta_2\subset H^2(S,\ZZ).$$

The algebraic lattice $A_1$ of $H^{4}(X,\ZZ)=H^{4}(Q^4,\ZZ)\oplus H^{2}(S,\ZZ)(-1)$ is by definition the subgroup generated by algebraic cycles of codimension $2$ in $X$, i.e. $$A_1=H^{4}(Q^4,\ZZ)\oplus NS(S)(-1).$$ Its orthogonal complement in $H^{4}(X,\ZZ)$ is $T(S_0)(-1)$, where $T(S_0)$ is the transcendental lattice of $S_0$. The sublattice $A_1$ is saturated since $NS(S)$ is saturated in $H^2(S,\ZZ)$.

The intersection matrix of the lattice $A_1$ in the basis $P_1$, $P_2$, $H_S +\zeta_1 +\zeta_2$, $\zeta_1$, $\zeta_2$ is 

\begin{center}
   \begin{tabular}{c| c c c c c}
             & $P_1$ & $P_2$ & $H_S +\zeta_1 +\zeta_2$ & $\zeta_1$ & $ \zeta_2$ \\
             \hline
     $P_1$ & $1$       &  $0$       & $0$                      &  $0$      &  $0$       \\
    $ P_2$ & $0$        & $1$        & $0$                      &  $0$      &  $0$       \\
    $H_S +\zeta_1 +\zeta_2$ & $0$       & $0$        &      $-12$                 &  $0$      &  $0$       \\
     $\zeta_1  $     &  $0$       & $0$                     &$0$ &     $1$   &  $0$       \\
     $\zeta_2$     & $0$        & $0$                      &$0$ & $0$      &        $1$ 
    \end{tabular} 
\end{center}
    
For a lattice $\Lambda$ write $d\Lambda=\frac{\Lambda^{\ast}}{\Lambda}$ for its discriminant group equipped with the discriminant bilinear form with values in $\frac{\QQ}{\ZZ}$. We have
\begin{align*}
    dA_1&=d(H^4(Q^4 , \ZZ) \oplus NS(S)(-1))\\&=d(\ZZ P_1 \oplus \ZZ P_2) \oplus d(NS(S_0)(-1))\oplus d((\ZZ \zeta_1\oplus\ZZ \zeta_2)(-1))\\&=d(NS(S_0))(-1).
\end{align*}

Here $(-1)$ on a discriminant group means that its discriminant bilinear form is multiplied by $-1$. Hence $dA_1$ is isomorphic to $\frac{ \ZZ}{12\ZZ}$ as a group, with generator $$\frac{H_{S_0}}{12}\text{ mod }A_1=\frac{H_S +\zeta_1+\zeta_2}{12}\text{ mod }A_1.$$ 

Its self-pairing is $-\frac{1}{12}\in\frac{\QQ}{\ZZ}$.

All these conventions apply in the same way to $T$, using $\tau$ and $j_{2\ast}{\tau_{|}}^{\ast}$. We denote its polarization of degree $10$ by $H_T$, its exceptional classes by $\zeta_1'$ and $\zeta_2'$, and the blow-up morphism to its K3 minimal model by $b_T:T\rightarrow T_0$. The degree $12$ polarization $H_{T_0}$ of $T_0\subset \PP^7$ satisfies $NS(T_0)=\ZZ H_{T_0}$ by hypothesis. We thus have a second orthogonal lattice decomposition $$H^{4}(X,\ZZ)=H^{4}(Q^4,\ZZ)\oplus H^{2}(T,\ZZ)(-1),$$ where $$H^2(T,\ZZ)=H^2(T_0,\ZZ)\oplus \ZZ\zeta_1'\oplus \ZZ\zeta_2'\text{ and}$$ $$H_{T_0}=H_T +\zeta_1' +\zeta_2'\in NS(T)=\ZZ (H_T +\zeta_1' +\zeta_2')\oplus \ZZ \zeta_1'\oplus \ZZ \zeta_2'\subset H^2(T,\ZZ).$$

The pullbacks of the plane classes by $\tau$ will remain implicit. The resulting algebraic lattice is $$A_2=H^4(Q^4,\ZZ)\oplus NS(T)(-1), \quad A_2^{\perp}=T(T_0)(-1),$$ and $$dA_2=d(NS(T_0))(-1)\cong \frac{\ZZ}{12\ZZ}$$ with generator $$\frac{H_{T_0}}{12}\text{ mod }A_2=\frac{H_T +\zeta_1'+\zeta_2'}{12}\text{ mod }A_2.$$ 

We have a restriction-induced isometry of Hodge structures $$\phi_A \oplus \phi_T : A_1\oplus T(S_0)(-1)\rightarrow A_2 \oplus T(T_0)(-1).$$ At the level of discriminant groups it induces the following commutative diagram by \cite[Corollary~1.5.2]{nikulin}:

\begin{center}
\begin{tikzcd}
dA_1 \arrow[d, "\cong"'] \arrow[r, "\phi_{dA}"] & dA_2 \arrow[d, "\cong"] \\
dT(S_0) \arrow[r, "\phi_{dT}"]              & dT(T_0)            
\end{tikzcd}
\end{center}

Here the horizontal maps are induced by the corresponding lattice isometries, whereas the vertical maps are isometries of discriminant bilinear forms.

Next, we want to understand how cycles coming from $\sigma$ and cycles coming from $\tau$ relate to each other in $H^4(X, \ZZ)$. This is fundamental, for then we can find a lattice-theoretic property of the Hodge isometry that will ultimately help us to prove that $S_0$ is not isomorphic to $T_0$. 

\begin{pr}\label{intersection of codim 2 cycles in k3-33}
We have the following intersection products of cycles in $CH^2(X)$:

\begin{enumerate}
\item $H E=H_S\text{ and }H' E'=H_T$.
\item $3H ^2 -H_S=3{H'} ^2 -H_T$.
\item $E^2=-5H ^2+\zeta_1+\zeta_2 + 4H_S\text{ and } {E'}^2=-5{H'} ^2+\zeta_1'+\zeta_2' + 4H_T$.
\end{enumerate}
\end{pr}

\begin{proof} We work in $CH(Q^4)$, where we have $H'= 3H -E$ and $H=3H' -E'$ by Theorem \ref{classification for Q^4}, so $K_X=-4H+E=-4H'+E'=-H-H'$. Then (\textit{a}) is easily derived from \cite[Example~8.3.9 iii)]{Fulton} and (\textit{b}) follows from a straightforward computation using (\textit{a}) and the equations $(-4H+E)(-H-H')=K_X ^2=(-4H'+E')(-H-H' )$, $H ^2=3H H' - E'H$ and ${H'} ^2=3H H' - EH'$. We prove (\textit{c}) now. Then $H ^2=P_1 +P_2$ and $S=5H^2=5P_1 +5P_2$ according to \cite[Theorem~1]{gross.degree10}. Also, we have $c_1(Q^4)=4H$, $c_2(Q^4)=7H^2$ and $c_1(S)=-\zeta_1 -\zeta_2$. Hence, $c_2(X)=7H ^2 + \zeta_1 +\zeta_2- E ^2 = 12H ^2 -4H_S$ by \cite[Example~15.4.3]{Fulton}. From the last equality we obtain the same expression for $E ^2 $ as in the statement of the proposition. By symmetry, we can derive an analogous expression for ${E'}^2$.
\end{proof} 

The morphism $\phi _{dA}$ induced from the Hodge isometry of $H^4(X,\ZZ)$ relates geometrically the algebraic lattices $A_1$ and $A_2$ as follows. 

\begin{lem}\label{mult by 5}
$\phi_{dA}:dA_1\rightarrow dA_2$ is given by multiplication by $5$.
\end{lem}

\begin{proof}
    We systematically use the relations described in Proposition \ref{intersection of codim 2 cycles in k3-33} above. 

In $H^4(X,\ZZ)$ we have

\begin{equation*}
    \begin{split}
        {H'} ^2&=(3H - E)^2\\
        &=9H ^2 -6H_S + E ^2\\
        &=9H ^2 -6H_S + (-5H ^2+\zeta_1+\zeta_2 + 4H_S)\\
        &=4H ^2 - 2H_S +\zeta_1 + \zeta_2\\
        &=4H ^2 -3H_S + (H_S +\zeta_1 +\zeta_2)\\
        &= 9H ^2 -3H_S -5H ^2 + (H_S +\zeta_1 +\zeta_2)\\
        &=3(3H ^2 -H_S)-5H ^2 + (H_S +\zeta_1 +\zeta_2)\\
        &=3(3{H'} ^2 -H_T)-5H ^2 + (H_S +\zeta_1 +\zeta_2)\\
        &= 9{H'} ^2 -3H_T -5H ^2 + (H_S +\zeta_1 +\zeta_2)
    \end{split}
\end{equation*}

From this we get 

\begin{equation*}
    \begin{split}
        (H_S +\zeta_1 +\zeta_2)&=-8{H'}^2+3H_T+5H ^2\\
        &=-8{H'}^2+3H_T+5(3{H'} -E')^2\\
        &= -8{H'}^2+3H_T+5(9{H'} ^2 -6H_T + {E'} ^2)\\
        &=-8{H'}^2+3H_T+5(9{H'} ^2 -6H_T +(-5{H'}^2+\zeta_1'+\zeta_2' + 4H_T))\\
        &=-8{H'}^2+3H_T+5(4{H'} ^2 -2H_T + \zeta_1'+\zeta_2')\\
        &=-8{H'}^2+3H_T+20{H'} ^2-10H_T +5(\zeta_1'+\zeta_2')\\
        &=12{H'} ^2- 7H_T +5(\zeta_1'+\zeta_2')\\
        &=12{H'} ^2- 7H_T +5(\zeta_1'+\zeta_2') -5H_T+5H_T\\
        &=12{H'} ^2- 12H_T +5(H_T+\zeta_1'+\zeta_2')
    \end{split}
\end{equation*}

Therefore, 

\begin{equation*}
    \begin{split}
        \phi _{dA}\left(\frac{H_S +\zeta_1+\zeta_2}{12}\text{ mod }A_1\right)&=\frac{12{H'} ^2 - 12H_T + 5(H_T +\zeta_1'+\zeta_2')}{12}\text{ mod }A_2\\
        &= {H'} ^2 - H_T + 5\left(\frac{H_T +\zeta_1'+\zeta_2'}{12}\right)\text{ mod }A_2\\
        &= 5\left(\frac{H_T +\zeta_1'+\zeta_2'}{12}\right)\text{ mod }A_2. 
    \end{split}
\end{equation*}
This completes the proof of the lemma.
\end{proof} 

The main result of this subsection is

\begin{pr}\label{T0 is not S0}
We have $S_0 \ncong T_0$. In particular, $T_0$ is the moduli space $M_{S_0}(2,H_{S_0},3)$.
\end{pr}
\begin{proof} 
    Let $\theta: S_0 \rightarrow T_0$ be an isomorphism. It induces a Hodge isometry $H^2(T_0,        \ZZ)\rightarrow H^2(S_0,\ZZ)$, which restricts to $$ \theta _A \oplus\theta _T : NS(T_0)\oplus T(T_0)\rightarrow NS(S_0)\oplus T(S_0).$$ Since these surfaces have Picard rank $1$, the degree $12$ polarizations $H_{S_0}$ and $H_{T_0}$ are interchanged by $\theta_A$.

    The unimodularity of the K3 lattice induces the following diagram of discriminant groups by \cite[Corollary~1.5.2]{nikulin}:

    \begin{center}
    \begin{tikzcd}
    dNS(T_0) \arrow[d, "\cong"'] \arrow[r, "\theta_{dA}"] & dNS(S_0) \arrow[d, "\cong"] \\
    dT(T_0)(-1) \arrow[r, "\theta_{dT}"]              & dT(S_0)(-1)            
    \end{tikzcd}
    \end{center}
    As before, the horizontal maps are induced from the corresponding lattice isometries, whereas the vertical maps are isometries of discriminant bilinear forms. We claim that $$dNS(S_0)\overset{\cong}{\rightarrow}  dT(S_0)(-1)$$ coincides with $$dA_1\overset{\cong}{\rightarrow}  dT(S_0)$$ as a group morphism. Indeed, by definition, if $\bar{n}\in dNS(S_0)$ and $\bar{t}\in dT(S_0)$ are such that $n+t\in H^2(S_0,\ZZ)$ then $dNS(S_0)\overset{\cong}{\rightarrow}  dT(S_0)(-1)$ maps $\bar{n}\mapsto\bar{t}$ and if $\bar{a}\in dA_1$ and $\bar{b}\in dT(S_0)(-1)$ are such that $a+b\in H^4(X,\ZZ)$ then $dA_1\overset{\cong}{\rightarrow}  dT(S_0)$ maps $\bar{a}\mapsto\bar{b}$. Since $H^2(S_0,\ZZ)=H^2(S_0,\ZZ)(-1)\subset H^4(X,\ZZ)$, $ dNS(S_0)=dA_1$ and $ dT(S_0)(-1)=dT(S_0)$ \textit{as groups}, both maps have the same correspondence rule and the claim follows. Of course, we have an analogous claim for $T_0$. Hence we have the following commutative diagram in \textbf{Ab}\footnote{The category of abelian groups.}:
    \[\begin{tikzcd}
	{dA_1} & {dA_2} & {dA_1} \\
	{dT(S_0)} & {dT(T_0)} & {dT(S_0)}
	\arrow["{\varphi_{dA}}", from=1-1, to=1-2]
	\arrow["\cong"', from=1-1, to=2-1]
	\arrow["{\theta_{dA}}", from=1-2, to=1-3]
	\arrow["\cong"', from=1-2, to=2-2]
	\arrow["\cong", from=1-3, to=2-3]
	\arrow["{\varphi_{dT}}"', from=2-1, to=2-2]
	\arrow["{\theta_{dT}}"', from=2-2, to=2-3]
\end{tikzcd}\]

    The composition of the upper pair of horizontal morphisms gives
    \begin{align*}
        \frac{H_S+\zeta_1+\zeta_2}{12}\text{ mod }A_1&\overset{\varphi_{dA}}{\mapsto} 5\left(\frac{H_T +\zeta_1' +\zeta_2'} {12}\text{ mod }A_2\right)\\&=5\left(\frac{H_{T_0}}{12}\text{ mod }A_2\right)\\&\overset{\theta_{dA}}{\mapsto}5\left(\frac{H_{S_0}}{12}\text{ mod }A_2\right)\\&=5\left(\frac{H_S+\zeta_1+\zeta_2}{12}\text{ mod }A_1\right)
    \end{align*}
    by Lemma \ref{mult by 5}.
    
    On the other hand, the composition $\theta _T\phi _T:T(S_0)\rightarrow T(S_0)$ is a Hodge isometry of the transcendental lattice of $S_0$. However, $Id$ and $-Id $ are the only Hodge isometries of transcendental lattices of algebraic K3 surfaces with odd Picard rank by \cite[Lemma~4.1]{oguiso.almost-primes}. Consequently, $ \theta _T \phi _T = \pm Id$, and so $ \theta _{dT} \phi _{dT} = \pm Id$ too. But then the map $\theta_{dA} \phi_{dA}\cong \theta _{dT} \phi _{dT}$ is both $\pm Id$ and multiplication by $5$ as a group endomorphism of $dA_1\cong \frac{\ZZ}{12\ZZ}$. Contradiction.

    Finally, since $D^b(S_0)\cong D^b(T_0)$ by Proposition \ref{S0 and T0 are FM partners} and $S_0\ncong T_0$, then $T_0$ is isomorphic to the moduli space of stable sheaves over $S_0 $ with Mukai vector $(2,H_{S_0},3)\in \widetilde{H}(S_0 ,\ZZ)$ by \cite[Proposition~1.10]{oguiso.almost-primes} and \cite[Proposition~2.2]{hosono.lian.oguiso.yau2002}. 
\end{proof} 

\subsubsection{Singular examples} We can finally give the 

\begin{proof}[(Proof of Theorem \ref{cubo-cubic map of Q4 main theorem})]
     It follows from Proposition \ref{S induces a special birational transformation}, Proposition \ref{T is a surface}, Corollary \ref{T is the support of the base locus scheme of the inverse}, Corollary \ref{Z and T can only have isolated singularities}, Proposition \ref{blow-up morphism of S}, Proposition \ref{geometric constraints on S}, Corollary \ref{T is smooth}, Proposition \ref{S0 and T0 are FM partners} and Proposition \ref{T0 is not S0}. 
\end{proof}

In the following proposition we show that singularities on $Z$ or $T$ can occur, illustrating the sharpness of Theorem \ref{cubo-cubic map of Q4 main theorem}.

\begin{pr} 
\begin{enumerate}
    \item A K3 surface $S_0$ of genus $8$ in $\PP^8$ containing a smooth elliptic quintic curve with a marked point of multiplicity two and whose projection from the point is a surface of type $Z_{B}^{10}$ exists. The latter induces a special cubo-quadric birational transformation $Q^4\dashrightarrow Z_3$ where $Z_3\subset \PP^5$ is a cubic with a single node.
    \item A K3 surface $S_0$ of genus $7$ in $\PP^7$ containing a smooth elliptic quintic curve with two marked points and whose projection from the line these span is a surface of type $^{II} Z_{E}^{10}$ exists. The latter induces a special cubo-cubic birational transformation $Q^4\dashrightarrow Z_2=Q^4$ where $T$ is singular.
\end{enumerate}
\end{pr}
\begin{proof}
    In the script for the special map $Q^4\dashrightarrow Z_3$ in proposition \ref{scripts for (3,2) maps} change the line
    \begin{verbatim}
    S0=K3 8;
    \end{verbatim}
    for the lines
    \begin{verbatim}
    KIII=K3(8,5,0)
    S0=KIII(1,0)
    \end{verbatim}
    In the script for the special map $Q^4\dashrightarrow Z_2$ in proposition \ref{script for (3,3) map} change the following lines 
    \begin{verbatim}
    S0=KIII(1,0)
    p=point S0;
    q=point S0;
    \end{verbatim}
    for the lines 
    \begin{verbatim}
    S0=KIII(1,0)
    h = rationalMap(S0, tally {KIII#"curve"})
    F = h^* (point target h);
    F!
    p=point F;
    q=point F;
    \end{verbatim}
    and add the following lines at the end
\begin{verbatim}
    invf=inverse f;
    T=baseLocus invf
    T!
\end{verbatim}
\end{proof}

\subsection{Elliptic surfaces of degree eleven in the smooth quadric fourfold}

\begin{pr}\label{existence of elliptic surface of degree 11}
    Smooth surfaces $S\subset Q^4$ as in Proposition \ref{geometry of surface of degree 11} exist. They all have ideal sheaf resolution
    \[0\rightarrow \mathcal{E}^{\ast}(-4)\oplus \ko_{Q^4}(-4)^{\oplus 2} \rightarrow \ko_{Q^4}(-3)^{\oplus 5}\rightarrow \mathcal {I}_{S/Q^4} \rightarrow 0.\]  
    and are linked to a smooth rational surface $S'$ of bidegree $(4,3)$ in $Q^4$. In particular, the pencil of quadric complexes passing through $S'$ cuts $|K_S|$. 
\end{pr}
\begin{proof} 
    According to \cite[\S~4.1]{arrondosols92}, and up to duality, there exist smooth surfaces $S'\subset Q^4$ of bidegree $(4,3)$ modeled as the blow-up $\widetilde{\PP^2}(y_1,\dots,y_9)$ of $\PP^2$ at $9$ points, embedded in $\PP^5$ via the complete linear system $|4H_{\PP^2}-E_1-\dots -E_9|$. Moreover, its ideal sheaf has resolution\footnote{A second copy of $\ko_{Q^4}(-2)$ is missing in \cite[pg. 51]{arrondosols92}. See \cite[pg. 203]{arrondo.sols89}.}
    \begin{equation}\label{resolution of blow-up of P2 at 9 points}
        0\rightarrow \ko_{Q^4}(-3)^{\oplus 3}\rightarrow \mathcal{E}'(-2)\oplus \ko_{Q^4}(-2)^{\oplus 2}\rightarrow \mathcal {I}_{S'/Q^4} \rightarrow 0.
    \end{equation}
    Sequence \eqref{resolution of blow-up of P2 at 9 points} allows us to see that $\mathcal{I}_{S'/Q^4}(3)$ is globally generated, since $(\mathcal{E}')^{\ast}\cong\mathcal{E}(1)$ and $\ko_{Q^4}(1)$ are. Hence, by \textit{liaison} (see \cite[Proposition~1.9]{gross.surfaces3n}), there exist two cubic hypersurfaces $V_1$ and $V_2$ in $\PP^5$ such that $ S'\cup S=Q^4\cap V_1\cap V_2 $ for some smooth surface $S$ whose ideal sheaf has resolution 
    \begin{equation}\label{resolution of elliptic surface of degree 11}
        0\rightarrow (\mathcal{E}')^{\ast}(-4)\oplus \ko_{Q^4}(-4)^{\oplus 2} \rightarrow \ko_{Q^4}(-3)^{\oplus 5}\rightarrow \mathcal {I}_{S/Q^4} \rightarrow 0.
    \end{equation}
    Sequence \eqref{resolution of elliptic surface of degree 11} shows $\chi(\ko_S)=3$. The bidegree of $S$ is $(5,6)$ since its class is $9H^2-S'=5P_1+6P_2\in CH^2(Q^4)$. Furthermore, its sectional genus is $9$ by Proposition \ref{genus formula for liaison of surfaces in Q4}. This proves the existence claim in the statement of the proposition, i.e. $S\subset Q^4$ is a smooth surface as in Proposition \ref{geometry of surface of degree 11}.
    
    We have seen that the surface $S$ has the claimed ideal sheaf resolution and is linked to a smooth rational surface of bidegree $(4,3)$ in $Q^4$ by construction. Let us also prove the last claim about the linear system $|K_S|$.
    
    The Noether linkage sequence (see \cite[Proposition~2.3]{franco.kleiman.lascu2000}) takes the form
        \begin{equation}\label{Peskine-Szpiro-Noether linkage seq}
           0\rightarrow \mathcal{I}_{S\cup S'/Q^4} (2)\rightarrow\mathcal{I}_{S'/Q^4}(2)\rightarrow\omega_S\rightarrow 0.
        \end{equation}

    By Proposition \ref{geometry of surface of degree 11} we have $H^0(S,\omega_S)=\CC^2$. On the other hand, sequence \eqref{resolution of elliptic surface of degree 11} shows $H^0(\mathcal{I}_{S\cup S'/Q^4}(2))= 0$. Hence $H^0(\mathcal{I}_{S'/Q^4}(2))\cong H^0(S,\omega_S)=\CC^2$, i.e. the quadric complexes passing through $S'$ cut $|K_S|$, proving the last claim for this surface.   
    
    Now let us show that any smooth surface $S\subset Q^4$ as in Proposition \ref{geometry of surface of degree 11} arises by \textit{liaison} in this way. By the above analysis, this is enough to prove the proposition. 
    
    For this, let us assume for the moment that $S$ is contained in a spinor congruence $\mathbb{S}_3$, i.e. we assume $H^0(\mathcal{E}(3)\otimes \mathcal{I}_{S/Q^4})\neq 0$. Then there exists a scheme $R\subset Q^4$ of pure dimension $2$ containing $S$ such that $R$ is the zero-scheme of a non-zero section of $\mathcal{E}(3)$. Then the bidegree of $R$ is $(6,7)$, so if we write $R=S\cup \widetilde{S}$, then $\widetilde{S}$ is Cohen-Macaulay of pure dimension $2$ by \cite[Proposition~2.1]{franco.kleiman.lascu2000}. By \cite[Theorem~2.4 (2)]{gross.degree10} and \cite[\S~1.3 and \S~4.1]{arrondosols92} its bidegree $\widetilde{S}$ is $(1,1)$ and we have the following possibilities:

    Either $\widetilde{S} =Q^4\cap \PP^3$, possibly singular, with ideal sheaf resolution
    \begin{equation}\label{resolution sequence for quadric surface}
        0\rightarrow \ko_{Q^4}(-2)\rightarrow \ko_{Q^4}(-1)^{\oplus 2}\rightarrow \mathcal{I}_{\widetilde{S}/Q^4}\rightarrow 0,
    \end{equation}
    or $\widetilde{S} =\PP^2 \sqcup\PP^2$ with ideal sheaf resolution
    \begin{equation}\label{resolution sequence for two planes}
        0\rightarrow \ko_{Q^4}(-1)\rightarrow \dot{\mathcal{E}}\rightarrow \mathcal{I}_{\widetilde{S}/Q^4}\rightarrow 0.
    \end{equation}
    Here $\dot{\mathcal{E}}$ has rank $2$ and determinant $\mathcal{O}_{Q^4}(-1)$ (see \cite[\S~1.3]{arrondosols92}). 

    Thus by \textit{spinorial liaison} (see \cite[Lemma~3.2]{arrondosols92}) we derive a resolution for the ideal sheaf of $S$ using that of $\widetilde{S}$: 
    
    If $\widetilde{S} =Q^2=Q^4\cap \PP^3$ then sequence \eqref{resolution sequence for quadric surface} yields the resolution
    \begin{equation}\label{spin seq 1}
        0\rightarrow \ko_{Q^4}(-4)^{\oplus 2}\rightarrow \ko_{Q^4}(-3)\oplus \mathcal{E}(-2)\rightarrow \mathcal{I}_{S/Q^4}\rightarrow 0,
    \end{equation}
    and if $\widetilde{S} =\PP^2 \sqcup\PP^2$ then sequence \eqref{resolution sequence for two planes} yields the resolution
    \begin{equation}\label{spin seq 2}
        0\rightarrow (\dot{\mathcal{E}})^{\ast}(-5)\rightarrow \ko_{Q^4}(-4)\oplus \mathcal{E}(-2) \rightarrow \mathcal{I}_{S/Q^4}\rightarrow 0. 
    \end{equation}
    The latter case is not possible. Indeed, applying the Euler characteristic to the short exact sequences \eqref{spin seq 2}$\otimes\ko_{Q^4}(3)$ and $0\rightarrow \mathcal{I}_{S/Q^4}(3)\rightarrow\ko_{Q^4}(3)\rightarrow \ko_S(3)\rightarrow 0$ we get $\chi( \mathcal{I}_{S/Q^4}(3))=4$ and $\chi( \mathcal{I}_{S/Q^4}(3))=5$, respectively. This is absurd.

    Therefore $\widetilde{S} = Q^4\cap \PP^3$ and sequence \eqref{spin seq 1}$\otimes\ko_{Q^4}(3)$ shows that $\mathcal{I}_{S/Q^4}(3)$ is globally generated. Thus, by \textit{liaison} (see \cite[Proposition~1.9]{gross.surfaces3n}), two cubic complexes link $S$ to a smooth surface $S'$ of bidegree $(4,3)$. Moreover, $S'$ has sectional genus $3$ by Proposition \ref{genus formula for liaison of surfaces in Q4}. Hence the dual of $S'$, and thus $S'$ itself, is isomorphic to a blow-up $\widetilde{\PP^2}$ of $\PP^2$ at $9$ points, embedded in $\PP^5$ via the complete linear system $|4H_{\PP^2}-E_1-\dots -E_9|$ by \cite[\S~4.1]{arrondosols92}. In other words, $S$ is linked to a smooth rational surface $S'$ of bidegree $(4,3)$ in $Q^4$.
    
    It remains to prove $H^0(\mathcal{E}(3)\otimes \mathcal{I}_{S/Q^4})\neq 0$. In order to show this, first recall that $c_1(\mathcal{E})=c_1(\mathcal{E}')=-H$, $c_2(\mathcal{E})=P_2$ and $c_2(\mathcal{E}')=P_1$. Also, by \cite[\S~2.1]{arrondosols92} we have 
    \begin{align*}
        c_1(\mathcal{I}_{S/Q^4})&=0,\\
        c_2(\mathcal{I}_{S/Q^4})&=5P_1+6P_2,\\
        c_3(\mathcal{I}_{S/Q^4})&=49l \quad\text{and}\\
        c_4(\mathcal{I}_{S/Q^4})&=216pt.\\
    \end{align*}    
    Then the Hirzebruch-Riemann-Roch formula reads
    \begin{align*}
        \chi(\mathcal{E}(3)\otimes \mathcal{I}_{S/Q^4})
    &=\int_{Q^4} \operatorname{ch}(\mathcal{E})\operatorname{ch}(\ko_{Q^4}(3))\operatorname{ch}(\mathcal{I}_{S/Q^4})\operatorname{td}(Q^4)\\
    &=\int_{Q^4}(2 - H + \frac{1}{2}(P_1 - P_2) + \frac{1}{6}l)\\
    &\quad\quad\quad\quad\times(1 + 3H + \frac{9}{2}(P_1 + P_2) + 9l + \frac{27}{4}pt)\\
    &\quad\quad\quad\quad\quad\quad\quad\quad\times(1 - 5P_1 - 6P_2 + \frac{49}{2}l - \frac{371}{12}pt)\\
    &\quad\quad\quad\quad\quad\quad\quad\quad\quad\quad\quad\quad\times (1+2H+\frac{23}{12}(P_1+P_2)+\frac{7}{3}l+pt)\\
    &=1.
    \end{align*}
    We claim that $H^4(\mathcal{E}(3)\otimes \mathcal{I}_{S/Q^4})=0$ and $H^2(\mathcal{E}(3)\otimes \mathcal{I}_{S/Q^4})=0$. Indeed, the short exact sequence 
    \begin{equation*}\label{sequence of S in Q4 twisted by E'(3)}
        0\rightarrow \mathcal{E}(3)\otimes \mathcal{I}_{S/Q^4}\rightarrow  \mathcal{E}(3) \rightarrow  \mathcal{E}(3)_{|S}\rightarrow 0. 
    \end{equation*}
    shows that $$H^4(\mathcal{E}(3)\otimes \mathcal{I}_{S/Q^4})=H^3(\mathcal{E}(3)_{|S})=0\quad\text{and}\quad H^2(\mathcal{E}(3)\otimes \mathcal{I}_{S/Q^4})=H^1(\mathcal{E}(3)_{|S}).$$ On the other hand, the twisted dual universal sequence 
    \begin{equation*}\label{defining sequence of E and E'}
        0\rightarrow \mathcal{E}'(2)\rightarrow \ko_{Q^4}(2)^{\oplus 4} \rightarrow \mathcal{E}^{\ast}(2) \cong\mathcal{E}(3)\rightarrow 0
    \end{equation*}
    and Serre duality yield $$H^1(\mathcal{E}(3)_{|S})^{\ast}=H^2(\mathcal{E}'(2)_{|S})^{\ast}=H^0(\mathcal{E}'(-1)_{|S}\otimes \omega_S)\subseteq H^0(\omega_S(-1))^{\oplus 4}=0.$$ 
    
    In particular, $h^0(\mathcal{E}(3)\otimes \mathcal{I}_{S/Q^4})\geq \chi(\mathcal{E}(3)\otimes \mathcal{I}_{S/Q^4})=1$, as claimed.
    \end{proof}

    \begin{pr}\label{existence of cubo-quartic map}
        Let $S\subset Q^4$ be a smooth surface as in Proposition \ref{geometry of surface of degree 11}. Then there exists a special birational transformation $\varphi:Q^4\dashrightarrow\PP^4$ of type $(3,4)$ with base locus scheme $S$. 
    \end{pr}
    \begin{proof}
        The resolution of $\mathcal{I}_{S/Q^4}$ in Proposition \ref{existence of elliptic surface of degree 11} shows that there exist $5$ independent cubic complexes in $Q^4$ that cut $S$ scheme-theoretically. Thus, the linear system $|\mathcal{I}_{S/Q^4}(3)|$ defines a special rational map $\varphi:Q^4\dashrightarrow \PP^4$ with base locus scheme $S$. Moreover, for the resolution $(\operatorname{Bl}_S(Q^4), \sigma, \tau)$ of $\varphi$ we have $(3H-E)^4=1$ by Lemma \ref{intersection numbers for k=4}, so $\operatorname{im}(\varphi)=\operatorname{im}(\tau) =\PP^4$ and $\varphi$ is birational. Of course, then $\varphi$ is of type $(3,4)$ by Theorem \ref{classification for Q^4}. 
    \end{proof}

    \begin{proof}[(Proof of Theorem \ref{cubo-quartic map of Q4 main theorem})] This is the content of Propositions \ref{geometry of surface of degree 11}, \ref{candidate surface for (3,4) map}, \ref{existence of elliptic surface of degree 11} and \ref{existence of cubo-quartic map}.  
    \end{proof}

\textbf{AI usage statement}. The author used AI tools (ChatGPT 6.2 and 6.3) for experimental computations, bibliographic searches, proof checking, script development, drafting, and editing the text. The author takes full responsibility for the content of this article.
\bibliographystyle{alpha}
\bibliography{bib}{}

@article {alzati.sierra,
    AUTHOR = {Alzati, Alberto and Sierra, Jos\'e{} Carlos},
     TITLE = {Special birational transformations of projective spaces},
   JOURNAL = {Adv. Math.},
  FJOURNAL = {Advances in Mathematics},
    VOLUME = {289},
      YEAR = {2016},
     PAGES = {567--602},
      ISSN = {0001-8708,1090-2082},
   MRCLASS = {14E05 (14N05)},
  MRNUMBER = {3439695},
MRREVIEWER = {M.\ Kh.\ Gizatullin},
       DOI = {10.1016/j.aim.2015.11.018},
       URL = {https://doi.org/10.1016/j.aim.2015.11.018},
}

@article {ando,
    AUTHOR = {Ando, Tetsuya},
     TITLE = {On extremal rays of the higher-dimensional varieties},
   JOURNAL = {Invent. Math.},
  FJOURNAL = {Inventiones Mathematicae},
    VOLUME = {81},
      YEAR = {1985},
    NUMBER = {2},
     PAGES = {347--357},
      ISSN = {0020-9910,1432-1297},
   MRCLASS = {14J40 (14E30)},
  MRNUMBER = {799271},
MRREVIEWER = {V.\ V.\ Shokurov},
       DOI = {10.1007/BF01389057},
       URL = {https://doi.org/10.1007/BF01389057},
}

@article {arrondosols92,
    AUTHOR = {Arrondo, Enrique and Sols, Ignacio},
     TITLE = {On congruences of lines in the projective space},
   JOURNAL = {M\'em. Soc. Math. France (N.S.)},
  FJOURNAL = {M\'emoires de la Soci\'et\'e{} Math\'ematique de France.
              Nouvelle S\'erie},
    NUMBER = {50},
      YEAR = {1992},
     PAGES = {96},
      ISSN = {0037-9484},
   MRCLASS = {14J10 (14F05 14M15)},
  MRNUMBER = {1180696},
MRREVIEWER = {Giorgio\ Ottaviani},
}

@article {arrondo.sols89,
    AUTHOR = {Arrondo, Enrique and Sols, Ignacio},
     TITLE = {Classification of smooth congruences of low degree},
   JOURNAL = {J. Reine Angew. Math.},
  FJOURNAL = {Journal f\"ur die Reine und Angewandte Mathematik. [Crelle's
              Journal]},
    VOLUME = {393},
      YEAR = {1989},
     PAGES = {199--219},
      ISSN = {0075-4102,1435-5345},
   MRCLASS = {14F05 (14J25 14M15)},
  MRNUMBER = {972366},
MRREVIEWER = {Rafael\ Hernandez},
       DOI = {10.1515/crll.1989.393.199},
       URL = {https://doi.org/10.1515/crll.1989.393.199},
}

@article {AWI,
    AUTHOR = {Andreatta, Marco and Wi\'{s}niewski, Jaros\l aw A.},
     TITLE = {On contractions of smooth varieties},
   JOURNAL = {J. Algebraic Geom.},
  FJOURNAL = {Journal of Algebraic Geometry},
    VOLUME = {7},
      YEAR = {1998},
    NUMBER = {2},
     PAGES = {253--312},
      ISSN = {1056-3911},
   MRCLASS = {14E30 (14E05 14J35)},
  MRNUMBER = {1620110},
MRREVIEWER = {J\'{a}nos Koll\'{a}r},
}

@incollection {AW_AView,
    AUTHOR = {Andreatta, Marco and Wi\'{s}niewski, Jaros\l aw A.},
     TITLE = {A view on contractions of higher-dimensional varieties},
 BOOKTITLE = {Algebraic geometry---{S}anta {C}ruz 1995},
    SERIES = {Proc. Sympos. Pure Math.},
    VOLUME = {62},
     PAGES = {153--183},
 PUBLISHER = {Amer. Math. Soc., Providence, RI},
      YEAR = {1997},
   MRCLASS = {14E30 (14J45)},
  MRNUMBER = {1492522},
MRREVIEWER = {M. Kh. Gizatullin},
       DOI = {10.1090/pspum/062.1/1492522},
       URL = {https://doi.org/10.1090/pspum/062.1/1492522},
}

@article {beltrametti.notnef,
    AUTHOR = {Beltrametti, Mauro},
     TITLE = {On {$d$}-folds whose canonical bundle is not numerically
              effective, according to {M}ori and {K}awamata},
   JOURNAL = {Ann. Mat. Pura Appl. (4)},
  FJOURNAL = {Annali di Matematica Pura ed Applicata. Serie Quarta},
    VOLUME = {147},
      YEAR = {1987},
     PAGES = {151--172},
      ISSN = {0003-4622},
   MRCLASS = {14J40 (14J10)},
  MRNUMBER = {916706},
MRREVIEWER = {Harry\ D'Souza},
       DOI = {10.1007/BF01762415},
       URL = {https://doi.org/10.1007/BF01762415},
}

@article {bauer98,
    AUTHOR = {Bauer, I.},
     TITLE = {The classification of surfaces in {$\mathbf P^5$} having few
              trisecants},
   JOURNAL = {Rend. Sem. Mat. Univ. Politec. Torino},
  FJOURNAL = {Universit\`a e Politecnico di Torino. Seminario Matematico.
              Rendiconti},
    VOLUME = {56},
      YEAR = {1998},
    NUMBER = {1},
     PAGES = {1--20 (2000)},
      ISSN = {0373-1243},
   MRCLASS = {14N05 (14J10 14J26 14J28)},
  MRNUMBER = {1755787},
MRREVIEWER = {Dan Avritzer},
}

@misc{Fano4foldsK3type,
      title={Fano fourfolds of K3 type}, 
      author={Marcello Bernardara and Enrico Fatighenti and Laurent Manivel and Fabio Tanturri},
      year={2021},
      eprint={2111.13030},
      archivePrefix={arXiv},
      primaryClass={math.AG},
      url={https://arxiv.org/abs/2111.13030}, 
}

@article {hulek.katz.Schreyer,
    AUTHOR = {Hulek, Klaus and Katz, Sheldon and Schreyer, Frank-Olaf},
     TITLE = {Cremona transformations and syzygies},
   JOURNAL = {Math. Z.},
  FJOURNAL = {Mathematische Zeitschrift},
    VOLUME = {209},
      YEAR = {1992},
    NUMBER = {3},
     PAGES = {419--443},
      ISSN = {0025-5874,1432-1823},
   MRCLASS = {14E07},
  MRNUMBER = {1152265},
MRREVIEWER = {Wolfram\ Decker},
       DOI = {10.1007/BF02570843},
       URL = {https://doi.org/10.1007/BF02570843},
}

@article {crauder.katz-harts,
    AUTHOR = {Crauder, Bruce and Katz, Sheldon},
     TITLE = {Cremona transformations and {H}artshorne's conjecture},
   JOURNAL = {Amer. J. Math.},
  FJOURNAL = {American Journal of Mathematics},
    VOLUME = {113},
      YEAR = {1991},
    NUMBER = {2},
     PAGES = {269--285},
      ISSN = {0002-9327,1080-6377},
   MRCLASS = {14E07 (14M10)},
  MRNUMBER = {1099447},
MRREVIEWER = {Elvira\ Laura\ Livorni},
       DOI = {10.2307/2374908},
       URL = {https://doi.org/10.2307/2374908},
}

@article {crauderkatz,
    AUTHOR = {Crauder, Bruce and Katz, Sheldon},
     TITLE = {Cremona transformations with smooth irreducible fundamental
              locus},
   JOURNAL = {Amer. J. Math.},
  FJOURNAL = {American Journal of Mathematics},
    VOLUME = {111},
      YEAR = {1989},
    NUMBER = {2},
     PAGES = {289--307},
      ISSN = {0002-9327},
   MRCLASS = {14E05 (14E07 14J25)},
  MRNUMBER = {987759},
MRREVIEWER = {Marino Palleschi},
       DOI = {10.2307/2374511},
       URL = {https://doi.org/10.2307/2374511},
}

@article {einshepherdbarron,
    AUTHOR = {Ein, Lawrence and Shepherd-Barron, Nicholas},
     TITLE = {Some special {C}remona transformations},
   JOURNAL = {Amer. J. Math.},
  FJOURNAL = {American Journal of Mathematics},
    VOLUME = {111},
      YEAR = {1989},
    NUMBER = {5},
     PAGES = {783--800},
      ISSN = {0002-9327},
   MRCLASS = {14E07 (14L35)},
  MRNUMBER = {1020829},
MRREVIEWER = {I. Dolgachev},
       DOI = {10.2307/2374881},
       URL = {https://doi.org/10.2307/2374881},
}

@article {nikulin,
    AUTHOR = {Nikulin, V. V.},
     TITLE = {Integer symmetric bilinear forms and some of their geometric
              applications},
   JOURNAL = {Izv. Akad. Nauk SSSR Ser. Mat.},
  FJOURNAL = {Izvestiya Akademii Nauk SSSR. Seriya Matematicheskaya},
    VOLUME = {43},
      YEAR = {1979},
    NUMBER = {1},
     PAGES = {111--177, 238},
      ISSN = {0373-2436},
   MRCLASS = {10C05 (14G30 14J17 14J25 57M99 57R45 58C27)},
  MRNUMBER = {525944},
MRREVIEWER = {I. Dolgachev},
}

@book {Fulton,
    AUTHOR = {Fulton, William},
     TITLE = {Intersection theory},
    SERIES = {Ergebnisse der Mathematik und ihrer Grenzgebiete. 3. Folge. A
              Series of Modern Surveys in Mathematics [Results in
              Mathematics and Related Areas. 3rd Series. A Series of Modern
              Surveys in Mathematics]},
    VOLUME = {2},
   EDITION = {Second},
 PUBLISHER = {Springer-Verlag, Berlin},
      YEAR = {1998},
     PAGES = {xiv+470},
      ISBN = {3-540-62046-X; 0-387-98549-2},
   MRCLASS = {14C17 (14-02)},
  MRNUMBER = {1644323},
       DOI = {10.1007/978-1-4612-1700-8},
       URL = {https://doi.org/10.1007/978-1-4612-1700-8},
}

@book {Debarre_Higuer,
    AUTHOR = {Debarre, Olivier},
     TITLE = {Higher-dimensional algebraic geometry},
    SERIES = {Universitext},
 PUBLISHER = {Springer-Verlag, New York},
      YEAR = {2001},
     PAGES = {xiv+233},
      ISBN = {0-387-95227-6},
   MRCLASS = {14-02 (14E30 14Jxx)},
  MRNUMBER = {1841091},
MRREVIEWER = {Mark Gross},
       DOI = {10.1007/978-1-4757-5406-3},
       URL = {https://doi.org/10.1007/978-1-4757-5406-3},
}

@book {k3Huy,
    AUTHOR = {Huybrechts, Daniel},
     TITLE = {Lectures on {K}3 surfaces},
    SERIES = {Cambridge Studies in Advanced Mathematics},
    VOLUME = {158},
 PUBLISHER = {Cambridge University Press, Cambridge},
      YEAR = {2016},
     PAGES = {xi+485},
      ISBN = {978-1-107-15304-2},
   MRCLASS = {14J28},
  MRNUMBER = {3586372},
MRREVIEWER = {Shigeyuki\ Kondo},
       DOI = {10.1017/CBO9781316594193},
       URL = {https://doi.org/10.1017/CBO9781316594193},
}

@book {dolgachev.classical,
    AUTHOR = {Dolgachev, Igor V.},
     TITLE = {Classical algebraic geometry},
      NOTE = {A modern view},
 PUBLISHER = {Cambridge University Press, Cambridge},
      YEAR = {2012},
     PAGES = {xii+639},
      ISBN = {978-1-107-01765-8},
   MRCLASS = {14-02 (14-01)},
  MRNUMBER = {2964027},
MRREVIEWER = {Arnaud\ Beauville},
       DOI = {10.1017/CBO9781139084437},
       URL = {https://doi.org/10.1017/CBO9781139084437},
}

@article {arrondo.gross93,
    AUTHOR = {Arrondo, Enrique and Gross, Mark},
     TITLE = {On smooth surfaces in {${\rm Gr}(1,\mathbf P^3)$} with a
              fundamental curve},
   JOURNAL = {Manuscripta Math.},
  FJOURNAL = {Manuscripta Mathematica},
    VOLUME = {79},
      YEAR = {1993},
    NUMBER = {3-4},
     PAGES = {283--298},
      ISSN = {0025-2611},
   MRCLASS = {14M15 (14J25)},
  MRNUMBER = {1223023},
MRREVIEWER = {Aigli Papantonopoulou},
       DOI = {10.1007/BF02568346},
       URL = {https://doi.org/10.1007/BF02568346},
}

@article {gross.degree10,
    AUTHOR = {Gross, Mark},
     TITLE = {Surfaces of degree {$10$} in the {G}rassmannian of lines in
              {$3$}-space},
   JOURNAL = {J. Reine Angew. Math.},
  FJOURNAL = {Journal f\"{u}r die Reine und Angewandte Mathematik. [Crelle's
              Journal]},
    VOLUME = {436},
      YEAR = {1993},
     PAGES = {87--127},
      ISSN = {0075-4102},
   MRCLASS = {14M15 (14F05 14J25 14N05)},
  MRNUMBER = {1207282},
MRREVIEWER = {Raquel Mallavibarrena},
       DOI = {10.1515/crll.1993.436.87},
       URL = {https://doi.org/10.1515/crll.1993.436.87},
}

@article {gross.surfaces3n ,
    AUTHOR = {Gross, Mark},
     TITLE = {Surfaces of bidegree {$(3,n)$} in {${\rm Gr}(1,{\bf P}^3)$}},
   JOURNAL = {Math. Z.},
  FJOURNAL = {Mathematische Zeitschrift},
    VOLUME = {212},
      YEAR = {1993},
    NUMBER = {1},
     PAGES = {73--106},
      ISSN = {0025-5874},
   MRCLASS = {14M15 (14J25)},
  MRNUMBER = {1200165},
MRREVIEWER = {Rafael Hernandez},
       DOI = {10.1007/BF02571642},
       URL = {https://doi.org/10.1007/BF02571642},
}

@article {gross.distribution,
    AUTHOR = {Gross, Mark},
     TITLE = {The distribution of bidegrees of smooth surfaces in {${\rm
              Gr}(1,{\bf P}^3)$}},
   JOURNAL = {Math. Ann.},
  FJOURNAL = {Mathematische Annalen},
    VOLUME = {292},
      YEAR = {1992},
    NUMBER = {1},
     PAGES = {127--147},
      ISSN = {0025-5831},
   MRCLASS = {14J25 (14M07)},
  MRNUMBER = {1141789},
MRREVIEWER = {Enrique Arrondo},
       DOI = {10.1007/BF01444613},
       URL = {https://doi.org/10.1007/BF01444613},
}

@article {stagliano.specialcubicP6P7,
    AUTHOR = {Staglian\`o, Giovanni},
     TITLE = {Special cubic {C}remona transformations of {$\mathbb P^6$} and
              {$\mathbb P^7$}},
   JOURNAL = {Adv. Geom.},
  FJOURNAL = {Advances in Geometry},
    VOLUME = {19},
      YEAR = {2019},
    NUMBER = {2},
     PAGES = {191--204},
      ISSN = {1615-715X,1615-7168},
   MRCLASS = {14E07 (14E05 14J30)},
  MRNUMBER = {3940919},
MRREVIEWER = {Joaquin\ Moraga},
       DOI = {10.1515/advgeom-2018-0001},
       URL = {https://doi.org/10.1515/advgeom-2018-0001},
}

@article {stagliano.specialcubicbir,
    AUTHOR = {Staglian\`o, Giovanni},
     TITLE = {Special cubic birational transformations of projective spaces},
   JOURNAL = {Collect. Math.},
  FJOURNAL = {Collectanea Mathematica},
    VOLUME = {71},
      YEAR = {2020},
    NUMBER = {1},
     PAGES = {123--150},
      ISSN = {0010-0757,2038-4815},
   MRCLASS = {14E07 (14E05 14J30)},
  MRNUMBER = {4047703},
MRREVIEWER = {Wenfei\ Liu},
       DOI = {10.1007/s13348-019-00251-8},
       URL = {https://doi.org/10.1007/s13348-019-00251-8},
}

@article {stagliano.specialquadintersectionofquadrics,
    AUTHOR = {Staglian\`o, Giovanni},
     TITLE = {Examples of special quadratic birational transformations into
              complete intersections of quadrics},
   JOURNAL = {J. Symbolic Comput.},
  FJOURNAL = {Journal of Symbolic Computation},
    VOLUME = {74},
      YEAR = {2016},
     PAGES = {635--649},
      ISSN = {0747-7171,1095-855X},
   MRCLASS = {14E05 (14M10 14Q15)},
  MRNUMBER = {3424062},
MRREVIEWER = {Alexandr\ V.\ Pukhlikov},
       DOI = {10.1016/j.jsc.2015.11.004},
       URL = {https://doi.org/10.1016/j.jsc.2015.11.004},
}

@article {stagliano.specialquadbaselocusatmost3,
    AUTHOR = {Staglian\`o, Giovanni},
     TITLE = {On special quadratic birational transformations whose base
              locus has dimension at most three},
   JOURNAL = {Atti Accad. Naz. Lincei Rend. Lincei Mat. Appl.},
  FJOURNAL = {Atti della Accademia Nazionale dei Lincei. Rendiconti Lincei.
              Matematica e Applicazioni},
    VOLUME = {24},
      YEAR = {2013},
    NUMBER = {3},
     PAGES = {409--436},
      ISSN = {1120-6330,1720-0768},
   MRCLASS = {14E05 (14J30)},
  MRNUMBER = {3097021},
MRREVIEWER = {M.\ Kh.\ Gizatullin},
       DOI = {10.4171/RLM/659},
       URL = {https://doi.org/10.4171/RLM/659},
}

@article {stagliano.specialquadhypersurface,
    AUTHOR = {Staglian\`o, Giovanni},
     TITLE = {On special quadratic birational transformations of a
              projective space into a hypersurface},
   JOURNAL = {Rend. Circ. Mat. Palermo (2)},
  FJOURNAL = {Rendiconti del Circolo Matematico di Palermo. Second Series},
    VOLUME = {61},
      YEAR = {2012},
    NUMBER = {3},
     PAGES = {403--429},
      ISSN = {0009-725X,1973-4409},
   MRCLASS = {14E05 (14N05)},
  MRNUMBER = {2996505},
MRREVIEWER = {Ilya\ Karzhemanov},
       DOI = {10.1007/s12215-012-0099-x},
       URL = {https://doi.org/10.1007/s12215-012-0099-x},
}

@book {hartshorne,
    AUTHOR = {Hartshorne, Robin},
     TITLE = {Algebraic geometry},
    SERIES = {Graduate Texts in Mathematics},
    VOLUME = {No. 52},
 PUBLISHER = {Springer-Verlag, New York-Heidelberg},
      YEAR = {1977},
     PAGES = {xvi+496},
      ISBN = {0-387-90244-9},
   MRCLASS = {14-01},
  MRNUMBER = {463157},
MRREVIEWER = {Robert\ Speiser},
}

@article {verra88,
    AUTHOR = {Verra, Alessandro},
     TITLE = {Smooth surfaces of degree {$9$} in {$G(1,3)$}},
   JOURNAL = {Manuscripta Math.},
  FJOURNAL = {Manuscripta Mathematica},
    VOLUME = {62},
      YEAR = {1988},
    NUMBER = {4},
     PAGES = {417--435},
      ISSN = {0025-2611,1432-1785},
   MRCLASS = {14J25 (14M15)},
  MRNUMBER = {971686},
MRREVIEWER = {Elvira\ Laura\ Livorni},
       DOI = {10.1007/BF01357719},
       URL = {https://doi.org/10.1007/BF01357719},
}

@article {oguiso.almost-primes,
    AUTHOR = {Oguiso, Keiji},
     TITLE = {K3 surfaces via almost-primes},
   JOURNAL = {Math. Res. Lett.},
  FJOURNAL = {Mathematical Research Letters},
    VOLUME = {9},
      YEAR = {2002},
    NUMBER = {1},
     PAGES = {47--63},
      ISSN = {1073-2780},
   MRCLASS = {14J28 (11N32 18E30)},
  MRNUMBER = {1892313},
MRREVIEWER = {Bal\'{a}zs Szendr\H{o}i},
       DOI = {10.4310/MRL.2002.v9.n1.a4},
       URL = {https://doi.org/10.4310/MRL.2002.v9.n1.a4},
}

@article {hassett.lai,
    AUTHOR = {Hassett, Brendan and Lai, Kuan-Wen},
     TITLE = {Cremona transformations and derived equivalences of {K}3
              surfaces},
   JOURNAL = {Compos. Math.},
  FJOURNAL = {Compositio Mathematica},
    VOLUME = {154},
      YEAR = {2018},
    NUMBER = {7},
     PAGES = {1508--1533},
      ISSN = {0010-437X,1570-5846},
   MRCLASS = {14E07 (14C35 14J28)},
  MRNUMBER = {3826463},
MRREVIEWER = {Anne-Sophie\ Kaloghiros},
       DOI = {10.1112/s0010437x18007145},
       URL = {https://doi.org/10.1112/s0010437x18007145},
}

@Article{prokhorov.zaidenberg2016,
 Author = {Prokhorov, Yuri and Zaidenberg, Mikhail},
 Title = {Examples of cylindrical {Fano} fourfolds},
 FJournal = {European Journal of Mathematics},
 Journal = {Eur. J. Math.},
 ISSN = {2199-675X},
 Volume = {2},
 Number = {1},
 Pages = {262--282},
 Year = {2016},
 Language = {English},
 DOI = {10.1007/s40879-015-0051-7},
 zbMATH = {6551218},
 Zbl = {1375.14206}
}

@book {fujita90,
    AUTHOR = {Fujita, Takao},
     TITLE = {Classification theories of polarized varieties},
    SERIES = {London Mathematical Society Lecture Note Series},
    VOLUME = {155},
 PUBLISHER = {Cambridge University Press, Cambridge},
      YEAR = {1990},
     PAGES = {xiv+205},
      ISBN = {0-521-39202-0},
   MRCLASS = {14C20 (14J40 14J60)},
  MRNUMBER = {1162108},
MRREVIEWER = {Elvira\ Laura\ Livorni},
       DOI = {10.1017/CBO9780511662638},
       URL = {https://doi.org/10.1017/CBO9780511662638},
}

@incollection {franco.kleiman.lascu2000,
    AUTHOR = {Franco, Davide and Kleiman, Steven L. and Lascu, Alexandru T.},
     TITLE = {Gherardelli linkage and complete intersections},
      NOTE = {Dedicated to William Fulton on the occasion of his 60th
              birthday},
   JOURNAL = {Michigan Math. J.},
  FJOURNAL = {Michigan Mathematical Journal},
    VOLUME = {48},
      YEAR = {2000},
     PAGES = {271--279},
      ISSN = {0026-2285,1945-2365},
   MRCLASS = {14M10 (14F05 14J70 14M06)},
  MRNUMBER = {1786490},
MRREVIEWER = {Juan\ C.\ Migliore},
       DOI = {10.1307/mmj/1030132718},
       URL = {https://doi.org/10.1307/mmj/1030132718},
}

@incollection {eisenbud.harris.OnVarietiesOfMiniamlDegree,
    AUTHOR = {Eisenbud, David and Harris, Joe},
     TITLE = {On varieties of minimal degree (a centennial account)},
 BOOKTITLE = {Algebraic geometry, {B}owdoin, 1985 ({B}runswick, {M}aine,
              1985)},
    SERIES = {Proc. Sympos. Pure Math.},
    VOLUME = {46, Part 1},
     PAGES = {3--13},
 PUBLISHER = {Amer. Math. Soc., Providence, RI},
      YEAR = {1987},
      ISBN = {0-8218-1476-1},
   MRCLASS = {14J40 (14J26)},
  MRNUMBER = {927946},
MRREVIEWER = {Allen\ B.\ Altman},
       DOI = {10.1090/pspum/046.1/927946},
       URL = {https://doi.org/10.1090/pspum/046.1/927946},
}

@book {russo.OnTheGeoOfSpecialVarieties,
    AUTHOR = {Russo, Francesco},
     TITLE = {On the geometry of some special projective varieties},
    SERIES = {Lecture Notes of the Unione Matematica Italiana},
    VOLUME = {18},
 PUBLISHER = {Springer, Cham; Unione Matematica Italiana, Bologna},
      YEAR = {2016},
     PAGES = {xxvi+232},
      ISBN = {978-3-319-26764-7; 978-3-319-26765-4},
   MRCLASS = {14-02 (14C05 14E05 14M10 14N05)},
  MRNUMBER = {3445582},
MRREVIEWER = {Fyodor\ L.\ Zak},
       DOI = {10.1007/978-3-319-26765-4},
       URL = {https://doi.org/10.1007/978-3-319-26765-4},
}

@incollection {hosono.lian.oguiso.yau2002,
    AUTHOR = {Hosono, Shinobu and Lian, Bong H. and Oguiso, Keiji and Yau,
              Shing-Tung},
     TITLE = {Fourier-{M}ukai partners of a {$K3$} surface of {P}icard
              number one},
 BOOKTITLE = {Vector bundles and representation theory ({C}olumbia, {MO},
              2002)},
    SERIES = {Contemp. Math.},
    VOLUME = {322},
     PAGES = {43--55},
 PUBLISHER = {Amer. Math. Soc., Providence, RI},
      YEAR = {2003},
      ISBN = {0-8218-3264-6},
   MRCLASS = {14J28 (18E30)},
  MRNUMBER = {1987738},
MRREVIEWER = {Bal\'azs\ Szendr\H oi},
       DOI = {10.1090/conm/322/05678},
       URL = {https://doi.org/10.1090/conm/322/05678},
}

@article {kuz.prok2023,
    AUTHOR = {Kuznetsov, A. G. and Prokhorov, Yu. G.},
     TITLE = {On higher-dimensional del {P}ezzo varieties},
   JOURNAL = {Izv. Ross. Akad. Nauk Ser. Mat.},
  FJOURNAL = {Izvestiya Rossiiskoi Akademii Nauk. Seriya Matematicheskaya},
    VOLUME = {87},
      YEAR = {2023},
    NUMBER = {3},
     PAGES = {75--148},
      ISSN = {1607-0046,2587-5906},
   MRCLASS = {14J45 (14E05 14E08 14E30)},
  MRNUMBER = {4640916},
MRREVIEWER = {Hamid\ Abban},
       DOI = {10.4213/im9385},
       URL = {https://doi.org/10.4213/im9385},
}

@article{bay.kuz.mac2026,
url = {https://doi.org/10.1515/crelle-2026-0024},
title = {Mukai models of Fano varieties},
author = {Arend Bayer and Alexander Kuznetsov and Emanuele Macrì},
pages = {111--162},
volume = {2026},
number = {836},
journal = {Journal für die reine und angewandte Mathematik (Crelles Journal)},
doi = {doi:10.1515/crelle-2026-0024},
year = {2026},
lastchecked = {2026-12-25}
}

@article{har1981,
author = {Harris, Joe},
journal = {Annali della Scuola Normale Superiore di Pisa - Classe di Scienze},
language = {eng},
number = {1},
pages = {35-68},
publisher = {Scuola normale superiore},
title = {A bound on the geometric genus of projective varieties},
url = {http://eudml.org/doc/83854},
volume = {8},
year = {1981},
}
\end{document}